\PassOptionsToPackage{unicode}{hyperref}
\PassOptionsToPackage{hyphens}{url}
\documentclass[
  11pt,
]{article}
\usepackage{amsmath,amssymb}
\usepackage{iftex}
\ifPDFTeX
  \usepackage[T1]{fontenc}
  \usepackage[utf8]{inputenc}
  \usepackage{textcomp} % provide euro and other symbols
\else % if luatex or xetex
  \usepackage{unicode-math} % this also loads fontspec
  \defaultfontfeatures{Scale=MatchLowercase}
  \defaultfontfeatures[\rmfamily]{Ligatures=TeX,Scale=1}
\fi
\usepackage{lmodern}
\ifPDFTeX\else
\fi
\IfFileExists{upquote.sty}{\usepackage{upquote}}{}
\IfFileExists{microtype.sty}{% use microtype if available
  \usepackage[]{microtype}
  \UseMicrotypeSet[protrusion]{basicmath} % disable protrusion for tt fonts
}{}
\makeatletter
\@ifundefined{KOMAClassName}{% if non-KOMA class
  \IfFileExists{parskip.sty}{%
    \usepackage{parskip}
  }{% else
    \setlength{\parindent}{0pt}
    \setlength{\parskip}{6pt plus 2pt minus 1pt}}
}{% if KOMA class
  \KOMAoptions{parskip=half}}
\makeatother
\usepackage{xcolor}
\usepackage[margin=1in]{geometry}
\usepackage{longtable,booktabs,array}
\usepackage{calc} % for calculating minipage widths
\usepackage{etoolbox}
\makeatletter
\patchcmd\longtable{\par}{\if@noskipsec\mbox{}\fi\par}{}{}
\makeatother
\IfFileExists{footnotehyper.sty}{\usepackage{footnotehyper}}{\usepackage{footnote}}
\makesavenoteenv{longtable}
\providecommand{\tightlist}{%
  \setlength{\itemsep}{0pt}\setlength{\parskip}{0pt}}
\newlength{\cslhangindent}
\newlength{\csllabelwidth}
\newlength{\cslentryspacingunit} % times entry-spacing
\newenvironment{CSLReferences}[2] % #1 hanging-ident, #2 entry spacing
 {% don't indent paragraphs
  \setlength{\parindent}{0pt}
  \ifodd #1
  \let\oldpar\par
  \def\par{\hangindent=\cslhangindent\oldpar}
  \fi
  \setlength{\parskip}{#2\cslentryspacingunit}
 }%
 {}
\usepackage{calc}

\usepackage{tikz}
\usetikzlibrary{arrows.meta}
\usetikzlibrary{decorations.pathreplacing}

\ifLuaTeX
  \usepackage{selnolig}  % disable illegal ligatures
\fi
\IfFileExists{bookmark.sty}{\usepackage{bookmark}}{\usepackage{hyperref}}
\IfFileExists{xurl.sty}{\usepackage{xurl}}{} % add URL line breaks if available
\hypersetup{
  pdftitle={Hamilton paths with prescribed ends and Hamilton cycles in bounded-composition graphs},
  pdfauthor={Jeffrey S. Baggett; Department of Mathematics and Statistics, University of Wisconsin--La Crosse},
  hidelinks,
  pdfcreator={LaTeX via pandoc}}

\title{Hamilton paths with prescribed ends and Hamilton cycles in
bounded-composition graphs}
\author{Jeffrey S. Baggett \and Department of Mathematics and
Statistics, University of Wisconsin--La Crosse}
\date{}

\begin{document}
\maketitle
\begin{abstract}
A bounded-composition graph has as vertices the placements of a fixed
number of indistinguishable balls in labeled bins of prescribed positive
capacities, equivalently the combinations of a given size of a multiset.
An edge moves one ball between bins. We prove the conjecture of Ruskey
and Savage that every nonempty bounded-composition graph other than a
path has a Hamilton cycle. With at least four bins, every pair of
distinct vertices is joined by paths of every length from its distance
to the order of the graph minus one. This strengthens a
Hamilton-connectedness assertion of Knuth. With three bins, the pairs
that cannot be the ends of a Hamilton path are precisely the pairs whose
deletion disconnects the graph and nine specified pairs on four small
graphs, together with their copies obtained by permuting the bins,
exchanging balls with empty places and shifting coordinates. For any
number of bins the attainable path lengths between fixed ends form an
interval. Consequently, with at least three bins and a number of balls
strictly between zero and the total capacity, every vertex lies on
cycles of every length from three to the order of the graph; for three
bins this is a theorem of Gordon, Orlovich and Werner. The theorems are
also formalized in Lean 4.

\textbf{Keywords:} Gray code; Hamilton cycle; Hamilton-connected;
panconnected; pancyclic; vertex-pancyclic; bounded composition; Johnson
graph; unit transfer; flip graph; token graph; multiset graph; inversion
table; formal verification.

\textbf{MSC 2020:} Primary 05C45; Secondary 05A05, 05C38, 68R05.
\end{abstract}

\hypertarget{introduction}{%
\section{1. Introduction}\label{introduction}}

Place \(s\) indistinguishable balls in \(d\) labeled bins, where bin
\(i\) holds at most \(a_i\) of them. Such a placement is a \emph{bounded
composition} of \(s\), recorded as a vector

\[
 x=(x_1,\ldots,x_d),\qquad 0\le x_i\le a_i,\qquad
 \sum_{i=1}^d x_i=s.
\]

We call \(s\) the \emph{sum}, call \(a=(a_1,\ldots,a_d)\) the
\emph{capacity vector}, and write \(A=\sum_i a_i\) for the total
capacity. The entries \(x_i\) may be zero, so these are \emph{weak}
compositions; we follow the Gray-code literature in dropping the
adjective (Walsh 2000). A bin of capacity zero can never hold a ball, so
we delete such bins and assume throughout that every capacity is
positive. \emph{Coordinate} \(i\) means the entry \(x_i\), the number of
balls in bin \(i\).

\begin{figure}[htbp]
\centering
% GENERATED by make_fig_graph.py. Do not hand-edit.
% Gamma((2,2,3),3): balls in bins, the box and its plane, and the flat drawing; all checked.
\begin{tikzpicture}[x=0.93cm,y=0.93cm,
  ghost/.style={black!22,line width=0.5pt},
  pth/.style={blue!62!black,line width=1.5pt},
  brk/.style={orange!85!black,line width=1.5pt},
  hot/.style={red!75!black,line width=2.0pt},
  hotdash/.style={red!75!black,line width=1.3pt,densely dashed},
  region/.style={fill=black!8,draw=black!8,line width=6mm,line join=round,line cap=round},
  vtx/.style={circle,draw=black!75,fill=white,minimum size=3.2mm,inner sep=0pt},
  endv/.style={vtx,fill=black!30},
  lab/.style={font=\scriptsize},
  rowlab/.style={font=\scriptsize,text=black!60,anchor=west},
  panellabel/.style={font=\scriptsize,align=center},
  bin/.style={draw=black!75,line width=0.7pt},
  slot/.style={black!25,densely dotted,line width=0.4pt},
  ball/.style={circle,fill=blue!55!black,minimum size=2.6mm,inner sep=0pt},
  lv/.style={circle,draw=black!75,fill=white,inner sep=0pt,minimum size=6.0mm,font=\tiny},
  box/.style={black!45,line width=0.5pt},
  boxhid/.style={black!30,line width=0.4pt,densely dashed},
]
\draw[bin] (0.000,0.840) -- (0.000,0) -- (0.550,0) -- (0.550,0.840);
\draw[slot] (0.000,0.420) -- (0.550,0.420);
\node[ball] at (0.275,0.210) {};
\node[font=\tiny,text=black!60] at (0.275,-0.220) {1};
\draw[bin] (0.800,0.840) -- (0.800,0) -- (1.350,0) -- (1.350,0.840);
\draw[slot] (0.800,0.420) -- (1.350,0.420);
\node[font=\tiny,text=black!60] at (1.075,-0.220) {2};
\draw[bin] (1.600,1.260) -- (1.600,0) -- (2.150,0) -- (2.150,1.260);
\draw[slot] (1.600,0.420) -- (2.150,0.420);
\draw[slot] (1.600,0.840) -- (2.150,0.840);
\node[ball] at (1.875,0.210) {};
\node[ball] at (1.875,0.630) {};
\node[font=\tiny,text=black!60] at (1.875,-0.220) {3};
\node[font=\scriptsize] at (1.075,-0.620) {$102$};
\draw[bin] (3.250,0.840) -- (3.250,0) -- (3.800,0) -- (3.800,0.840);
\draw[slot] (3.250,0.420) -- (3.800,0.420);
\node[font=\tiny,text=black!60] at (3.525,-0.220) {1};
\draw[bin] (4.050,0.840) -- (4.050,0) -- (4.600,0) -- (4.600,0.840);
\draw[slot] (4.050,0.420) -- (4.600,0.420);
\node[ball] at (4.325,0.210) {};
\node[font=\tiny,text=black!60] at (4.325,-0.220) {2};
\draw[bin] (4.850,1.260) -- (4.850,0) -- (5.400,0) -- (5.400,1.260);
\draw[slot] (4.850,0.420) -- (5.400,0.420);
\draw[slot] (4.850,0.840) -- (5.400,0.840);
\node[ball] at (5.125,0.210) {};
\node[ball] at (5.125,0.630) {};
\node[font=\tiny,text=black!60] at (5.125,-0.220) {3};
\node[font=\scriptsize] at (4.325,-0.620) {$012$};
\draw[-{Stealth[length=1.6mm]},red!75!black,line width=0.8pt] (2.300,0.620) -- (3.100,0.620);
\node[panellabel] at (2.650,-1.150) {(a) two placements};
\draw[boxhid] (7.100,0.550) -- (7.100,2.050);
\draw[boxhid] (7.100,0.550) -- (8.340,0.550);
\draw[boxhid] (7.100,0.550) -- (6.260,-0.130);
\draw[box] (7.100,2.050) -- (8.340,2.050);
\draw[box] (7.100,2.050) -- (6.260,1.370);
\draw[box] (8.340,0.550) -- (8.340,2.050);
\draw[box] (8.340,0.550) -- (7.500,-0.130);
\draw[box] (8.340,2.050) -- (7.500,1.370);
\draw[box] (6.260,-0.130) -- (6.260,1.370);
\draw[box] (6.260,-0.130) -- (7.500,-0.130);
\draw[box] (6.260,1.370) -- (7.500,1.370);
\draw[box] (7.500,-0.130) -- (7.500,1.370);
\fill[blue!8] (6.260,0.370) -- (6.880,-0.130) -- (7.920,0.210) -- (8.340,1.050) -- (7.100,2.050) -- cycle;
\draw[pth,line width=1.0pt] (7.100,2.050) -- (7.720,1.550);
\draw[pth,line width=1.0pt] (7.100,2.050) -- (6.680,1.210);
\draw[pth,line width=1.0pt] (7.720,1.550) -- (8.340,1.050);
\draw[hot,line width=1.0pt] (7.720,1.550) -- (6.680,1.210);
\draw[pth,line width=1.0pt] (7.720,1.550) -- (7.300,0.710);
\draw[pth,line width=1.0pt] (8.340,1.050) -- (7.300,0.710);
\draw[pth,line width=1.0pt] (8.340,1.050) -- (7.920,0.210);
\draw[pth,line width=1.0pt] (6.680,1.210) -- (7.300,0.710);
\draw[pth,line width=1.0pt] (6.680,1.210) -- (6.260,0.370);
\draw[pth,line width=1.0pt] (7.300,0.710) -- (7.920,0.210);
\draw[pth,line width=1.0pt] (7.300,0.710) -- (6.260,0.370);
\draw[pth,line width=1.0pt] (7.300,0.710) -- (6.880,-0.130);
\draw[pth,line width=1.0pt] (7.920,0.210) -- (6.880,-0.130);
\draw[pth,line width=1.0pt] (6.260,0.370) -- (6.880,-0.130);
\fill[black!80] (7.100,2.050) circle (0.075);
\draw[black!80,fill=black!22,line width=0.5pt] (7.720,1.550) circle (0.13);
\fill[black!80] (8.340,1.050) circle (0.075);
\draw[black!80,fill=black!22,line width=0.5pt] (6.680,1.210) circle (0.13);
\fill[black!80] (7.300,0.710) circle (0.075);
\fill[black!80] (7.920,0.210) circle (0.075);
\fill[black!80] (6.260,0.370) circle (0.075);
\fill[black!80] (6.880,-0.130) circle (0.075);
\node[font=\tiny,fill=white,inner sep=0.6pt,left=1.6mm] at (6.680,1.210) {102};
\node[font=\tiny,fill=white,inner sep=0.6pt,below right=1.6mm] at (7.720,1.550) {012};
\node[font=\scriptsize,text=black!60,below left=0.4mm] at (6.260,-0.130) {$x_1$};
\node[font=\scriptsize,text=black!60,right=0.4mm] at (8.340,0.550) {$x_2$};
\node[font=\scriptsize,text=black!60,above=0.4mm] at (7.100,2.050) {$x_3$};
\node[panellabel] at (7.550,-1.150) {(b) points of the box\\with sum $3$};
\draw[pth,line width=1.0pt] (9.500,0.000) -- (10.500,0.000);
\draw[pth,line width=1.0pt] (9.500,0.000) -- (10.000,0.866);
\draw[pth,line width=1.0pt] (10.500,0.000) -- (11.500,0.000);
\draw[hot,line width=1.0pt] (10.500,0.000) -- (10.000,0.866);
\draw[pth,line width=1.0pt] (10.500,0.000) -- (11.000,0.866);
\draw[pth,line width=1.0pt] (11.500,0.000) -- (11.000,0.866);
\draw[pth,line width=1.0pt] (11.500,0.000) -- (12.000,0.866);
\draw[pth,line width=1.0pt] (10.000,0.866) -- (11.000,0.866);
\draw[pth,line width=1.0pt] (10.000,0.866) -- (10.500,1.732);
\draw[pth,line width=1.0pt] (11.000,0.866) -- (12.000,0.866);
\draw[pth,line width=1.0pt] (11.000,0.866) -- (10.500,1.732);
\draw[pth,line width=1.0pt] (11.000,0.866) -- (11.500,1.732);
\draw[pth,line width=1.0pt] (12.000,0.866) -- (11.500,1.732);
\draw[pth,line width=1.0pt] (10.500,1.732) -- (11.500,1.732);
\node[lv,] at (9.500,0.000) {003};
\node[lv,fill=black!22,] at (10.500,0.000) {012};
\node[lv,] at (11.500,0.000) {021};
\node[lv,fill=black!22,] at (10.000,0.866) {102};
\node[lv,] at (11.000,0.866) {111};
\node[lv,] at (12.000,0.866) {120};
\node[lv,] at (10.500,1.732) {201};
\node[lv,] at (11.500,1.732) {210};
\node[panellabel] at (10.750,-1.150) {(c) $\Gamma((2,2,3),3)$};
\end{tikzpicture}
\caption{The bounded-composition graph $\Gamma((2,2,3),3)$: three bins of capacities $2$, $2$ and $3$, and three balls. (a) The placements $102$ and $012$. Moving one ball from bin $1$ to bin $2$ carries the first to the second, so they are adjacent. (b) The placements are the integer points $x$ with $0\le x_i\le a_i$ and $x_1+x_2+x_3=3$, which lie in a plane (shaded). (c) The same graph drawn flat, with $x_1$ increasing upward and $x_2$ to the right; every drawing of a three-bin graph in this paper follows this convention. The edge of (a) is red in (b) and (c), and its two ends are shaded.}
\label{fig:graph}
\end{figure}
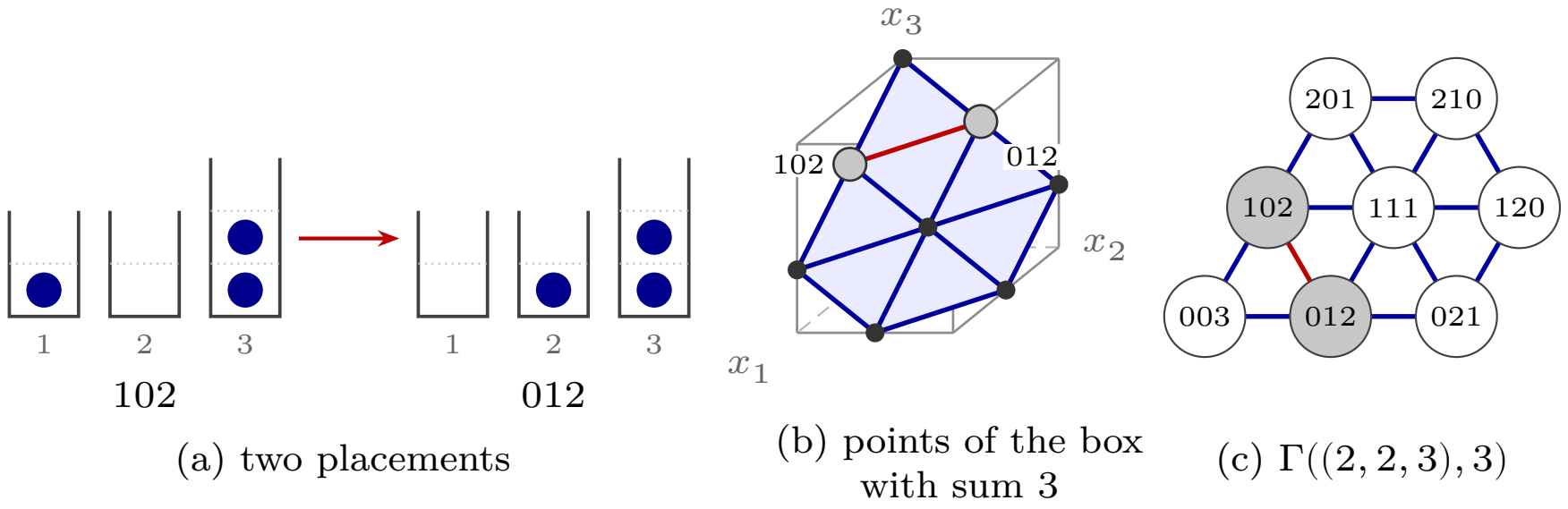

Moving one ball from one bin to another is a \emph{unit transfer}. It
changes \(x\) to \(x-e_i+e_j\) for distinct bins \(i\) and \(j\), where
\(e_i\) is the \(i\)-th unit vector. The \emph{bounded-composition
graph} \(\Gamma(a,s)\) has the bounded compositions of \(s\) as its
vertices, two of them adjacent when a unit transfer carries one to the
other. It is the Johnson graph of a multiset: take the multiset that
contains \(a_i\) copies of \(i\) for each \(i\), and read \(x\) as its
\(s\)-element submultiset with \(x_i\) copies of \(i\). Two submultisets
are adjacent when they share \(s-1\) elements, counted with
multiplicity. When every capacity is one it is the Johnson graph
\(J(d,s)\). In the figures we write a vertex whose entries are single
digits as a string of digits, so the vertex \((0,0,2)\) is \(002\).
Figure \ref{fig:graph} shows a small example.

Listing every placement so that consecutive entries differ by a single
unit transfer is a Gray-code problem, and it has been solved (Klingsberg
1982; Pruesse and Ruskey 1993; Ruskey and Savage 1996; Walsh 2000;
Vajnovszki and Vernay 2011). A listing is a Hamilton path of
\(\Gamma(a,s)\). Two natural questions remain. Can the listing close
into a cycle, so that the last placement returns to the first in one
transfer? And can its two ends be prescribed in advance? The first is a
conjecture of Ruskey and Savage, stated as the last of the three open
problems that close their 1996 paper (Ruskey and Savage 1996, Problem
(iii)). For the second, with four or more bins, Knuth states a positive
answer without proof (Knuth 2011, sec. 7.2.1.3, Exercise 63). We answer
both questions.

Both questions are trivial at the extremes. The graph is empty unless
\(0\le s\le A\). With \(s=0\) or \(s=A\) it is a single vertex, with one
bin it has at most one vertex, and with two bins and \(0\le s\le A\) it
is a path; we count a single vertex as a path. We call \(s\)
\emph{proper} when \(0<s<A\).

\textbf{Theorem 1.1 (cycle theorem).} \emph{If \(d\ge3\) and \(s\) is
proper, then \(\Gamma(a,s)\) has a Hamilton cycle.}

By the preceding paragraph every other nonempty bounded-composition
graph is a path, and a graph with \(d\ge3\) and \(s\) proper is not a
path, because it contains a triangle (Lemma 2.1). So Theorem 1.1 says
that every nonempty bounded-composition graph that is not a path has a
Hamilton cycle, which is the conjecture of Ruskey and Savage; Section
1.1 translates their notation. The three-bin case follows from a theorem
of Reay and Zamfirescu on triangular grid graphs (Section 1.1); what is
new is every number of bins from four on.

For prescribed ends, three bins and four or more bins behave
differently. A graph is \emph{Hamilton-connected} when any two distinct
vertices are the ends of a Hamilton path. The \emph{length} of a path or
cycle is its number of edges. Two vertices \(u\) and \(v\) of
\(\Gamma(a,s)\) have distance \(\tfrac12\sum_i|u_i-v_i|\) (Section 4),
so no path between them is shorter than that, and no path is longer than
the order of the graph minus one. With four or more bins every length in
between occurs.

\textbf{Theorem 1.2 (four or more bins).} \emph{Let \(d\ge4\) and let
\(s\) be proper. Then any two distinct vertices of \(\Gamma(a,s)\) are
joined by a path of every length from their distance to \(n-1\), where
\(n\) is the order of the graph. In particular \(\Gamma(a,s)\) is
Hamilton-connected.}

A graph with this property is called \emph{panconnected}. Theorem 1.2
extends the theorems that Johnson graphs are Hamilton-connected (Jiang
and Ruskey 1994) and panconnected (Heidari and Mirafzal 2019). The
statement about Hamilton paths is the one of Knuth's mentioned above,
which he makes for contingency tables with two rows (Section 1.1); we
have found no proof in print. A Hamilton path between adjacent vertices
closes to a Hamilton cycle, so Theorem 1.2 also gives Theorem 1.1 with
four or more bins, and this is how we prove that case.

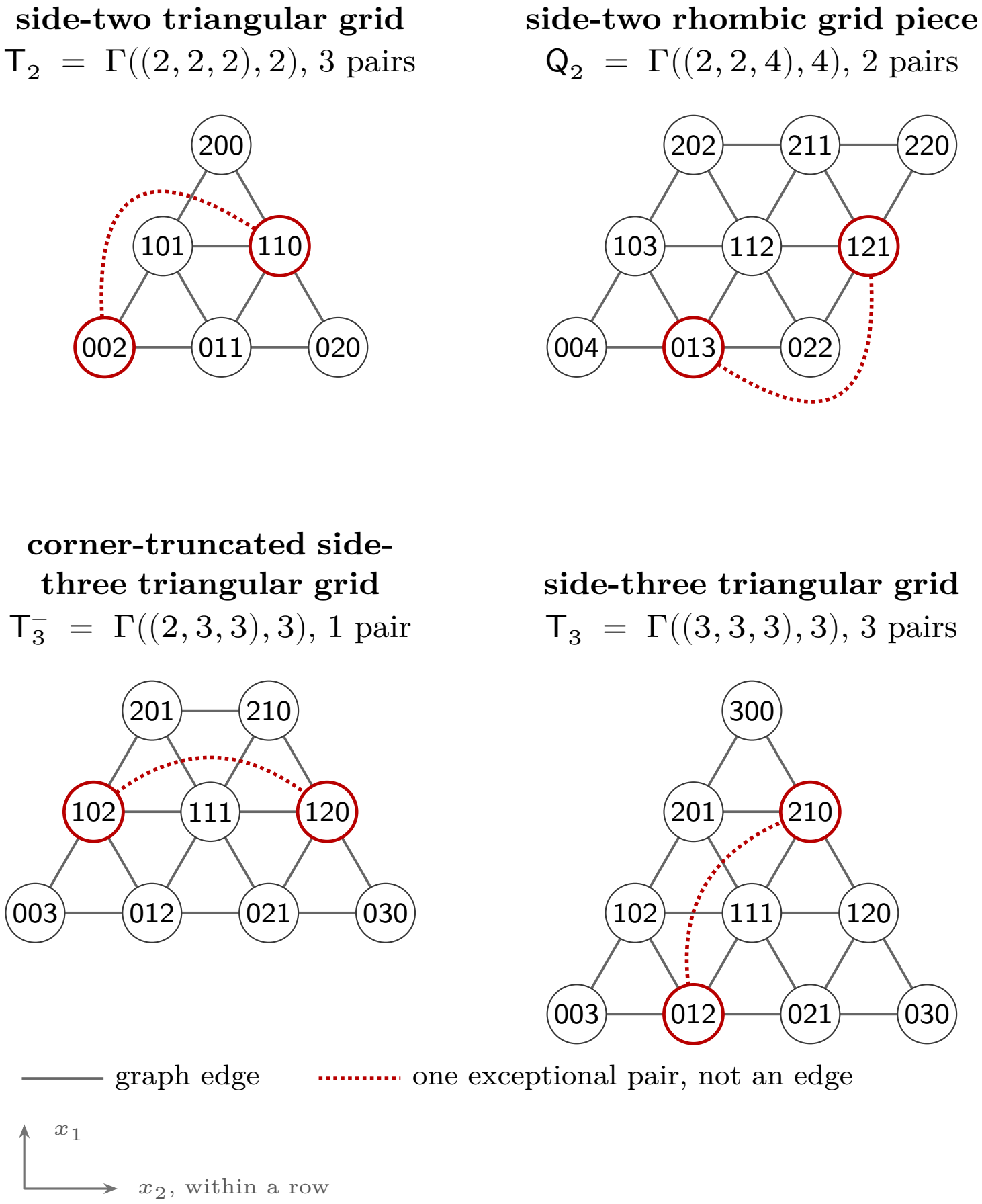
\begin{figure}[htb]
\centering
% GENERATED by make_fig_exceptional_graphs.py. Do not hand-edit.
% Vertices, edges and blocked-pair endpoints are checked before emission, and
% every blocked-pair arc is placed by a clearance search over bow heights.
\begin{tikzpicture}[x=1.15cm,y=1.15cm,
  graphedge/.style={black!60,line width=0.7pt},
  blocked/.style={red!72!black,line width=1.05pt},
  vertex/.style={circle,draw=black!78,fill=white,minimum size=5.6mm,inner sep=1pt,font=\scriptsize},
  blockedend/.style={draw=red!72!black,line width=0.9pt},
  pairtag/.style={fill=white,inner sep=1pt,font=\tiny,text=red!72!black},
  paneltitle/.style={font=\footnotesize,align=center,text width=5.4cm,anchor=south},
]
\begin{scope}[shift={(0.8369,-3.7755)}]
% Panel 1: side-two triangular grid
\coordinate (g0v002) at (0,0);
\coordinate (g0v011) at (1,0);
\coordinate (g0v020) at (2,0);
\coordinate (g0v101) at (0.5,0.866);
\coordinate (g0v110) at (1.5,0.866);
\coordinate (g0v200) at (1,1.7321);
\draw[graphedge] (g0v002) -- (g0v011);
\draw[graphedge] (g0v002) -- (g0v101);
\draw[graphedge] (g0v011) -- (g0v020);
\draw[graphedge] (g0v011) -- (g0v101);
\draw[graphedge] (g0v011) -- (g0v110);
\draw[graphedge] (g0v020) -- (g0v110);
\draw[graphedge] (g0v101) -- (g0v110);
\draw[graphedge] (g0v101) -- (g0v200);
\draw[graphedge] (g0v110) -- (g0v200);
\draw[blocked,densely dotted] (0,0) .. controls (-0.15,1.4145) and (0.35,1.7032) .. (1.5,0.866);
\node[vertex,blockedend] at (0,0) {$\mathsf{002}$};
\node[vertex] at (1,0) {$\mathsf{011}$};
\node[vertex] at (2,0) {$\mathsf{020}$};
\node[vertex] at (0.5,0.866) {$\mathsf{101}$};
\node[vertex,blockedend] at (1.5,0.866) {$\mathsf{110}$};
\node[vertex] at (1,1.7321) {$\mathsf{200}$};
\end{scope}
\node[paneltitle] at (1.7435,-1.6) {\textbf{side-two triangular grid}\\[1pt]$\mathsf{T}_2=\Gamma((2,2,2),2)$, 3 pairs};
\begin{scope}[shift={(4.8804,-3.7755)}]
% Panel 2: side-two rhombic grid piece
\coordinate (g1v004) at (0,0);
\coordinate (g1v013) at (1,0);
\coordinate (g1v022) at (2,0);
\coordinate (g1v103) at (0.5,0.866);
\coordinate (g1v112) at (1.5,0.866);
\coordinate (g1v121) at (2.5,0.866);
\coordinate (g1v202) at (1,1.7321);
\coordinate (g1v211) at (2,1.7321);
\coordinate (g1v220) at (3,1.7321);
\draw[graphedge] (g1v004) -- (g1v013);
\draw[graphedge] (g1v004) -- (g1v103);
\draw[graphedge] (g1v013) -- (g1v022);
\draw[graphedge] (g1v013) -- (g1v103);
\draw[graphedge] (g1v013) -- (g1v112);
\draw[graphedge] (g1v022) -- (g1v112);
\draw[graphedge] (g1v022) -- (g1v121);
\draw[graphedge] (g1v103) -- (g1v112);
\draw[graphedge] (g1v103) -- (g1v202);
\draw[graphedge] (g1v112) -- (g1v121);
\draw[graphedge] (g1v112) -- (g1v202);
\draw[graphedge] (g1v112) -- (g1v211);
\draw[graphedge] (g1v121) -- (g1v211);
\draw[graphedge] (g1v121) -- (g1v220);
\draw[graphedge] (g1v202) -- (g1v211);
\draw[graphedge] (g1v211) -- (g1v220);
\draw[blocked,densely dotted] (1,0) .. controls (2.15,-0.8372) and (2.65,-0.5485) .. (2.5,0.866);
\node[vertex] at (0,0) {$\mathsf{004}$};
\node[vertex,blockedend] at (1,0) {$\mathsf{013}$};
\node[vertex] at (2,0) {$\mathsf{022}$};
\node[vertex] at (0.5,0.866) {$\mathsf{103}$};
\node[vertex] at (1.5,0.866) {$\mathsf{112}$};
\node[vertex,blockedend] at (2.5,0.866) {$\mathsf{121}$};
\node[vertex] at (1,1.7321) {$\mathsf{202}$};
\node[vertex] at (2,1.7321) {$\mathsf{211}$};
\node[vertex] at (3,1.7321) {$\mathsf{220}$};
\end{scope}
\node[paneltitle] at (6.3804,-1.6) {\textbf{side-two rhombic grid piece}\\[1pt]$\mathsf{Q}_2=\Gamma((2,2,4),4)$, 2 pairs};
\begin{scope}[shift={(0.2435,-8.6179)}]
% Panel 3: corner-truncated side-three triangular grid
\coordinate (g2v003) at (0,0);
\coordinate (g2v012) at (1,0);
\coordinate (g2v021) at (2,0);
\coordinate (g2v030) at (3,0);
\coordinate (g2v102) at (0.5,0.866);
\coordinate (g2v111) at (1.5,0.866);
\coordinate (g2v120) at (2.5,0.866);
\coordinate (g2v201) at (1,1.7321);
\coordinate (g2v210) at (2,1.7321);
\draw[graphedge] (g2v003) -- (g2v012);
\draw[graphedge] (g2v003) -- (g2v102);
\draw[graphedge] (g2v012) -- (g2v021);
\draw[graphedge] (g2v012) -- (g2v102);
\draw[graphedge] (g2v012) -- (g2v111);
\draw[graphedge] (g2v021) -- (g2v030);
\draw[graphedge] (g2v021) -- (g2v111);
\draw[graphedge] (g2v021) -- (g2v120);
\draw[graphedge] (g2v030) -- (g2v120);
\draw[graphedge] (g2v102) -- (g2v111);
\draw[graphedge] (g2v102) -- (g2v201);
\draw[graphedge] (g2v111) -- (g2v120);
\draw[graphedge] (g2v111) -- (g2v201);
\draw[graphedge] (g2v111) -- (g2v210);
\draw[graphedge] (g2v120) -- (g2v210);
\draw[graphedge] (g2v201) -- (g2v210);
\draw[blocked,densely dotted] (0.5,0.866) .. controls (1.1667,1.486) and (1.8333,1.486) .. (2.5,0.866);
\node[vertex] at (0,0) {$\mathsf{003}$};
\node[vertex] at (1,0) {$\mathsf{012}$};
\node[vertex] at (2,0) {$\mathsf{021}$};
\node[vertex] at (3,0) {$\mathsf{030}$};
\node[vertex,blockedend] at (0.5,0.866) {$\mathsf{102}$};
\node[vertex] at (1.5,0.866) {$\mathsf{111}$};
\node[vertex,blockedend] at (2.5,0.866) {$\mathsf{120}$};
\node[vertex] at (1,1.7321) {$\mathsf{201}$};
\node[vertex] at (2,1.7321) {$\mathsf{210}$};
\end{scope}
\node[paneltitle] at (1.7435,-6.4424) {\textbf{corner-truncated side-three triangular grid}\\[1pt]$\mathsf{T}_3^-=\Gamma((2,3,3),3)$, 1 pair};
\begin{scope}[shift={(4.8804,-9.4839)}]
% Panel 4: side-three triangular grid
\coordinate (g3v003) at (0,0);
\coordinate (g3v012) at (1,0);
\coordinate (g3v021) at (2,0);
\coordinate (g3v030) at (3,0);
\coordinate (g3v102) at (0.5,0.866);
\coordinate (g3v111) at (1.5,0.866);
\coordinate (g3v120) at (2.5,0.866);
\coordinate (g3v201) at (1,1.7321);
\coordinate (g3v210) at (2,1.7321);
\coordinate (g3v300) at (1.5,2.5981);
\draw[graphedge] (g3v003) -- (g3v012);
\draw[graphedge] (g3v003) -- (g3v102);
\draw[graphedge] (g3v012) -- (g3v021);
\draw[graphedge] (g3v012) -- (g3v102);
\draw[graphedge] (g3v012) -- (g3v111);
\draw[graphedge] (g3v021) -- (g3v030);
\draw[graphedge] (g3v021) -- (g3v111);
\draw[graphedge] (g3v021) -- (g3v120);
\draw[graphedge] (g3v030) -- (g3v120);
\draw[graphedge] (g3v102) -- (g3v111);
\draw[graphedge] (g3v102) -- (g3v201);
\draw[graphedge] (g3v111) -- (g3v120);
\draw[graphedge] (g3v111) -- (g3v201);
\draw[graphedge] (g3v111) -- (g3v210);
\draw[graphedge] (g3v120) -- (g3v210);
\draw[graphedge] (g3v201) -- (g3v210);
\draw[graphedge] (g3v201) -- (g3v300);
\draw[graphedge] (g3v210) -- (g3v300);
\draw[blocked,densely dotted] (1,0) .. controls (0.7964,0.8874) and (1.1297,1.4647) .. (2,1.7321);
\node[vertex] at (0,0) {$\mathsf{003}$};
\node[vertex,blockedend] at (1,0) {$\mathsf{012}$};
\node[vertex] at (2,0) {$\mathsf{021}$};
\node[vertex] at (3,0) {$\mathsf{030}$};
\node[vertex] at (0.5,0.866) {$\mathsf{102}$};
\node[vertex] at (1.5,0.866) {$\mathsf{111}$};
\node[vertex] at (2.5,0.866) {$\mathsf{120}$};
\node[vertex] at (1,1.7321) {$\mathsf{201}$};
\node[vertex,blockedend] at (2,1.7321) {$\mathsf{210}$};
\node[vertex] at (1.5,2.5981) {$\mathsf{300}$};
\end{scope}
\node[paneltitle] at (6.3804,-6.4424) {\textbf{side-three triangular grid}\\[1pt]$\mathsf{T}_3=\Gamma((3,3,3),3)$, 3 pairs};
\node[font=\scriptsize,anchor=west] at (0,-10.0274) {
  \tikz[baseline=-0.5ex]\draw[graphedge] (0,0)--(0.7,0); graph edge\qquad
  \tikz[baseline=-0.5ex]\draw[blocked,densely dotted] (0,0)--(0.7,0); one exceptional pair, not an edge};
\draw[black!55,-{Stealth[length=4pt]},line width=0.6pt] (0.15,-10.9774) -- (0.15,-10.4274);
\node[font=\tiny,text=black!65,anchor=west] at (0.28,-10.4974) {$x_1$};
\draw[black!55,-{Stealth[length=4pt]},line width=0.6pt] (0.15,-10.9774) -- (0.95,-10.9774);
\node[font=\tiny,text=black!65,anchor=west] at (1.00,-10.9774) {$x_2$, within a row};
\end{tikzpicture}
\caption{The four graphs that have exceptional pairs, each drawn with one of its pairs. The two ringed vertices are
the pair, and the red dotted arc joining them is not an edge. The other exceptional pairs of a panel
are the images of the one drawn under the permutations of the coordinates of equal capacity, and Table 1 in
Section 2.2 lists all nine. Each of these graphs also has corridor pairs, which Table 1 does not
list.}
\label{fig:exceptional-graphs}
\end{figure}

With three bins some pairs of vertices are not the ends of a Hamilton
path. The vertices of \(\Gamma(a,s)\) then fall into rows: a \emph{row}
is the set of vertices in which one chosen coordinate has a given value,
and it is \emph{internal} when that coordinate takes both a smaller and
a larger value elsewhere in the graph. Two vertices form a
\emph{corridor pair} when they are the only vertices of an internal row
(Definition 2.4). Deleting a corridor pair separates the rows below it
from the rows above, so the two vertices are not the ends of a Hamilton
path (Proposition 5.1); conversely, every pair whose deletion
disconnects a three-bin graph is a corridor pair (Proposition 5.3). The
other obstructions are the \emph{exceptional pairs}: nine pairs on four
small graphs, with 6, 9, 9 and 10 vertices, which Table 1 of Section 2.2
lists, together with their copies obtained by permuting the bins,
exchanging balls with empty places, and shifting coordinates (Definition
2.5). Figure \ref{fig:exceptional-graphs} draws the four graphs, with
one pair on each. A pair is \emph{blocked} when it is a corridor pair or
an exceptional pair (Definition 2.6).

\textbf{Theorem 1.3 (three bins).} \emph{If \(d=3\) and \(s\) is proper,
then two distinct vertices of \(\Gamma(a,s)\) are the ends of a Hamilton
path if and only if they do not form a blocked pair.}

The smallest graph with a blocked pair is \(\Gamma((1,1,2),2)\), the
diamond \(K_4-e\): its two vertices of degree three, \(011\) and
\(101\), form the internal row \(x_3=1\), a corridor pair. So the
hypothesis \(d\ge4\) in Theorem 1.2 cannot be dropped. The difference
between Theorems 1.2 and 1.3 is one of connectivity. For every \(d\ge3\)
and proper \(s\), the graph \(\Gamma(a,s)\) is Hamilton-connected if and
only if no two vertices disconnect it (Theorem 7.3). With four or more
bins no two vertices do. With three bins the graph is a convex piece of
the plane triangular lattice, and two vertices disconnect it exactly
when they form a corridor pair. An exceptional pair does not disconnect
its graph, but every graph with an exceptional pair also has a corridor
pair (Section 7.1). So exceptional pairs matter for the question of
which pairs are the ends of a Hamilton path, but not for whether the
graph is Hamilton-connected.

With three bins Hamilton-connectedness has a numerical test. Apart from
the triangle, which arises when \(s=1\) or \(s=A-1\), a three-bin graph
with \(s\) proper fails to be Hamilton-connected exactly when all the
balls, or all the empty places, fit in one bin, that is, when \(s\) or
\(A-s\) is at most some capacity (Corollary 7.2). When it has at least
four vertices, Hamilton-connectedness is also equivalent to
3-connectedness and to minimum degree at least three (Corollary 7.4), an
equivalence that is special to this family. With three bins an edge lies
on a Hamilton cycle unless its ends form a corridor pair, and with four
or more bins every edge does, so the graph is \emph{edge-Hamiltonian}
(Corollary 7.7).

Theorem 1.2 applies to a classical family. The permutations of
\(\{1,\ldots,n\}\) with \(s\) inversions correspond, through their
inversion tables, to the bounded compositions of \(s\) with capacity
vector \((1,2,\ldots,n-1)\), and a unit transfer is the elementary move
on inversion tables, which raises one entry by one and lowers another by
one (Walsh 2000; Effler and Ruskey 2003). So for \(n\ge5\) these
permutations can be listed with consecutive inversion tables one move
apart, beginning and ending at any two prescribed permutations
(Corollary 7.6).

The theorems also give cycles of every length. A graph is
\emph{vertex-pancyclic} when every vertex lies on a cycle of every
length from three to the order of the graph.

\textbf{Theorem 1.4 (vertex-pancyclicity).} \emph{If \(d\ge3\) and \(s\)
is proper, then \(\Gamma(a,s)\) is vertex-pancyclic.}

With three bins Theorem 1.4 is a case of a theorem of Gordon, Orlovich
and Werner on triangular grid graphs (Section 1.1). We deduce it, for
every number of bins, from Theorem 1.1 and the next theorem.

\textbf{Theorem 1.5 (path lengths).} \emph{Let \(u\) and \(v\) be
distinct vertices of a bounded-composition graph, with any number of
bins. If there is a path of length \(\ell\) from \(u\) to \(v\), then
there is a path from \(u\) to \(v\) of every length from their distance
to \(\ell\).}

So the lengths that occur have no gaps, for blocked pairs as well. With
at least three bins and a proper sum, the largest length is one less
than the order of the graph, unless \(d=3\) and the pair is blocked, and
Proposition 7.12 gives the largest length for the blocked pairs.

Apart from the three-bin case of Theorem 1.1 and two special families
described in Section 1.1 (every capacity one; sum two with every
capacity at least two), we found no earlier theorem closing
bounded-composition graphs into cycles, and apart from the first of
those families no earlier proof characterizing which pairs of vertices
are the ends of a Hamilton path.

\emph{How the proofs go.} Section 2 introduces notation. Part I
(Sections 3 and 4) proves Theorems 1.1 and 1.2. With three bins, an
induction gives a Hamilton path between any two vertices of an extreme
row, that is, of the first or the last row for one coordinate, and two
neighbors in such a row then close up to a Hamilton cycle. With four or
more bins, we cut the graph between \(u\) and \(v\) into two smaller
bounded-composition graphs. A path from \(u\) visits some vertices of
the first half, crosses once, and is completed to \(v\) in the second
half by induction; short paths and one case with four bins are built
directly. Part II (Sections 5 and 6) proves Theorem 1.3. Blocked pairs
fail by a direct argument. For any other pair we build a Hamilton path
that covers the rows on the side of \(u\), traverses the rows between
\(u\) and \(v\) one by one, and covers the rows on the side of \(v\); a
few positions of \(u\) and \(v\) need a separate argument. Part III
derives the consequences, among them Theorems 1.4 and 1.5 (Section 7),
describes the computation and the formal verification (Section 8), and
collects open questions (Section 9).

\hypertarget{related-work}{%
\subsection{1.1. Related work}\label{related-work}}

\emph{Gray codes.} Klingsberg gave unit-transfer listings for
unrestricted compositions of fixed length (Klingsberg 1982). Pruesse and
Ruskey reached \(\Gamma(a,s)\) as the graph of the \(s\)-element ideals
of a disjoint union of chains of sizes \(a_1,\ldots,a_d\), two ideals
adjacent when they differ in two elements. They gave a Hamilton path in
it, as a case of their theorem for series-parallel posets, and noted
that with two chains the graph is itself a path, so that the path cannot
always be closed (Pruesse and Ruskey 1993). Ruskey and Savage treated
arbitrary capacities (Ruskey and Savage 1996), and they closed their
paper with the conjecture that Theorem 1.1 proves: ``We believe that
there is a Hamilton cycle in \(G(k;\mathbf n)\) whenever \(t>1\)''
(Ruskey and Savage 1996, Problem (iii), p.~500). Their graph
\(G(k;\mathbf n)\) is \(\Gamma(a,s)\) with \(t+1\) bins, capacity vector
\(a=\mathbf n\) and sum \(s=k\), so \(t>1\) means at least three bins;
at the two sums that are not proper the graph is a single vertex, as
they note (Ruskey and Savage 1996, 493--94). Walsh gave a loop-free
listing (Walsh 2000), Takaoka another listing with a bounded amount of
work per step (Takaoka 2015), and Vajnovszki and Vernay extended this
line to sums lying in an interval, where consecutive entries differ
either by a unit transfer or by a unit change in one coordinate
(Vajnovszki and Vernay 2011). That graph is itself a bounded-composition
graph with one more bin, so our theorems apply to it (Corollary 7.5).
None of these papers states that the listing can be closed or that its
ends can be prescribed. The survey of Mütze gives the broader Gray-code
setting (Mütze 2023).

\emph{Johnson graphs.} The Hamilton-connectedness of the Johnson graph
\(J(d,s)\) was proved in 1994 by Jiang and Ruskey, and recorded in the
same year by Knor; Alspach later gave a short direct proof (Jiang and
Ruskey 1994; Knor 1994; Alspach 2013). Heidari and Mirafzal proved that
Johnson graphs are panconnected (Heidari and Mirafzal 2019), and Park
studies their paired path covers (Park 2026). By Theorems 1.2 and 1.3,
blocked pairs occur only with three bins, and then only once a capacity
exceeds one. When every capacity is one, Hamilton-connectedness also
follows from a theorem of Naddef and Pulleyblank on the graphs of
\(0/1\) polyhedra (Naddef and Pulleyblank 1981), an argument that does
not extend in general to larger capacities.

\emph{Token graphs and multiset graphs.} The token-graph literature
places \(k\) tokens on the vertices of a host graph and moves one token
along an edge at a time. Over the complete graph \(K_d\) its
constructions are graphs \(\Gamma(a,k)\) of three kinds. If all the
capacities are one, we get the \(k\)-token graph of \(K_d\), which is
\(J(d,k)\); if all the capacities are equal, we get the generalized
token graph of Song and coauthors (Song et al. 2026); and capacities
that never restrict a placement give the \(k\)-multiset graph
\(M_k(K_d)\) (Rivera and Trujillo-Negrete 2021), also called the reduced
power (Hammack and Smith 2017) and the supertoken graph (Baskoro et al.
2025). The results of these papers are structural and spectral (Song et
al. 2025; M. A. Reyes et al. 2025; Mónica A. Reyes, Dalfó, and Fiol
2026). For a graph \(G\), the vertices of \(M_k(G)\) are the
\(k\)-element multisets of vertices of \(G\), two of them adjacent when
one element moves along an edge of \(G\). Rivera and Trujillo-Negrete
give a Hamilton cycle in \(M_2(K_d)\) and ask, as the first of their
open problems, whether Hamiltonicity of \(G\) implies Hamiltonicity of
\(M_k(G)\) for \(k>2\) (Rivera and Trujillo-Negrete 2021, Open problem
1). Theorem 1.1 settles the case \(G=K_d\): \(M_k(K_d)\) has a Hamilton
cycle for every \(d\ge3\) and every positive integer \(k\), and Theorems
1.2 and 1.3 determine which pairs of its vertices are the ends of a
Hamilton path. The generalized Johnson graphs and the simplicial rook
graphs have other adjacencies, and a Hamilton cycle in either does not
give a unit-transfer cycle here (Chen and Lih 1987; Merino, Mütze, and
Namrata 2025; Ahadi, Mollahajiaghaei, and Dehghan 2022).

\emph{Triangular grid graphs.} With three bins, \(\Gamma(a,s)\) is a
2-connected \emph{triangular grid graph}, a finite induced subgraph of
the triangular grid, and it is \emph{linearly convex}: every line of the
grid meets it in consecutive points, if at all (Remark 7.13). Reay and
Zamfirescu proved that every such graph is Hamiltonian, with one
exception shaped like a six-pointed star (Reay and Zamfirescu 2000).
Gordon, Orlovich and Werner strengthened this, with the same exception,
to full cycle extendability, which gives vertex-pancyclicity (Gordon,
Orlovich, and Werner 2008, Cor. 2). So with three bins Theorem 1.1 is a
case of the first theorem and Theorem 1.4 a case of the second (Section
7.3).

Theorem 1.3 is the triangular counterpart of the theorem of Itai,
Papadimitriou and Szwarcfiter on Hamilton paths in rectangular grid
graphs (Itai, Papadimitriou, and Szwarcfiter 1982, Thm. 3.2). Their
obstructions are a color-parity condition, ends that separate the graph
in rectangles of width one or two, and one family of rectangles of width
three and even length. The parity condition cannot arise here, because a
proper three-bin graph contains a triangle (Lemma 2.1) and so is not
bipartite.

\emph{Path lengths.} The \emph{square} of a graph \(H\) has the same
vertices, and it joins two of them when their distance in \(H\) is one
or two. Fleischner proved for squares of graphs what Theorem 1.5 states
for bounded-composition graphs: if a square contains a path of length
\(\ell\) from \(u\) to \(v\), it contains one of every length from their
distance to \(\ell\) (Fleischner 1976, Theorem 6). If some capacity is
one, \(\Gamma(a,s)\) is a square, so in this case Theorem 1.5 is
contained in his theorem; in general it is not a square (Remark 7.14).
Shi, Walsh and Yu considered a 2-connected plane graph in which every
face other than the outer one is bounded by a triangle. They proved that
if two vertices on its outer cycle are the ends of a Hamilton path, they
are joined by paths of every length from their distance to the order
minus one (Shi, Walsh, and Yu 2025, Lemma 3.1). Proper three-bin graphs
are of this kind (Remark 7.13), so with three bins their lemma gives
Theorem 1.5 for the pairs on the boundary of the drawing that are the
ends of a Hamilton path.

While this paper was being prepared, a partial proof of the same
conjecture of Ruskey and Savage was announced by Lauff, in joint work
with Felsner, by a different method: constructions of rhombic strips in
certain Cartesian products of posets.\footnote{R. Lauff, ``Rhombic
  Strips of Graded Posets'', talk at the 43rd Kolloquium über
  Kombinatorik, Berlin, 13 November 2026; abstract at
  \url{https://kolkom26.zib.de/\#talk-lauff-rhombic-strips}.} We know of
no manuscript, and the abstract of the talk does not mention prescribed
ends. Rhombic strips were introduced by Akitaya, Cardinal, Felsner,
Kleist and Lauff (Akitaya et al. 2025).

\emph{Contingency tables.} A \(2\times d\) contingency table is a matrix
of nonnegative integers with two rows and prescribed row and column
sums. With column sums \(a\) and first row sum \(s\), its first row is a
vertex of \(\Gamma(a,s)\), and it determines the second row, since the
column sums are fixed. The move that adds one to two entries and
subtracts one from two others in a \(2\times2\) submatrix is then a unit
transfer in the first row. Knuth asks for a listing of all contingency
tables that changes exactly four entries at each step, and his answer
works with these moves. Writing \(m\) and \(n\) for the numbers of rows
and columns, and \(G\) for the graph of the moves, the answer includes
this sentence: ``When \(m = 2\) and \(n \ge 4\) we can show,
inductively, that \(G\) actually has Hamiltonian paths from any vertex
to any other'' (Knuth 2011, sec. 7.2.1.3, Exercises 62(a) and 63,
pp.~385, 736). For positive column sums and a proper first-row sum, this
is the Hamilton-connectedness part of Theorem 1.2. The answer gives no
proof, and for three columns it claims less: every table is the first
vertex of Hamilton paths with at least two different last vertices.
Earlier work on this move concerns connectivity (Anstee 1983, Cor. 2.4;
Brualdi 2006, Cor. 4.4.7) and random sampling (Diaconis and Sturmfels
1998, Remark 3.4). A published claim that the skeleton of every 2-way
transportation polytope is Hamiltonian (Salman and Ibrahim 2019)
concerns the graph of the real polytope, which is a different graph.

\hypertarget{preliminaries}{%
\section{2. Preliminaries}\label{preliminaries}}

\emph{This section introduces notation: the graph and its conventions,
the rows of a three-bin graph (Section 2.1), the blocked pairs of
Theorem 1.3 (Section 2.2), the cuts used in Section 4 (Section 2.3), and
strips (Section 2.4). Sections 3 and 6 depend on Section 2.1 throughout,
Section 2.2 is needed from Section 3 on, Section 2.3 only in Section 4,
and Section 2.4 in Lemma 4.5 and Section 6.}

For a capacity vector \(a=(a_1,\ldots,a_d)\) of positive integers, put
\(A=\sum_i a_i\). We call \([0,a_1]\times\cdots\times[0,a_d]\) the
\emph{box}, and the set of its lattice points with coordinate sum \(s\),

\[
 \left\{x\in\mathbb Z^d:
 0\le x_i\le a_i,\ \sum_i x_i=s\right\},
 \tag{2.1}
\]

its \emph{level} \(s\), as in the middle levels of the hypercube. The
bounded-composition graph \(\Gamma(a,s)\) has the level \(s\) as its
vertex set, and two vertices \(x\) and \(x'\) are adjacent, written
\(x\sim x'\), when

\[
 x'-x=e_j-e_i
 \tag{2.2}
\]

for distinct \(i,j\). As in Section 1, we write the vertex \((0,1,3)\)
as \(013\) when its entries are single digits.

Every capacity is positive, as in Section 1. When a construction below
produces a bin of capacity zero, as cutting the graph does, we delete
that bin, so \(d\) always counts the bins of positive capacity. The sum
\(s\) is \emph{proper} when \(0<s<A\), and we call \(\Gamma(a,s)\) a
\emph{proper three-bin graph} when \(d=3\) and \(s\) is proper. Paths
and cycles are simple, a single vertex counts as a path, and a Hamilton
cycle has length at least three. The \emph{complement map}

\[
 x\mapsto a-x
 \tag{2.3}
\]

exchanges balls and empty places, and it is a graph isomorphism from
\(\Gamma(a,s)\) to \(\Gamma(a,A-s)\).

Different capacity vectors and sums can give the same graph. We call a
capacity vector together with a sum a \emph{presentation} of the graph
it produces. On a nonempty \(\Gamma(a,s)\), coordinate \(i\) takes every
value from \(\max(0,s-(A-a_i))\) to \(\min(a_i,s)\). \emph{Active
normalization} subtracts from each coordinate its least value. The
result is an isomorphic bounded-composition graph in which each capacity
is the number of values of its coordinate minus one, so every coordinate
takes every value from zero to its capacity. A presentation is
\emph{actively normalized} when active normalization leaves it
unchanged, that is, when \(a_i\le s\le A-a_i\) for every \(i\). For
example, \(\Gamma((2,2,7),2)\) normalizes to \(\Gamma((2,2,2),2)\). The
\emph{standard isomorphisms} between presentations are the compositions
of three kinds of map: a permutation of the coordinates, the complement
map (2.3), and active normalization.

\textbf{Lemma 2.1 (triangles).} \emph{Let \(d\ge3\) and \(s\) be proper.
Then every vertex of \(\Gamma(a,s)\) has a neighbor, and every edge lies
in a triangle; in particular \(\Gamma(a,s)\) is not a path. If \(s=1\)
or \(s=A-1\), it is the complete graph \(K_d\).}

\emph{Proof.} Let \(x\) be a vertex. Since \(0<s<A\), some bin of \(x\)
is not empty and some bin is not full. If some bin is full, a ball can
move from it to a bin that is not full; otherwise no bin is full, and a
ball can move from a nonempty bin to any other bin. So \(x\) has a
neighbor. Now let \(xy\) be an edge, say \(y=x-e_i+e_j\), and choose a
bin \(k\) other than \(i\) and \(j\), which exists because \(d\ge3\). If
\(x_k<a_k\), the vertex \(x-e_i+e_k\) is adjacent to \(x\) and to \(y\).
If \(x_k=a_k\), the vertex \(x-e_k+e_j\) is adjacent to both. If
\(s=1\), the vertices are the \(d\) unit vectors \(e_i\), any two of
which are adjacent, and by the complement map (2.3) the graph is also
\(K_d\) when \(s=A-1\). \(\blacksquare\)

\hypertarget{views-and-rows}{%
\subsection{2.1. Views and rows}\label{views-and-rows}}

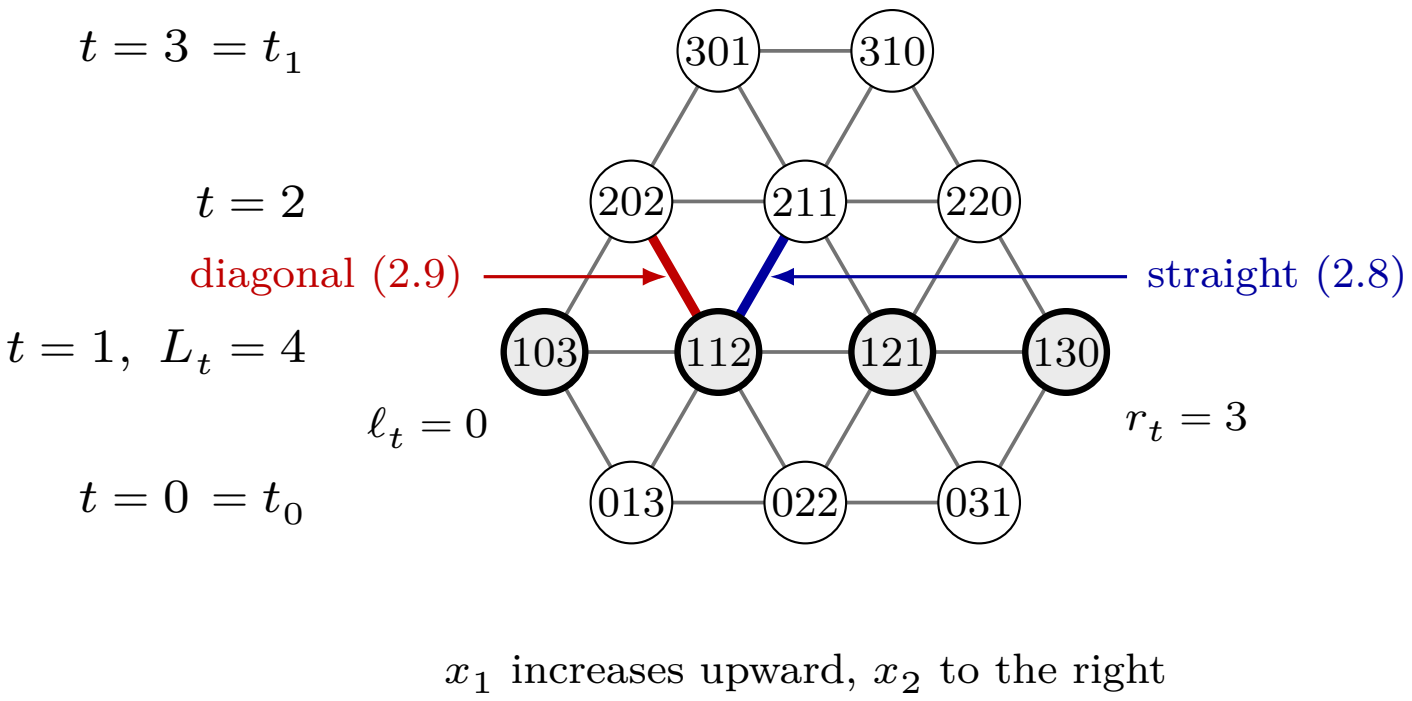
\begin{figure}[tbp]
\centering
% GENERATED by make_fig_row_anatomy.py — do not edit by hand.
\begin{tikzpicture}[scale=1.150,
  ravtx/.style={circle,draw=black,fill=white,inner sep=0pt,minimum size=0.54cm,font=\scriptsize},
  rahv/.style={circle,draw=black,very thick,fill=black!8,inner sep=0pt,minimum size=0.54cm,font=\scriptsize},
  raed/.style={draw=black!55,line width=0.7pt},
  raper/.style={draw=black!75,line width=1.5pt},
  ramvs/.style={draw=blue!62!black,line width=1.8pt},
  ramvd/.style={draw=red!75!black,line width=1.8pt},
  ralead/.style={-{Latex[length=1.6mm]},line width=0.6pt,shorten >=1.5pt},
  rarl/.style={font=\footnotesize,anchor=east},
  raan/.style={font=\scriptsize},
  rabr/.style={decorate,decoration={brace,amplitude=4pt,mirror},draw=black!70}]
\draw[raed] (1.000,0.000) -- (2.000,0.000);
\draw[raed] (1.000,0.000) -- (0.500,0.866);
\draw[raed] (1.000,0.000) -- (1.500,0.866);
\draw[raed] (2.000,0.000) -- (3.000,0.000);
\draw[raed] (2.000,0.000) -- (1.500,0.866);
\draw[raed] (2.000,0.000) -- (2.500,0.866);
\draw[raed] (3.000,0.000) -- (2.500,0.866);
\draw[raed] (3.000,0.000) -- (3.500,0.866);
\draw[raed] (0.500,0.866) -- (1.500,0.866);
\draw[raed] (0.500,0.866) -- (1.000,1.732);
\draw[raed] (1.500,0.866) -- (2.500,0.866);
\draw[raed] (1.500,0.866) -- (1.000,1.732);
\draw[raed] (1.500,0.866) -- (2.000,1.732);
\draw[raed] (2.500,0.866) -- (3.500,0.866);
\draw[raed] (2.500,0.866) -- (2.000,1.732);
\draw[raed] (2.500,0.866) -- (3.000,1.732);
\draw[raed] (3.500,0.866) -- (3.000,1.732);
\draw[raed] (1.000,1.732) -- (2.000,1.732);
\draw[raed] (1.000,1.732) -- (1.500,2.598);
\draw[raed] (2.000,1.732) -- (3.000,1.732);
\draw[raed] (2.000,1.732) -- (1.500,2.598);
\draw[raed] (2.000,1.732) -- (2.500,2.598);
\draw[raed] (3.000,1.732) -- (2.500,2.598);
\draw[raed] (1.500,2.598) -- (2.500,2.598);
\draw[ramvs] (1.500,0.866) -- (2.000,1.732);
\draw[ramvd] (1.500,0.866) -- (1.000,1.732);
\node[ravtx] at (1.000,0.000) {013};
\node[ravtx] at (2.000,0.000) {022};
\node[ravtx] at (3.000,0.000) {031};
\node[rahv] at (0.500,0.866) {103};
\node[rahv] at (1.500,0.866) {112};
\node[rahv] at (2.500,0.866) {121};
\node[rahv] at (3.500,0.866) {130};
\node[ravtx] at (1.000,1.732) {202};
\node[ravtx] at (2.000,1.732) {211};
\node[ravtx] at (3.000,1.732) {220};
\node[ravtx] at (1.500,2.598) {301};
\node[ravtx] at (2.500,2.598) {310};
\node[rarl] at (-0.750,0.000) {$t=0\,=t_0$};
\node[rarl] at (-0.750,0.866) {$t=1,\ L_t=4$};
\node[rarl] at (-0.750,1.732) {$t=2$};
\node[rarl] at (-0.750,2.598) {$t=3\,=t_1$};
\node[raan] at (-0.171,0.431) {$\ell_t=0$};
\node[raan] at (4.192,0.465) {$r_t=3$};
\node[raan,anchor=east,text=red!75!black] (dlab) at (0.150,1.299) {diagonal (2.9)};
\draw[ralead,red!75!black] (dlab.east) -- (1.250,1.299);
\node[raan,anchor=west,text=blue!62!black] (slab) at (3.850,1.299) {straight (2.8)};
\draw[ralead,blue!62!black] (slab.west) -- (1.750,1.299);
\node[raan,anchor=north] at (2.000,-0.750) {$x_1$ increases upward, $x_2$ to the right};
\end{tikzpicture}
\caption{The notation of Section 2.1 on $\Gamma((3,3,3),4)$, in the view with row coordinate $1$
and column coordinate $2$. Rows run from $t_0$ to $t_1$ by (2.4). The shaded row is internal; it is
marked with the column values $\ell_t$ and $r_t$ of its first and last vertex and with its length
$L_t$, from (2.5). From $112$ the straight rung (2.8) to $211$ moves a ball from bin 3 to bin 1 and keeps the
column value $x_2=1$, and the diagonal rung (2.9) to $202$ moves a ball from bin 2 to bin 1 and
lowers it to $0$. Both rungs slope in the drawing; their names refer
to the column value.}
\label{fig:row-anatomy}
\end{figure}

With three bins the graph can be drawn in the plane. The triples with
sum \(s\) form a triangular lattice, the unit transfers are its edges,
and the capacities select a convex piece of it. Each bin gives one
family of parallel lines of the lattice, the lines on which \(x_i\) is
constant, and the bounds \(0\le x_i\le a_i\) keep the graph in the band
between two of them. So the vertices are the lattice points that lie in
all three bands. In an actively normalized presentation \(x_i\) takes
every value from \(0\) to \(a_i\), so the graph meets \(a_i+1\) lines of
the family of bin \(i\), and the capacity \(a_i\) is the width of the
graph across that family. We describe that piece by rows: one coordinate
indexes the rows, and a second gives the place within a row. Figure
\ref{fig:row-anatomy} shows the notation on \(\Gamma((3,3,3),4)\).

Let \(\Gamma(a,s)\) be a proper three-bin graph. A \emph{view} is an
ordering \((i,j,k)\) of the three coordinates. We call \(i\) the
\emph{row coordinate} and \(j\) the \emph{column coordinate}, and we
write \(t\) for a value of \(x_i\) and \(y\) for a value of \(x_j\). The
\emph{row} at \(t\) is the set \(R_t\) of vertices with \(x_i=t\). The
other \(s-t\) balls must fit in bins \(j\) and \(k\), so the nonempty
rows run from

\[
 t_0=\max(0,s-a_j-a_k)
 \quad\hbox{to}\quad
 t_1=\min(a_i,s).
 \tag{2.4}
\]

A vertex of \(R_t\) is determined by its column value \(y\), since
\(x_k=s-t-y\). Listing the vertices of the row by \(y\) gives

\[
 \begin{gathered}
 R_t=\{(t,y,s-t-y):\ell_t\le y\le r_t\},\\
 \ell_t=\max(0,s-t-a_k),\qquad r_t=\min(a_j,s-t).
 \end{gathered}
 \tag{2.5}
\]

A digit string lists the coordinates in the original order
\(x_1x_2x_3\), and a triple written with \(t\) and \(y\), as in (2.5),
lists them in view order \((x_i,x_j,x_k)\). When the view is fixed we
abbreviate \((t,y,s-t-y)\) to \((t,y)\). For example, in
\(\Gamma((1,1,2),2)\) with the view \((3,1,2)\), the row \(R_1\)
consists of \((1,0,1)\) and \((1,1,0)\) in view order, which are the
vertices \(011\) and \(101\).

The vertices of \(R_t\) with \(y=\ell_t\) and \(y=r_t\) are the
\emph{first} and \emph{last vertex} of the row, its \emph{ends}; the
other vertices are its \emph{inner} vertices. Its \emph{length} is its
number of vertices, \(L_t=r_t-\ell_t+1\). For rows only, the length
counts vertices rather than edges. Write \(w=s-t\) for the number of
balls outside bin \(i\). Since \(\min(a_j,w)-\max(0,w-a_k)\) is the
least of \(a_j\), \(w\), \(a_j+a_k-w\) and \(a_k\), (2.5) gives

\[
 L_t=1+\min(a_j,\ a_k,\ w,\ a_j+a_k-w).
 \tag{2.6}
\]

The rows \(R_{t_0}\) and \(R_{t_1}\) are the \emph{first} and \emph{last
row} of the view. A row is \emph{extreme} when it is the first or the
last row, and \emph{internal} otherwise, that is, when \(t_0<t<t_1\).
The \emph{profile} of the view is the sequence
\((L_{t_0},\ldots,L_{t_1})\) of row lengths. All of \(t_0\), \(t_1\),
\(\ell_t\), \(r_t\), \(L_t\) and \(R_t\) depend on the view, which we
suppress. The rows and the profile depend only on the row coordinate
\(i\), and exchanging \(j\) and \(k\) reverses the order within each
row. So there are three systems of rows, one for each coordinate.

As \(t\) grows by one, \(\ell_t=\max(0,s-t-a_k)\) falls by one at each
step until it reaches \(0\), and then stays at \(0\); and
\(r_t=\min(a_j,s-t)\) stays at \(a_j\) until \(s-t\) falls below
\(a_j\), and then falls by one at each step. In particular

\[
 \ell_{t+1}\in\{\ell_t,\ell_t-1\},\qquad
 r_{t+1}\in\{r_t,r_t-1\},
 \tag{2.7}
\]

We cite this whole description of \(\ell_t\) and \(r_t\) as (2.7).

In (2.6) two of the four terms are constant, one falls by one at each
step and one rises by one, so their minimum is concave in \(t\). The
profile therefore rises by at most one per step, then falls by at most
one per step, possibly staying constant for some steps, and never rises
after a fall. In particular, consecutive rows differ in length by at
most one.

Within a row, vertices with consecutive column values are adjacent, so
each row is a path from its first vertex to its last. Every other edge
joins two consecutive rows; we call such an edge a \emph{rung}. There
are two kinds, \emph{straight} (2.8) and \emph{diagonal} (2.9), and each
displayed pair is an edge whenever both triples are vertices:

\[
 (t,y,s-t-y)\sim(t+1,y,s-t-y-1),
 \tag{2.8}
\]

\[
 (t,y,s-t-y)\sim(t+1,y-1,s-t-y).
 \tag{2.9}
\]

By (2.7)--(2.9) the first vertices of two consecutive rows \(R_t\) and
\(R_{t+1}\) are adjacent, and so are their last vertices; these two
rungs are the \emph{end rungs} between the two rows.

We often read these edges as moves of one ball. Within a row, listed by
the column value as in (2.5), moving a ball from bin \(k\) to bin \(j\)
steps to the next vertex, and moving one from bin \(j\) to bin \(k\)
steps back. So the first vertex of a row is the one at which no ball can
move from bin \(j\) to bin \(k\), because bin \(j\) is empty or bin
\(k\) is full, and the last vertex is the one at which bin \(j\) is full
or bin \(k\) is empty. A rung moves a ball into bin \(i\) or out of it:
a straight rung (2.8) moves it between bins \(i\) and \(k\), and a
diagonal rung (2.9) between bins \(i\) and \(j\).

The following four facts about rows are used repeatedly, and we cite
them as (R1) to (R4).

\textbf{Lemma 2.2 (rows).} \emph{In every view of a proper three-bin
graph:}

\begin{itemize}
\tightlist
\item
  \emph{(R1) \(t_0<t_1\);}
\item
  \emph{(R2) every vertex of \(R_t\) has a neighbor in \(R_{t+1}\) when
  \(t<t_1\), and a neighbor in \(R_{t-1}\) when \(t>t_0\);}
\item
  \emph{(R3) every internal row has at least two vertices;}
\item
  \emph{(R4) an inner vertex of \(R_t\) has two neighbors in \(R_{t+1}\)
  when \(t<t_1\), and two in \(R_{t-1}\) when \(t>t_0\).}
\end{itemize}

\emph{Proof.} (R1) If \(t_0=0\), then \(t_1=\min(a_i,s)\ge1\). Otherwise
\(t_0=s-a_j-a_k\), which is less than \(a_i\) because \(s<A\) and less
than \(s\) because \(a_j+a_k>0\).

(R3) Suppose that \(R_t\) has a single vertex. Then no ball can move
between bins \(j\) and \(k\), since such a move would give a second
vertex of \(R_t\). So bin \(j\) is empty or bin \(k\) is full, and bin
\(k\) is empty or bin \(j\) is full. No bin is both empty and full,
because the capacities are positive, so bins \(j\) and \(k\) are both
empty or both full. If both are empty, all \(s\) balls lie in bin \(i\),
so \(t=s\ge t_1\) by (2.4), and \(R_t\) is the last row. If both are
full, \(t=s-a_j-a_k\le t_0\), and \(R_t\) is the first row.

(R2) and (R4). A step from \(R_t\) to \(R_{t+1}\) moves one ball into
bin \(i\), from bin \(j\) or from bin \(k\). In Figure
\ref{fig:row-anatomy}, the inner vertex \(112\) can make both moves, to
\(202\) and to \(211\), and the ends \(103\) and \(130\) of its row can
make one each. Let \(t<t_1=\min(a_i,s)\). Then bin \(i\) is not full and
some ball lies outside it, so every vertex of \(R_t\) has a neighbor in
\(R_{t+1}\). An inner vertex can step both ways within its row, so bins
\(j\) and \(k\) each hold a ball and neither is full. So it can make
both moves into bin \(i\), which give two neighbors in \(R_{t+1}\). Now
let \(t>t_0=\max(0,s-a_j-a_k)\). A step from \(R_t\) to \(R_{t-1}\)
moves a ball out of bin \(i\), into bin \(j\) or bin \(k\). Then bin
\(i\) holds a ball, and bins \(j\) and \(k\) hold fewer than \(a_j+a_k\)
balls between them, so they are not both full. So every vertex of
\(R_t\) has a neighbor in \(R_{t-1}\), and an inner vertex, with neither
bin full, has two. \(\blacksquare\)

The drawings of three-bin graphs in this paper use one convention:
\(x_1\) increases upward, one horizontal line per value, and \(x_2\)
increases to the right along each line. So the rows of a view with row
coordinate \(1\) are horizontal, and the rows of a view with another row
coordinate are slanted lines of the same drawing.

A \emph{corner} of a proper three-bin graph is a vertex of degree two.
In the drawing, a corner is a vertex where two sides of the drawn region
meet at an angle of \(60^\circ\), such as \(003\) in Figure
\ref{fig:graph}(c).

\textbf{Lemma 2.3 (connectivity and corners).} \emph{A proper three-bin
graph is 2-connected, and it has at most three corners.}

\emph{Proof.} The graph contains a triangle (Lemma 2.1), so it has at
least three vertices. Fix a view and delete a vertex \(x\), lying in the
row \(R_t\). Each row is a path, and by (R2) every vertex has a neighbor
in each adjacent row. So the rows below \(R_t\) induce a connected
subgraph, as do the rows above \(R_t\), and each remaining vertex of
\(R_t\) has a neighbor in each adjacent row. If \(R_t\) has such a
vertex, the graph therefore stays connected. If not, then by (R3) the
row is not internal, so the remaining rows are all below it or all above
it, and they induce a connected subgraph.

To count the corners, let \(P\) be the set of nonempty bins of a vertex
\(x\) and \(U\) the set of bins that are not full. The neighbors of
\(x\) correspond to the pairs \((i,j)\) of distinct bins with \(i\in P\)
and \(j\in U\), so \(x\) has \(|P|\,|U|-|P\cap U|\) of them. No bin is
both empty and full, because the capacities are positive. So \(P\) and
\(U\) together contain all three bins, and \(|P\cap U|=|P|+|U|-3\).
Hence the degree of \(x\) is \[
 |P|\,|U|-|P|-|U|+3=2+(|P|-1)(|U|-1).
\] So a corner has \(|P|=1\) or \(|U|=1\): either all \(s\) balls lie in
one bin \(i\), which requires \(s\le a_i\), or every bin but one bin
\(i\) is full, which requires \(A-s\le a_i\). Each kind gives at most
three corners, one for each bin. The first kind at a bin \(i\) and the
second at a different bin \(j\) cannot both occur, since together they
would give \(A\le a_i+a_j\), and the third capacity is positive. So
either both kinds occur, at one bin only, giving two corners, or only
one kind occurs, giving at most three. \(\blacksquare\)

\hypertarget{blocked-pairs}{%
\subsection{2.2. Blocked pairs}\label{blocked-pairs}}

\begin{figure}[htbp]
\centering
% GENERATED by make_fig_corridor.py — do not edit by hand.
\begin{tikzpicture}[scale=1.150,
  cpv/.style={circle,draw=black!60,fill=white,inner sep=0pt,minimum size=0.54cm,font=\scriptsize},
  cpc/.style={circle,draw=black,very thick,fill=black!22,inner sep=0pt,minimum size=0.54cm,font=\scriptsize},
  cps/.style={circle,draw=black,thick,fill=white,inner sep=0pt,minimum size=0.54cm,font=\scriptsize},
  cpe/.style={draw=black!45,line width=0.7pt},
  cpx/.style={draw=black,line width=1.5pt},
  cplb/.style={font=\scriptsize,anchor=east},
  cpan/.style={font=\scriptsize}]
\draw[cpx] (2.000,0.000) -- (1.500,0.866);
\draw[cpx] (2.000,0.000) -- (2.500,0.866);
\draw[cpx] (1.500,0.866) -- (2.500,0.866);
\draw[cpx] (1.500,0.866) -- (1.000,1.732);
\draw[cpx] (1.500,0.866) -- (2.000,1.732);
\draw[cpx] (2.500,0.866) -- (2.000,1.732);
\draw[cpx] (2.500,0.866) -- (3.000,1.732);
\draw[cpe] (1.000,1.732) -- (2.000,1.732);
\draw[cpe] (1.000,1.732) -- (1.500,2.598);
\draw[cpe] (2.000,1.732) -- (3.000,1.732);
\draw[cpe] (2.000,1.732) -- (1.500,2.598);
\draw[cpe] (2.000,1.732) -- (2.500,2.598);
\draw[cpe] (3.000,1.732) -- (2.500,2.598);
\draw[cpe] (3.000,1.732) -- (3.500,2.598);
\draw[cpe] (1.500,2.598) -- (2.500,2.598);
\draw[cpe] (1.500,2.598) -- (2.000,3.464);
\draw[cpe] (2.500,2.598) -- (3.500,2.598);
\draw[cpe] (2.500,2.598) -- (2.000,3.464);
\draw[cpe] (2.500,2.598) -- (3.000,3.464);
\draw[cpe] (3.500,2.598) -- (3.000,3.464);
\draw[cpe] (2.000,3.464) -- (3.000,3.464);
\node[cps] at (2.000,0.000) {023};
\node[cpc] at (1.500,0.866) {113};
\node[cpc] at (2.500,0.866) {122};
\node[cpv] at (1.000,1.732) {203};
\node[cpv] at (2.000,1.732) {212};
\node[cpv] at (3.000,1.732) {221};
\node[cpv] at (1.500,2.598) {302};
\node[cpv] at (2.500,2.598) {311};
\node[cpv] at (3.500,2.598) {320};
\node[cpv] at (2.000,3.464) {401};
\node[cpv] at (3.000,3.464) {410};
\node[cplb] at (-0.150,0.866) {$R_t=\{113,122\}$};
\node[cpan,anchor=east] at (1.550,0.000) {one side};
\node[cpan,anchor=west] at (3.950,2.598) {the other, eight vertices};
\node[cpan,anchor=north] at (2.250,-0.950) {every path from 023 to the other eight vertices meets 113 or 122};
\end{tikzpicture}
\caption{A corridor pair in $\Gamma((4,2,3),5)$, drawn with $x_1$ as the row coordinate. The
profile is $(1,2,3,3,2)$, and the shaded pair is the internal row at $t=1$. Deleting the shaded
pair cuts the single vertex of the bottom row off from the other eight.}
\label{fig:corridor}
\end{figure}
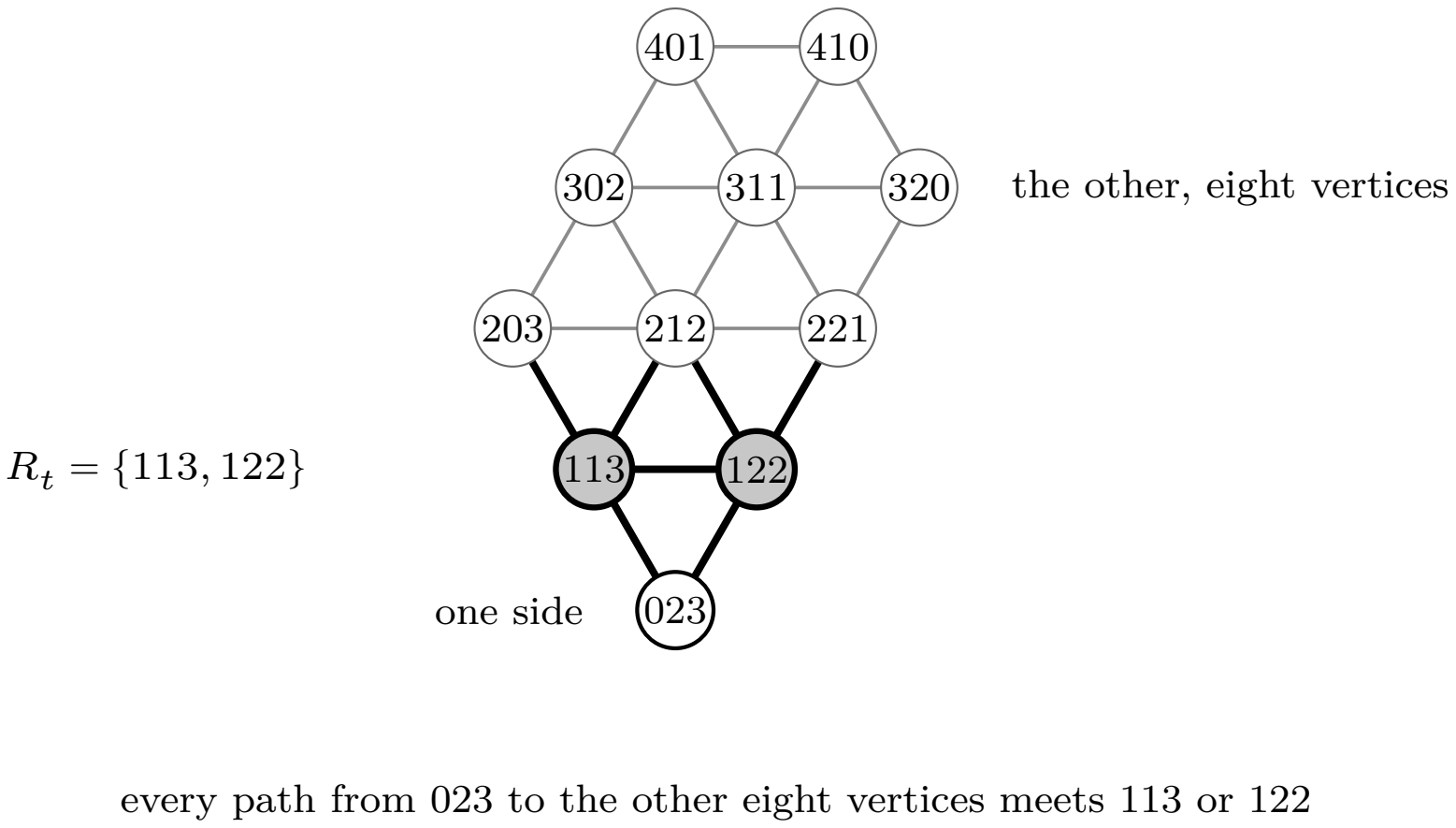

This subsection defines the two kinds of blocked pair in Theorem 1.3,
corridor pairs and exceptional pairs. Deleting a corridor pair separates
the rows below it from the rows above (Figure \ref{fig:corridor}).
Section 5 proves this, and shows that corridor pairs are the only pairs
whose deletion disconnects the graph (Proposition 5.3).

\textbf{Definition 2.4 (corridor pair).} Let \(\Gamma(a,s)\) be a proper
three-bin graph. Distinct vertices \(u,v\) form a \emph{corridor pair}
if, in some view, some internal row consists of \(u\) and \(v\) alone.
That is, for some row coordinate \(i\) and some \(t\),

\[
 u_i=v_i=t,\qquad t_0<t<t_1,\qquad R_t=\{u,v\}.
 \tag{2.10}
\]

The rows depend only on \(i\), so the order of the other two coordinates
does not matter. Each row is a path, so the two vertices of a corridor
pair are adjacent. An extreme row of length two is not a corridor pair.
For example, \(\Gamma((1,2,3),3)\) with row coordinate \(2\) has the
rows \(\{003,102\}\), \(\{012,111\}\) and \(\{021,120\}\), and only the
middle one is a corridor pair. Corridor pairs are defined for three bins
only; a graph with four or more bins has none.

The other blocked pairs occur on four small graphs, which we name first.
The \emph{side-\(n\) triangular grid} \(\mathsf{T}_n=\Gamma((n,n,n),n)\)
is a triangle with \(n+1\) vertices on each side; we need
\(\mathsf{T}_2\) and \(\mathsf{T}_3\). The \emph{side-two rhombic grid
piece} \(\mathsf{Q}_2=\Gamma((2,2,4),4)\) is the \(3\)-by-\(3\)
parallelogram \(0\le x_1,x_2\le2\). The \emph{corner-truncated
side-three triangular grid} \(\mathsf{T}_3^-=\Gamma((2,3,3),3)\) is
\(\mathsf{T}_3\) without the vertex \(300\). Table 1 lists these four
graphs, each in one fixed presentation, and nine pairs of vertices on
them; Figure \ref{fig:exceptional-graphs} in Section 1 draws each graph
with one of its pairs. From here on we use the short names.

\par\ifdim\dimexpr\pagegoal-\pagetotal\relax<16\baselineskip\newpage\fi
\setcounter{table}{0}

\begin{longtable}[]{@{}
  >{\centering\arraybackslash}p{(\columnwidth - 6\tabcolsep) * \real{0.0862}}
  >{\raggedright\arraybackslash}p{(\columnwidth - 6\tabcolsep) * \real{0.2241}}
  >{\raggedleft\arraybackslash}p{(\columnwidth - 6\tabcolsep) * \real{0.0690}}
  >{\raggedright\arraybackslash}p{(\columnwidth - 6\tabcolsep) * \real{0.6207}}@{}}
\caption{The four exceptional graphs and the nine exceptional pairs.
Figure \ref{fig:exceptional-graphs} draws the graphs, with one pair on
each.}\tabularnewline
\toprule\noalign{}
\begin{minipage}[b]{\linewidth}\centering
graph
\end{minipage} & \begin{minipage}[b]{\linewidth}\raggedright
as \(\Gamma(a,s)\)
\end{minipage} & \begin{minipage}[b]{\linewidth}\raggedleft
order
\end{minipage} & \begin{minipage}[b]{\linewidth}\raggedright
pairs
\end{minipage} \\
\midrule\noalign{}
\endfirsthead
\toprule\noalign{}
\begin{minipage}[b]{\linewidth}\centering
graph
\end{minipage} & \begin{minipage}[b]{\linewidth}\raggedright
as \(\Gamma(a,s)\)
\end{minipage} & \begin{minipage}[b]{\linewidth}\raggedleft
order
\end{minipage} & \begin{minipage}[b]{\linewidth}\raggedright
pairs
\end{minipage} \\
\midrule\noalign{}
\endhead
\bottomrule\noalign{}
\endlastfoot
\(\mathsf{T}_2\) & \(\Gamma((2,2,2),2)\) & 6 & \(\{002,110\}\),
\(\{020,101\}\), \(\{200,011\}\) \\
\(\mathsf{Q}_2\) & \(\Gamma((2,2,4),4)\) & 9 & \(\{013,121\}\),
\(\{103,211\}\) \\
\(\mathsf{T}_3^-\) & \(\Gamma((2,3,3),3)\) & 9 & \(\{102,120\}\) \\
\(\mathsf{T}_3\) & \(\Gamma((3,3,3),3)\) & 10 & \(\{012,210\}\),
\(\{021,201\}\), \(\{102,120\}\) \\
\end{longtable}

\textbf{Definition 2.5 (exceptional graph and exceptional pair).} A
proper three-bin graph \(\Gamma(a,s)\) is an \emph{exceptional graph}
when active normalization, followed by a permutation of the coordinates
and possibly by the complement map (2.3), carries the presentation
\((a,s)\) onto one of the four presentations of Table 1. A pair of its
vertices is an \emph{exceptional pair} when such a map carries it to one
of the pairs that Table 1 lists for that presentation.

\textbf{Definition 2.6 (blocked pair).} A pair of vertices of a proper
three-bin graph is \emph{blocked} if it is a corridor pair or an
exceptional pair.

Shifting the coordinates does not affect this definition, because active
normalization moves the least value of each coordinate to zero. So the
definition also applies to a subgraph cut out by bounds on the
coordinates, as in Section 3. An exceptional pair is a pair of the whole
graph, not of a copy of an exceptional graph inside it. For example, the
vertices of \(\mathsf{T}_3\) with \(x_1\ge1\) form a copy of
\(\mathsf{T}_2\) in which \(\{102,210\}\) is an exceptional pair, but in
\(\mathsf{T}_3\) itself \(102\) and \(210\) are the ends of the Hamilton
path
\(102\)--\(003\)--\(012\)--\(021\)--\(030\)--\(120\)--\(111\)--\(201\)--\(300\)--\(210\).

Both kinds of blocked pair occur on the smallest exceptional graph. In
\(\mathsf{T}_2\), six of the fifteen pairs of vertices are not the ends
of a Hamilton path. Each of the corners \(002\), \(020\), \(200\) fails
with the midpoint of the opposite side, and these are the three
exceptional pairs of Table 1. The midpoints \(011\), \(101\), \(110\)
fail with one another, and these are corridor pairs, one for each row
coordinate. For instance, the row \(x_3=1\) is \(\{011,101\}\) and is
internal.

\textbf{Lemma 2.7 (standard isomorphisms).} \emph{Each standard
isomorphism carries internal rows to internal rows and extreme rows to
extreme rows, and so corridor pairs to corridor pairs; the complement
map reverses the order of the rows of every view. Each standard
isomorphism carries exceptional graphs to exceptional graphs and
exceptional pairs to exceptional pairs.}

\emph{Proof.} It suffices to treat the three kinds of map, since the
statements are kept under composition. A permutation of the coordinates
permutes the views, active normalization subtracts the same number from
a row value \(t\) and from \(t_0\) and \(t_1\), and the complement map
sends \(t\) to \(a_i-t\), which carries the first row of the view to the
last row of the image and the last row to the first.

For exceptional graphs and pairs, note that normalizing twice changes
nothing, and that normalizing after a permutation or after the
complement map gives the same result as normalizing first and then
applying that map. For the complement map, both orders send \(x\) to the
vector with entries \(\min(a_i,s)-x_i\). So the normalized forms of two
presentations related by a standard isomorphism differ only by a
permutation of the coordinates, possibly followed by the complement map.
Definition 2.5 allows such maps after normalization, and they can be
composed and inverted. So a graph, or a pair of its vertices, can be
carried to an entry of Table 1 exactly when its image can.
\(\blacksquare\)

\textbf{Lemma 2.8 (exceptional pairs are not adjacent).} \emph{The two
vertices of an exceptional pair are not adjacent.}

\emph{Proof.} The maps of Definition 2.5 are graph isomorphisms, so it
suffices to check the nine pairs of Table 1. In each of them the two
vertices differ in all three coordinates, or by two in one coordinate.
\(\blacksquare\)

An exceptional pair does not disconnect its graph: its vertices are not
adjacent (Lemma 2.8), so it is not a corridor pair, and only corridor
pairs disconnect (Proposition 5.3). Section 5 shows why it still fails
to be the pair of ends of a Hamilton path. Section 6 shows that there
are no others: apart from the corridor pairs, the constructions in the
proof of Theorem 1.3 break down only at the pairs of Table 1 and their
copies.

\hypertarget{cuts}{%
\subsection{2.3. Cuts}\label{cuts}}

The proof of Theorem 1.2 cuts the graph in two along one coordinate,
finds a path in each half, and joins the two paths across an edge. This
subsection introduces the vocabulary for that step. Here \(d\ge3\) is
arbitrary.

Let \(u\) and \(v\) be distinct vertices of \(\Gamma(a,s)\). A
\emph{separating coordinate} is a coordinate \(i\) with \(u_i\ne v_i\).
Exchanging the names \(u\) and \(v\) if necessary, we assume
\(u_i<v_i\). For an integer \(c\) with \(u_i\le c<v_i\), the \emph{cut}
of \(x_i\) at \(c\) has two \emph{halves}, the induced subgraphs \(H^-\)
on the vertices with \(x_i\le c\) and \(H^+\) on the vertices with
\(x_i\ge c+1\), so \(u\in H^-\) and \(v\in H^+\). A \emph{crossing edge}
is an edge \(pp'\) with \(p\in H^-\) and \(p'\in H^+\), so that
\(p_i=c\) and \(p'_i=c+1\). The \emph{interface} of a half is the set of
its vertices that lie on crossing edges.

Each half is a bounded-composition graph. The \emph{first half} \(H^-\)
is the graph with the same sum and with the capacity \(a_i\) lowered to
\(c\). Subtracting \(c+1\) from \(x_i\) identifies the \emph{second
half} \(H^+\) with the graph in which \(a_i\) is replaced by \(a_i-c-1\)
and the sum by \(s-c-1\). If the new capacity is zero, bin \(i\) is
deleted, so a half has \(d\) or \(d-1\) bins. A half whose sum is not
proper is a single vertex.

\begin{figure}[htbp]
\centering
% GENERATED by make_fig_cut.py. Do not hand-edit.
% Halves, crossing edges and interfaces of a cut; the path is verified.
\begin{tikzpicture}[x=0.95cm,y=0.95cm,
  ghost/.style={black!22,line width=0.5pt},
  pth/.style={blue!62!black,line width=1.5pt},
  brk/.style={orange!85!black,line width=1.5pt},
  hot/.style={red!75!black,line width=2.0pt},
  hotdash/.style={red!75!black,line width=1.3pt,densely dashed},
  region/.style={fill=black!8,draw=black!8,line width=6mm,line join=round,line cap=round},
  vtx/.style={circle,draw=black!75,fill=white,minimum size=3.2mm,inner sep=0pt},
  endv/.style={vtx,fill=black!30},
  lab/.style={font=\scriptsize},
  rowlab/.style={font=\scriptsize,text=black!60,anchor=west},
  panellabel/.style={font=\scriptsize,align=center},
  region2/.style={fill=blue!7,draw=blue!7,line width=6mm,line join=round,line cap=round},
  cross/.style={black!55,line width=0.9pt},
  ring/.style={circle,draw=black!70,line width=0.6pt,minimum size=4.6mm,inner sep=0pt},
]
\filldraw[region] (0.000,1.732) -- (1.000,0.000) -- (2.000,0.000) -- (3.000,1.732) -- cycle;
\filldraw[region2] (0.500,2.598) -- (2.500,2.598) -- (2.000,3.464) -- (1.000,3.464) -- cycle;
\draw[ghost] (1.000,0.000) -- (2.000,0.000);
\draw[ghost] (1.000,0.000) -- (0.500,0.866);
\draw[ghost] (1.000,0.000) -- (1.500,0.866);
\draw[ghost] (2.000,0.000) -- (1.500,0.866);
\draw[ghost] (2.000,0.000) -- (2.500,0.866);
\draw[ghost] (0.500,0.866) -- (1.500,0.866);
\draw[ghost] (0.500,0.866) -- (0.000,1.732);
\draw[ghost] (0.500,0.866) -- (1.000,1.732);
\draw[ghost] (1.500,0.866) -- (2.500,0.866);
\draw[ghost] (1.500,0.866) -- (1.000,1.732);
\draw[ghost] (1.500,0.866) -- (2.000,1.732);
\draw[ghost] (2.500,0.866) -- (2.000,1.732);
\draw[ghost] (2.500,0.866) -- (3.000,1.732);
\draw[ghost] (0.000,1.732) -- (1.000,1.732);
\draw[ghost] (0.000,1.732) -- (0.500,2.598);
\draw[ghost] (1.000,1.732) -- (2.000,1.732);
\draw[ghost] (1.000,1.732) -- (0.500,2.598);
\draw[ghost] (1.000,1.732) -- (1.500,2.598);
\draw[ghost] (2.000,1.732) -- (3.000,1.732);
\draw[ghost] (2.000,1.732) -- (1.500,2.598);
\draw[ghost] (2.000,1.732) -- (2.500,2.598);
\draw[ghost] (3.000,1.732) -- (2.500,2.598);
\draw[ghost] (0.500,2.598) -- (1.500,2.598);
\draw[ghost] (0.500,2.598) -- (1.000,3.464);
\draw[ghost] (1.500,2.598) -- (2.500,2.598);
\draw[ghost] (1.500,2.598) -- (1.000,3.464);
\draw[ghost] (1.500,2.598) -- (2.000,3.464);
\draw[ghost] (2.500,2.598) -- (2.000,3.464);
\draw[ghost] (1.000,3.464) -- (2.000,3.464);
\draw[cross] (0.000,1.732) -- (0.500,2.598);
\draw[cross] (1.000,1.732) -- (0.500,2.598);
\draw[cross] (1.000,1.732) -- (1.500,2.598);
\draw[cross] (2.000,1.732) -- (1.500,2.598);
\draw[cross] (2.000,1.732) -- (2.500,2.598);
\draw[cross] (3.000,1.732) -- (2.500,2.598);
\draw[pth] (2.000,1.732) -- (3.000,1.732);
\draw[pth] (3.000,1.732) -- (2.500,0.866);
\draw[pth] (2.500,0.866) -- (2.000,0.000);
\draw[pth] (2.000,0.000) -- (1.000,0.000);
\draw[pth] (1.000,0.000) -- (0.500,0.866);
\draw[pth] (0.500,0.866) -- (1.500,0.866);
\draw[pth] (1.500,0.866) -- (1.000,1.732);
\draw[pth] (1.000,1.732) -- (0.000,1.732);
\draw[hot] (0.000,1.732) -- (0.500,2.598);
\draw[pth] (0.500,2.598) -- (1.000,3.464);
\draw[pth] (1.000,3.464) -- (2.000,3.464);
\draw[pth] (2.000,3.464) -- (2.500,2.598);
\draw[pth] (2.500,2.598) -- (1.500,2.598);
\node[ring] at (1.000,1.732) {};
\node[ring] at (0.500,2.598) {};
\node[ring] at (2.000,1.732) {};
\node[ring] at (2.500,2.598) {};
\node[ring] at (0.000,1.732) {};
\node[ring] at (1.500,2.598) {};
\node[ring] at (3.000,1.732) {};
\node[vtx] at (1.000,0.000) {};
\node[vtx] at (2.000,0.000) {};
\node[vtx] at (0.500,0.866) {};
\node[vtx] at (1.500,0.866) {};
\node[vtx] at (2.500,0.866) {};
\node[vtx] at (0.000,1.732) {};
\node[vtx] at (1.000,1.732) {};
\node[endv] at (2.000,1.732) {};
\node[vtx] at (3.000,1.732) {};
\node[vtx] at (0.500,2.598) {};
\node[endv] at (1.500,2.598) {};
\node[vtx] at (2.500,2.598) {};
\node[vtx] at (1.000,3.464) {};
\node[vtx] at (2.000,3.464) {};
\node[lab,fill=white,inner sep=0.6pt,below right=2.1mm] at (2.000,1.732) {$u$};
\node[lab,fill=white,inner sep=0.6pt,above=2.1mm] at (1.500,2.598) {$v$};
\node[lab,below right=1.1mm] at (0.000,1.732) {$p$};
\node[lab,above left=1.1mm] at (0.500,2.598) {$p'$};
\draw[black!70,densely dashed,line width=0.8pt] (-0.900,2.165) -- (3.500,2.165);
\node[font=\scriptsize,anchor=east] at (-0.900,0.866) {$H^-$: $x_1\le2$};
\node[font=\scriptsize,anchor=east] at (-0.900,3.031) {$H^+$: $x_1\ge3$};
\node[font=\scriptsize,anchor=west,text=black!60] at (3.500,2.165) {cut at $c=2$};
\end{tikzpicture}
\caption{A cut, drawn with three bins, although Section 4 uses cuts with four or more. In $\Gamma((4,3,3),5)$ let $u=(2,2,1)$ and $v=(3,1,1)$. Coordinate $1$ separates them, and the cut of $x_1$ at $c=u_1=2$, where Section 4 cuts, has the halves $H^-$ (gray), which is $\Gamma((2,3,3),5)$, and $H^+$ (blue), which is $\Gamma((1,3,3),2)$ after subtracting $3$ from $x_1$. The crossing edges are the dark edges across the dashed line, and the ringed vertices are the interfaces of the two halves; $u$ is one of them. The path from $u$ to $v$ runs through $H^-$ to the interface vertex $p=(2,0,3)$, crosses the edge $pp'$ (red) to $p'=(3,0,2)$, and ends in $H^+$.}
\label{fig:cut}
\end{figure}
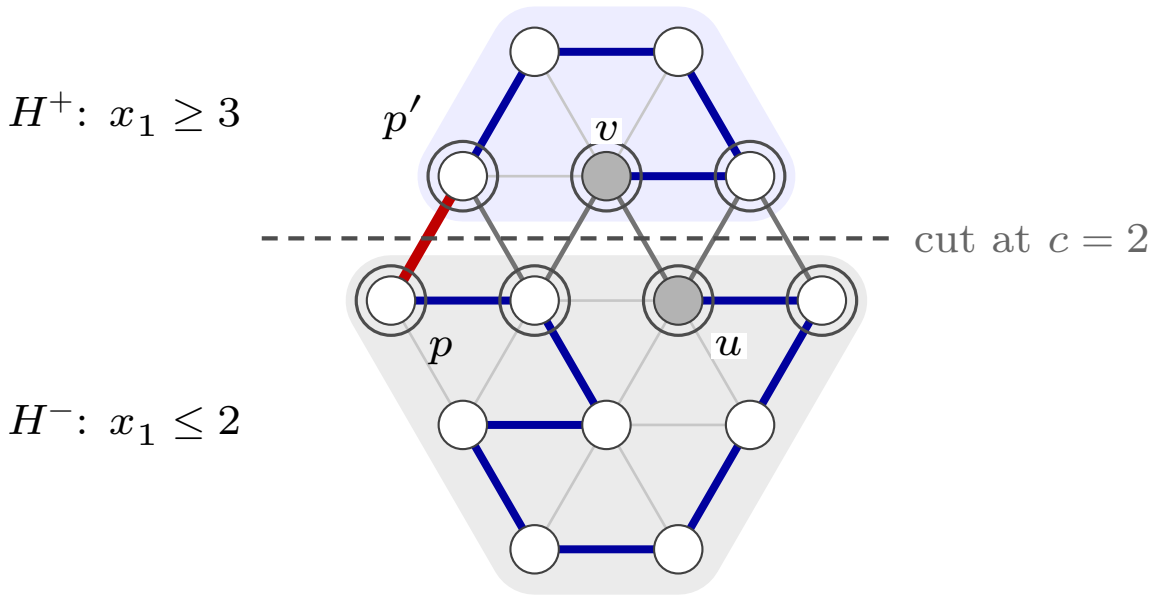

A path from \(u\) to \(v\) in Section 4 runs through \(H^-\) to a vertex
of the interface, crosses one crossing edge, and ends in \(H^+\). Figure
\ref{fig:cut} shows these terms with three bins.

\hypertarget{strips}{%
\subsection{2.4. Strips}\label{strips}}

Lemma 4.5 and Section 6 cover two consecutive rows of a three-bin graph
by one path. This subsection gives the tool.

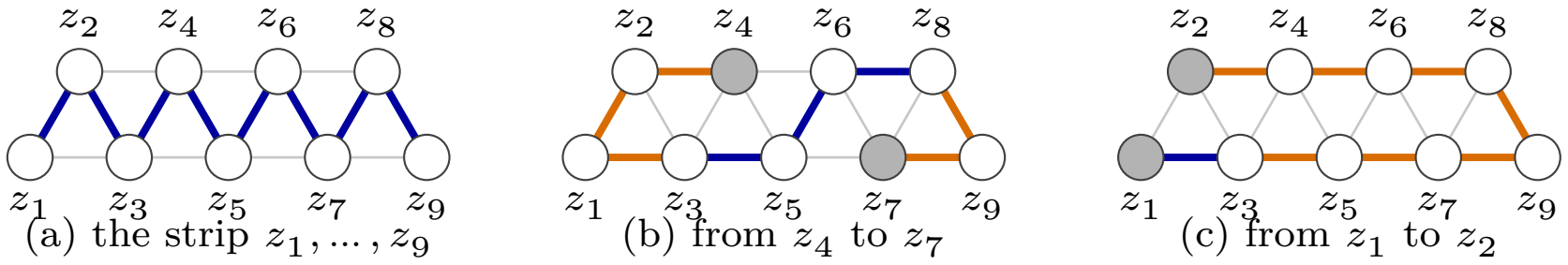
\begin{figure}[htbp]
\centering
% GENERATED by make_fig_strip.py. Do not hand-edit.
% Paths built as in Lemma 2.9 and verified to be Hamilton paths.
\begin{tikzpicture}[x=0.7cm,y=0.7cm,
  ghost/.style={black!22,line width=0.5pt},
  pth/.style={blue!62!black,line width=1.5pt},
  brk/.style={orange!85!black,line width=1.5pt},
  hot/.style={red!75!black,line width=2.0pt},
  hotdash/.style={red!75!black,line width=1.3pt,densely dashed},
  region/.style={fill=black!8,draw=black!8,line width=6mm,line join=round,line cap=round},
  vtx/.style={circle,draw=black!75,fill=white,minimum size=3.2mm,inner sep=0pt},
  endv/.style={vtx,fill=black!30},
  lab/.style={font=\scriptsize},
  rowlab/.style={font=\scriptsize,text=black!60,anchor=west},
  panellabel/.style={font=\scriptsize,align=center},
]
\draw[ghost] (0.000,0.000) -- (1.000,0.000);
\draw[ghost] (0.000,0.000) -- (0.500,0.866);
\draw[ghost] (1.000,0.000) -- (2.000,0.000);
\draw[ghost] (1.000,0.000) -- (0.500,0.866);
\draw[ghost] (1.000,0.000) -- (1.500,0.866);
\draw[ghost] (2.000,0.000) -- (3.000,0.000);
\draw[ghost] (2.000,0.000) -- (1.500,0.866);
\draw[ghost] (2.000,0.000) -- (2.500,0.866);
\draw[ghost] (3.000,0.000) -- (4.000,0.000);
\draw[ghost] (3.000,0.000) -- (2.500,0.866);
\draw[ghost] (3.000,0.000) -- (3.500,0.866);
\draw[ghost] (4.000,0.000) -- (3.500,0.866);
\draw[ghost] (0.500,0.866) -- (1.500,0.866);
\draw[ghost] (1.500,0.866) -- (2.500,0.866);
\draw[ghost] (2.500,0.866) -- (3.500,0.866);
\draw[pth] (0.000,0.000) -- (0.500,0.866);
\draw[pth] (0.500,0.866) -- (1.000,0.000);
\draw[pth] (1.000,0.000) -- (1.500,0.866);
\draw[pth] (1.500,0.866) -- (2.000,0.000);
\draw[pth] (2.000,0.000) -- (2.500,0.866);
\draw[pth] (2.500,0.866) -- (3.000,0.000);
\draw[pth] (3.000,0.000) -- (3.500,0.866);
\draw[pth] (3.500,0.866) -- (4.000,0.000);
\node[vtx] at (0.000,0.000) {};
\node[vtx] at (1.000,0.000) {};
\node[vtx] at (2.000,0.000) {};
\node[vtx] at (3.000,0.000) {};
\node[vtx] at (4.000,0.000) {};
\node[vtx] at (0.500,0.866) {};
\node[vtx] at (1.500,0.866) {};
\node[vtx] at (2.500,0.866) {};
\node[vtx] at (3.500,0.866) {};
\node[lab,below=1.1mm] at (0.000,0.000) {$z_{1}$};
\node[lab,above=1.1mm] at (0.500,0.866) {$z_{2}$};
\node[lab,below=1.1mm] at (1.000,0.000) {$z_{3}$};
\node[lab,above=1.1mm] at (1.500,0.866) {$z_{4}$};
\node[lab,below=1.1mm] at (2.000,0.000) {$z_{5}$};
\node[lab,above=1.1mm] at (2.500,0.866) {$z_{6}$};
\node[lab,below=1.1mm] at (3.000,0.000) {$z_{7}$};
\node[lab,above=1.1mm] at (3.500,0.866) {$z_{8}$};
\node[lab,below=1.1mm] at (4.000,0.000) {$z_{9}$};
\node[panellabel] at (2.000,-0.800) {(a) the strip $z_1,\ldots,z_9$};
\draw[ghost] (5.600,0.000) -- (6.600,0.000);
\draw[ghost] (5.600,0.000) -- (6.100,0.866);
\draw[ghost] (6.600,0.000) -- (7.600,0.000);
\draw[ghost] (6.600,0.000) -- (6.100,0.866);
\draw[ghost] (6.600,0.000) -- (7.100,0.866);
\draw[ghost] (7.600,0.000) -- (8.600,0.000);
\draw[ghost] (7.600,0.000) -- (7.100,0.866);
\draw[ghost] (7.600,0.000) -- (8.100,0.866);
\draw[ghost] (8.600,0.000) -- (9.600,0.000);
\draw[ghost] (8.600,0.000) -- (8.100,0.866);
\draw[ghost] (8.600,0.000) -- (9.100,0.866);
\draw[ghost] (9.600,0.000) -- (9.100,0.866);
\draw[ghost] (6.100,0.866) -- (7.100,0.866);
\draw[ghost] (7.100,0.866) -- (8.100,0.866);
\draw[ghost] (8.100,0.866) -- (9.100,0.866);
\draw[brk] (7.100,0.866) -- (6.100,0.866);
\draw[brk] (6.100,0.866) -- (5.600,0.000);
\draw[brk] (5.600,0.000) -- (6.600,0.000);
\draw[pth] (6.600,0.000) -- (7.600,0.000);
\draw[pth] (7.600,0.000) -- (8.100,0.866);
\draw[pth] (8.100,0.866) -- (9.100,0.866);
\draw[brk] (9.100,0.866) -- (9.600,0.000);
\draw[brk] (9.600,0.000) -- (8.600,0.000);
\node[vtx] at (5.600,0.000) {};
\node[vtx] at (6.600,0.000) {};
\node[vtx] at (7.600,0.000) {};
\node[endv] at (8.600,0.000) {};
\node[vtx] at (9.600,0.000) {};
\node[vtx] at (6.100,0.866) {};
\node[endv] at (7.100,0.866) {};
\node[vtx] at (8.100,0.866) {};
\node[vtx] at (9.100,0.866) {};
\node[lab,below=1.1mm] at (5.600,0.000) {$z_{1}$};
\node[lab,above=1.1mm] at (6.100,0.866) {$z_{2}$};
\node[lab,below=1.1mm] at (6.600,0.000) {$z_{3}$};
\node[lab,above=1.1mm] at (7.100,0.866) {$z_{4}$};
\node[lab,below=1.1mm] at (7.600,0.000) {$z_{5}$};
\node[lab,above=1.1mm] at (8.100,0.866) {$z_{6}$};
\node[lab,below=1.1mm] at (8.600,0.000) {$z_{7}$};
\node[lab,above=1.1mm] at (9.100,0.866) {$z_{8}$};
\node[lab,below=1.1mm] at (9.600,0.000) {$z_{9}$};
\node[panellabel] at (7.600,-0.800) {(b) from $z_4$ to $z_7$};
\draw[ghost] (11.200,0.000) -- (12.200,0.000);
\draw[ghost] (11.200,0.000) -- (11.700,0.866);
\draw[ghost] (12.200,0.000) -- (13.200,0.000);
\draw[ghost] (12.200,0.000) -- (11.700,0.866);
\draw[ghost] (12.200,0.000) -- (12.700,0.866);
\draw[ghost] (13.200,0.000) -- (14.200,0.000);
\draw[ghost] (13.200,0.000) -- (12.700,0.866);
\draw[ghost] (13.200,0.000) -- (13.700,0.866);
\draw[ghost] (14.200,0.000) -- (15.200,0.000);
\draw[ghost] (14.200,0.000) -- (13.700,0.866);
\draw[ghost] (14.200,0.000) -- (14.700,0.866);
\draw[ghost] (15.200,0.000) -- (14.700,0.866);
\draw[ghost] (11.700,0.866) -- (12.700,0.866);
\draw[ghost] (12.700,0.866) -- (13.700,0.866);
\draw[ghost] (13.700,0.866) -- (14.700,0.866);
\draw[pth] (11.200,0.000) -- (12.200,0.000);
\draw[brk] (12.200,0.000) -- (13.200,0.000);
\draw[brk] (13.200,0.000) -- (14.200,0.000);
\draw[brk] (14.200,0.000) -- (15.200,0.000);
\draw[brk] (15.200,0.000) -- (14.700,0.866);
\draw[brk] (14.700,0.866) -- (13.700,0.866);
\draw[brk] (13.700,0.866) -- (12.700,0.866);
\draw[brk] (12.700,0.866) -- (11.700,0.866);
\node[endv] at (11.200,0.000) {};
\node[vtx] at (12.200,0.000) {};
\node[vtx] at (13.200,0.000) {};
\node[vtx] at (14.200,0.000) {};
\node[vtx] at (15.200,0.000) {};
\node[endv] at (11.700,0.866) {};
\node[vtx] at (12.700,0.866) {};
\node[vtx] at (13.700,0.866) {};
\node[vtx] at (14.700,0.866) {};
\node[lab,below=1.1mm] at (11.200,0.000) {$z_{1}$};
\node[lab,above=1.1mm] at (11.700,0.866) {$z_{2}$};
\node[lab,below=1.1mm] at (12.200,0.000) {$z_{3}$};
\node[lab,above=1.1mm] at (12.700,0.866) {$z_{4}$};
\node[lab,below=1.1mm] at (13.200,0.000) {$z_{5}$};
\node[lab,above=1.1mm] at (13.700,0.866) {$z_{6}$};
\node[lab,below=1.1mm] at (14.200,0.000) {$z_{7}$};
\node[lab,above=1.1mm] at (14.700,0.866) {$z_{8}$};
\node[lab,below=1.1mm] at (15.200,0.000) {$z_{9}$};
\node[panellabel] at (13.200,-0.800) {(c) from $z_1$ to $z_2$};
\end{tikzpicture}
\caption{A strip and Lemma 2.9 in $\Gamma((1,4,4),4)$, drawn with $x_1$ as the row coordinate. Since $a_1=1$, the graph consists of the rows $R_0$ and $R_1$ and is their strip. (a) The terms in the order of $2x_2+x_1$; consecutive terms are joined by rungs (blue), and terms two apart by edges of a row. (b) The path from $z_4$ to $z_7$: the left part $z_4,z_2,z_1,z_3$, then $z_5,z_6$, then the right part $z_8,z_9,z_7$; the two parts are orange. (c) The path from $z_1$ to $z_2$: the left part $z_1$, the edge $z_1z_3$, and the right part $z_3,z_5,z_7,z_9,z_8,z_6,z_4,z_2$.}
\label{fig:strip}
\end{figure}

A \emph{strip} is a sequence \(z_1,\ldots,z_M\) of distinct vertices in
which any two terms whose indices differ by one or two are adjacent. A
run of consecutive terms of a strip is again a strip. In a view of a
proper three-bin graph, two consecutive rows \(R_t\) and \(R_{t+1}\)
give a strip: list their vertices by the value of \(2x_j+x_i\), that is,
in the order \[
 \ldots,\ (t+1,y-1),\ (t,y),\ (t+1,y),\ (t,y+1),\ \ldots .
\] Consecutive terms are adjacent by (2.8) and (2.9), and terms two
apart are neighbors in one row. Each row takes every second integer
between its least and greatest value of \(2x_j+x_i\), and by (2.7) the
least values on the two rows differ by one, as do the greatest. So the
two rows together take every integer in an interval, and no term is
missing. We call this the \emph{strip} of the two rows. Its first two
terms are the first vertices of the two rows, and its last two terms are
their last vertices. Figure \ref{fig:strip} shows a strip and two of the
paths of the next lemma.

\textbf{Lemma 2.9 (strips).} \emph{Let \(z_1,\ldots,z_M\) be a strip and
\(1\le m<m'\le M\). If \(m'\ge m+2\), or \(m=1\), or \(m'=M\), then
there is a path from \(z_m\) to \(z_{m'}\) through all the terms of the
strip.}

\emph{Proof.} The \emph{left part} starts at \(z_m\), goes down in steps
of two to \(z_1\) or \(z_2\), moves to the other of these two, and goes
up in steps of two through the remaining terms before \(z_m\), ending at
\(z_{m-1}\); for \(m=1\) it is \(z_1\) alone. Symmetrically, the
\emph{right part} starts at \(z_{m'+1}\), goes up in steps of two to
\(z_{M-1}\) or \(z_M\), moves to the other, and comes down in steps of
two to \(z_{m'}\); for \(m'=M\) it is \(z_M\) alone. If \(m'\ge m+2\),
the left part, \(z_{m+1},\ldots,z_{m'-1}\) and the right part form the
path. If \(m'=m+1\), then \(m=1\) or \(m'=M\), and the two parts are
joined directly: by the edge \(z_1z_3\) if \(m=1<M-1\), by
\(z_{M-2}z_M\) if \(m'=M\) and \(m>1\), and by \(z_1z_2\) if \(M=2\).
\(\blacksquare\)

\hypertarget{part-i.-hamilton-cycles-and-paths-with-four-or-more-bins}{%
\section{Part I. Hamilton cycles, and paths with four or more
bins}\label{part-i.-hamilton-cycles-and-paths-with-four-or-more-bins}}

\hypertarget{extreme-rows-and-hamilton-cycles-with-three-bins}{%
\section{3. Extreme rows and Hamilton cycles with three
bins}\label{extreme-rows-and-hamilton-cycles-with-three-bins}}

\emph{This section proves that any two vertices of the same extreme row
are the ends of a Hamilton path (Lemma 3.2). Theorem 1.1 with three bins
follows at once (Corollary 3.3). Section 4 uses that corollary to prove
Theorem 1.2, which gives Theorem 1.1 with four or more bins, and Section
6 uses Lemma 3.2 throughout.}

The proof of Lemma 3.2 is an induction that passes to smaller graphs,
cut out of the box by bounds on the coordinates. The first lemma says
that these are again proper three-bin graphs.

\textbf{Lemma 3.1 (smaller boxes).} \emph{Let \(\Gamma(a,s)\) be a
proper three-bin graph, and let \(H\) be the subgraph induced by the
vertices that satisfy some bounds of the form \(x_i\ge\beta\) or
\(x_i\le\gamma\). If every coordinate takes at least two values on
\(H\), then \(H\) is a proper three-bin graph after a translation. Its
rows in a view are the nonempty sets \(H\cap R_t\), and its extreme rows
are those at the least and the greatest value of the row coordinate on
\(H\).}

\emph{Proof.} For each \(i\) let \(b_i\) be the largest lower bound on
\(x_i\) among the given bounds and \(0\), and \(b'_i\) the smallest
upper bound among them and \(a_i\). Then \(H\) consists of the integer
vectors \(x\) with \(b_i\le x_i\le b'_i\) for every \(i\) and
\(\sum_ix_i=s\). Subtracting \(b_i\) from \(x_i\) for every \(i\)
carries \(H\) onto \(\Gamma(b'-b,\,s-\sum_ib_i)\) and preserves unit
transfers. Every coordinate takes two values on \(H\), so every capacity
\(b'_i-b_i\) is positive, and \(H\) has at least two vertices, so the
new sum is proper. A translation keeps the level sets of each coordinate
and their order, which gives the last sentence. \(\blacksquare\)

A translation also keeps the first and last vertices of rows and, by
Section 2.2, the blocked pairs. So we apply Section 2 to such a subgraph
\(H\) directly, with its own rows.

\textbf{Lemma 3.2 (extreme rows).} \emph{In a proper three-bin graph,
any two distinct vertices of the same extreme row of a view are the ends
of a Hamilton path.}

\begin{figure}[htbp]
\centering
% GENERATED by make_figs_visual.py from make_fig_extreme_rows.py. Arrowed copy for paper/v7 (Lemma 3.2). Do not hand-edit.
% Each path is built by the induction of Lemma 3.2 and verified to be a Hamilton path.
\begin{tikzpicture}[x=0.8cm,y=0.8cm,
  ghost/.style={black!22,line width=0.5pt},
  pth/.style={blue!62!black,line width=1.5pt},
  crossedge/.style={red!70!black,line width=2.0pt,preaction={draw=red!18,line width=5.5pt,-}},
  cutline/.style={black!70,densely dashed,line width=0.8pt},
  vtx/.style={circle,draw=black!75,fill=white,minimum size=3.2mm,inner sep=0pt},
  endv/.style={vtx,fill=black!30},
  lab/.style={font=\scriptsize},
  panellabel/.style={font=\scriptsize,align=center},
]
\draw[ghost] (2.000,0.000) -- (3.000,0.000);
\draw[ghost] (2.000,0.000) -- (1.500,0.866);
\draw[ghost] (2.000,0.000) -- (2.500,0.866);
\draw[ghost] (3.000,0.000) -- (4.000,0.000);
\draw[ghost] (3.000,0.000) -- (2.500,0.866);
\draw[ghost] (3.000,0.000) -- (3.500,0.866);
\draw[ghost] (4.000,0.000) -- (3.500,0.866);
\draw[ghost] (4.000,0.000) -- (4.500,0.866);
\draw[ghost] (1.500,0.866) -- (2.500,0.866);
\draw[ghost] (1.500,0.866) -- (1.000,1.732);
\draw[ghost] (1.500,0.866) -- (2.000,1.732);
\draw[ghost] (2.500,0.866) -- (3.500,0.866);
\draw[ghost] (2.500,0.866) -- (2.000,1.732);
\draw[ghost] (2.500,0.866) -- (3.000,1.732);
\draw[ghost] (3.500,0.866) -- (4.500,0.866);
\draw[ghost] (3.500,0.866) -- (3.000,1.732);
\draw[ghost] (3.500,0.866) -- (4.000,1.732);
\draw[ghost] (4.500,0.866) -- (4.000,1.732);
\draw[ghost] (1.000,1.732) -- (2.000,1.732);
\draw[ghost] (2.000,1.732) -- (3.000,1.732);
\draw[ghost] (3.000,1.732) -- (4.000,1.732);
\draw[pth] (2.000,1.732) -- (1.000,1.732);
\draw[pth,-{Stealth[length=2.1mm,width=1.9mm]}] (2.000,1.732) -- (1.500,1.732);
\draw[pth] (1.000,1.732) -- (1.500,0.866);
\draw[pth,-{Stealth[length=2.1mm,width=1.9mm]}] (1.000,1.732) -- (1.250,1.299);
\draw[pth] (1.500,0.866) -- (2.500,0.866);
\draw[pth,-{Stealth[length=2.1mm,width=1.9mm]}] (1.500,0.866) -- (2.000,0.866);
\draw[pth] (2.500,0.866) -- (2.000,0.000);
\draw[pth,-{Stealth[length=2.1mm,width=1.9mm]}] (2.500,0.866) -- (2.250,0.433);
\draw[pth] (2.000,0.000) -- (3.000,0.000);
\draw[pth,-{Stealth[length=2.1mm,width=1.9mm]}] (2.000,0.000) -- (2.500,0.000);
\draw[pth] (3.000,0.000) -- (3.500,0.866);
\draw[pth,-{Stealth[length=2.1mm,width=1.9mm]}] (3.000,0.000) -- (3.250,0.433);
\draw[pth] (3.500,0.866) -- (4.000,0.000);
\draw[pth,-{Stealth[length=2.1mm,width=1.9mm]}] (3.500,0.866) -- (3.750,0.433);
\draw[pth] (4.000,0.000) -- (4.500,0.866);
\draw[pth,-{Stealth[length=2.1mm,width=1.9mm]}] (4.000,0.000) -- (4.250,0.433);
\draw[pth] (4.500,0.866) -- (4.000,1.732);
\draw[pth,-{Stealth[length=2.1mm,width=1.9mm]}] (4.500,0.866) -- (4.250,1.299);
\draw[pth] (4.000,1.732) -- (3.000,1.732);
\draw[pth,-{Stealth[length=2.1mm,width=1.9mm]}] (4.000,1.732) -- (3.500,1.732);
\node[vtx] at (2.000,0.000) {};
\node[vtx] at (3.000,0.000) {};
\node[vtx] at (4.000,0.000) {};
\node[vtx] at (1.500,0.866) {};
\node[vtx] at (2.500,0.866) {};
\node[vtx] at (3.500,0.866) {};
\node[vtx] at (4.500,0.866) {};
\node[vtx] at (1.000,1.732) {};
\node[endv] at (2.000,1.732) {};
\node[lab,above=1.2mm] at (2.000,1.732) {$u$};
\node[endv] at (3.000,1.732) {};
\node[lab,above=1.2mm] at (3.000,1.732) {$v$};
\node[vtx] at (4.000,1.732) {};
\node[panellabel] at (2.750,-0.750) {(a) neighbors};
\draw[ghost] (7.100,0.000) -- (8.100,0.000);
\draw[ghost] (7.100,0.000) -- (6.600,0.866);
\draw[ghost] (7.100,0.000) -- (7.600,0.866);
\draw[ghost] (8.100,0.000) -- (9.100,0.000);
\draw[ghost] (8.100,0.000) -- (7.600,0.866);
\draw[ghost] (8.100,0.000) -- (8.600,0.866);
\draw[ghost] (9.100,0.000) -- (8.600,0.866);
\draw[ghost] (9.100,0.000) -- (9.600,0.866);
\draw[ghost] (6.600,0.866) -- (7.600,0.866);
\draw[ghost] (6.600,0.866) -- (6.100,1.732);
\draw[ghost] (6.600,0.866) -- (7.100,1.732);
\draw[ghost] (7.600,0.866) -- (8.600,0.866);
\draw[ghost] (7.600,0.866) -- (7.100,1.732);
\draw[ghost] (7.600,0.866) -- (8.100,1.732);
\draw[ghost] (8.600,0.866) -- (9.600,0.866);
\draw[ghost] (8.600,0.866) -- (8.100,1.732);
\draw[ghost] (8.600,0.866) -- (9.100,1.732);
\draw[ghost] (9.600,0.866) -- (9.100,1.732);
\draw[ghost] (6.100,1.732) -- (7.100,1.732);
\draw[ghost] (7.100,1.732) -- (8.100,1.732);
\draw[ghost] (8.100,1.732) -- (9.100,1.732);
\draw[pth] (6.100,1.732) -- (7.100,1.732);
\draw[pth,-{Stealth[length=2.1mm,width=1.9mm]}] (6.100,1.732) -- (6.600,1.732);
\draw[pth] (7.100,1.732) -- (6.600,0.866);
\draw[pth,-{Stealth[length=2.1mm,width=1.9mm]}] (7.100,1.732) -- (6.850,1.299);
\draw[pth] (6.600,0.866) -- (7.600,0.866);
\draw[pth,-{Stealth[length=2.1mm,width=1.9mm]}] (6.600,0.866) -- (7.100,0.866);
\draw[pth] (7.600,0.866) -- (7.100,0.000);
\draw[pth,-{Stealth[length=2.1mm,width=1.9mm]}] (7.600,0.866) -- (7.350,0.433);
\draw[pth] (7.100,0.000) -- (8.100,0.000);
\draw[pth,-{Stealth[length=2.1mm,width=1.9mm]}] (7.100,0.000) -- (7.600,0.000);
\draw[pth] (8.100,0.000) -- (8.600,0.866);
\draw[pth,-{Stealth[length=2.1mm,width=1.9mm]}] (8.100,0.000) -- (8.350,0.433);
\draw[pth] (8.600,0.866) -- (9.100,0.000);
\draw[pth,-{Stealth[length=2.1mm,width=1.9mm]}] (8.600,0.866) -- (8.850,0.433);
\draw[pth] (9.100,0.000) -- (9.600,0.866);
\draw[pth,-{Stealth[length=2.1mm,width=1.9mm]}] (9.100,0.000) -- (9.350,0.433);
\draw[pth] (9.600,0.866) -- (9.100,1.732);
\draw[pth,-{Stealth[length=2.1mm,width=1.9mm]}] (9.600,0.866) -- (9.350,1.299);
\draw[pth] (9.100,1.732) -- (8.100,1.732);
\draw[pth,-{Stealth[length=2.1mm,width=1.9mm]}] (9.100,1.732) -- (8.600,1.732);
\draw[cutline] (5.425,-0.303) -- (6.775,2.035);
\node[vtx] at (7.100,0.000) {};
\node[vtx] at (8.100,0.000) {};
\node[vtx] at (9.100,0.000) {};
\node[vtx] at (6.600,0.866) {};
\node[vtx] at (7.600,0.866) {};
\node[vtx] at (8.600,0.866) {};
\node[vtx] at (9.600,0.866) {};
\node[endv] at (6.100,1.732) {};
\node[lab,above=1.2mm] at (6.100,1.732) {$u$};
\node[vtx] at (7.100,1.732) {};
\node[lab,above=1.2mm] at (7.100,1.732) {$u'$};
\node[endv] at (8.100,1.732) {};
\node[lab,above=1.2mm] at (8.100,1.732) {$v$};
\node[vtx] at (9.100,1.732) {};
\node[panellabel] at (7.850,-0.750) {(b) bin 3 of $u$ full};
\draw[ghost] (12.200,0.000) -- (13.200,0.000);
\draw[ghost] (12.200,0.000) -- (11.700,0.866);
\draw[ghost] (12.200,0.000) -- (12.700,0.866);
\draw[ghost] (13.200,0.000) -- (14.200,0.000);
\draw[ghost] (13.200,0.000) -- (12.700,0.866);
\draw[ghost] (13.200,0.000) -- (13.700,0.866);
\draw[ghost] (14.200,0.000) -- (13.700,0.866);
\draw[ghost] (14.200,0.000) -- (14.700,0.866);
\draw[ghost] (11.700,0.866) -- (12.700,0.866);
\draw[ghost] (11.700,0.866) -- (11.200,1.732);
\draw[ghost] (11.700,0.866) -- (12.200,1.732);
\draw[ghost] (12.700,0.866) -- (13.700,0.866);
\draw[ghost] (12.700,0.866) -- (12.200,1.732);
\draw[ghost] (12.700,0.866) -- (13.200,1.732);
\draw[ghost] (13.700,0.866) -- (14.700,0.866);
\draw[ghost] (13.700,0.866) -- (13.200,1.732);
\draw[ghost] (13.700,0.866) -- (14.200,1.732);
\draw[ghost] (14.700,0.866) -- (14.200,1.732);
\draw[ghost] (11.200,1.732) -- (12.200,1.732);
\draw[ghost] (12.200,1.732) -- (13.200,1.732);
\draw[ghost] (13.200,1.732) -- (14.200,1.732);
\draw[pth] (12.200,1.732) -- (11.200,1.732);
\draw[pth,-{Stealth[length=2.1mm,width=1.9mm]}] (12.200,1.732) -- (11.700,1.732);
\draw[pth] (11.200,1.732) -- (11.700,0.866);
\draw[pth,-{Stealth[length=2.1mm,width=1.9mm]}] (11.200,1.732) -- (11.450,1.299);
\draw[pth] (11.700,0.866) -- (12.200,0.000);
\draw[pth,-{Stealth[length=2.1mm,width=1.9mm]}] (11.700,0.866) -- (11.950,0.433);
\draw[pth] (12.200,0.000) -- (13.200,0.000);
\draw[pth,-{Stealth[length=2.1mm,width=1.9mm]}] (12.200,0.000) -- (12.700,0.000);
\draw[pth] (13.200,0.000) -- (12.700,0.866);
\draw[pth,-{Stealth[length=2.1mm,width=1.9mm]}] (13.200,0.000) -- (12.950,0.433);
\draw[crossedge] (12.700,0.866) -- (13.200,1.732);
\draw[crossedge,-{Stealth[length=2.1mm,width=1.9mm]}] (12.700,0.866) -- (12.950,1.299);
\draw[pth] (13.200,1.732) -- (13.700,0.866);
\draw[pth,-{Stealth[length=2.1mm,width=1.9mm]}] (13.200,1.732) -- (13.450,1.299);
\draw[pth] (13.700,0.866) -- (14.200,0.000);
\draw[pth,-{Stealth[length=2.1mm,width=1.9mm]}] (13.700,0.866) -- (13.950,0.433);
\draw[pth] (14.200,0.000) -- (14.700,0.866);
\draw[pth,-{Stealth[length=2.1mm,width=1.9mm]}] (14.200,0.000) -- (14.450,0.433);
\draw[pth] (14.700,0.866) -- (14.200,1.732);
\draw[pth,-{Stealth[length=2.1mm,width=1.9mm]}] (14.700,0.866) -- (14.450,1.299);
\draw[cutline] (13.875,-0.303) -- (12.525,2.035);
\node[vtx] at (12.200,0.000) {};
\node[vtx] at (13.200,0.000) {};
\node[vtx] at (14.200,0.000) {};
\node[vtx] at (11.700,0.866) {};
\node[vtx] at (12.700,0.866) {};
\node[lab,fill=white,inner sep=0.6pt,above left=0.4mm] at (12.700,0.866) {$w$};
\node[vtx] at (13.700,0.866) {};
\node[vtx] at (14.700,0.866) {};
\node[vtx] at (11.200,1.732) {};
\node[endv] at (12.200,1.732) {};
\node[lab,above=1.2mm] at (12.200,1.732) {$u$};
\node[vtx] at (13.200,1.732) {};
\node[lab,above=1.2mm] at (13.200,1.732) {$u'$};
\node[endv] at (14.200,1.732) {};
\node[lab,above=1.2mm] at (14.200,1.732) {$v$};
\node[panellabel] at (12.950,-0.750) {(c) bin 3 of $u$ not full};
\end{tikzpicture}
\caption{The three cases of Lemma 3.2 in $\Gamma((2,4,3),5)$, drawn with $x_1$ as the row
coordinate; the two vertices lie in the last row, at the top, and the arrows follow the path from
$u$ to $v$. (a) Neighbors: from $u$ to the first vertex of the row, through the rows below from
first vertex to last vertex, up to the last vertex of the row, and back along it to $v$. (b) Bin 3 of $u$ is full: every other vertex has more
balls in bin 2 than $u$, and the rest is a smaller graph (right of the dashed line). (c) Bin 3 of
$u$ is not full: the dashed line splits the graph into $x_3\ge u_3$ and $x_3\le u_3-1$, each part
has a path from the induction, and the edge $wu'$ (red) joins them. The paths drawn are the ones
the induction produces.}
\label{fig:extreme-rows}
\end{figure}
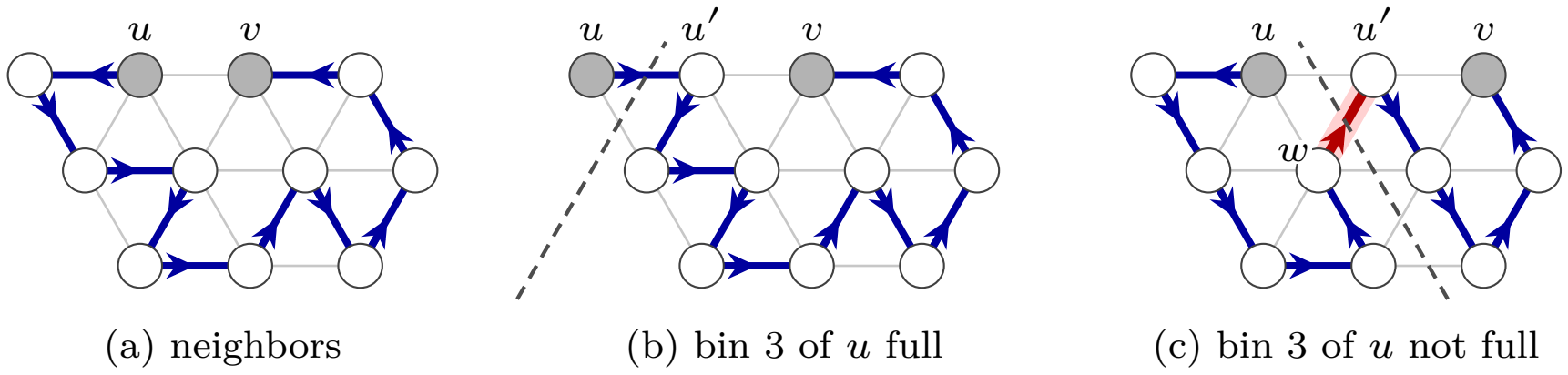

\emph{Proof.} We use induction on the order of the graph. Fix the view
\((i,j,k)\). The complement map (2.3) reverses the order of the rows
(Lemma 2.7), so we may assume that the two vertices lie in the last row
\(R_{t_1}\). By (R1) \(t_1>t_0\), so \(R_{t_1-1}\) is a row. Name the
two vertices \(u\) and \(v\) so that \(u\) comes before \(v\) in
\(R_{t_1}\). Figure \ref{fig:extreme-rows} shows the three cases below.

\emph{Neighbors.} Suppose that \(v\) directly follows \(u\). We first
find a path \(D\) from the first vertex to the last vertex of
\(R_{t_1-1}\) through all the vertices of the rows below \(R_{t_1}\). If
\(t_1-1=t_0\), the row \(R_{t_1-1}\) is such a path. Otherwise
\(R_{t_1-1}\) is internal, so it has at least two vertices by (R3). The
rows below \(R_{t_1}\) then form the subgraph \(x_i\le t_1-1\), on which
\(x_i\) takes the values \(t_0\) and \(t_1-1\), and \(x_j\) and \(x_k\)
take two values each on \(R_{t_1-1}\). By Lemma 3.1 it is a proper
three-bin graph with last row \(R_{t_1-1}\), and it is smaller, so the
induction hypothesis gives \(D\). The first vertices of consecutive rows
are adjacent, and so are their last vertices (Section 2.1). So we go
from \(u\) back along \(R_{t_1}\) to its first vertex, down to the first
vertex of \(R_{t_1-1}\), along \(D\) to the last vertex of
\(R_{t_1-1}\), up to the last vertex of \(R_{t_1}\), and back along
\(R_{t_1}\) to \(v\). This is a Hamilton path from \(u\) to \(v\).

\emph{Vertices that are not neighbors.} Suppose that some vertex of
\(R_{t_1}\) lies between \(u\) and \(v\). Let \(u'\) be the vertex after
\(u\) in \(R_{t_1}\). It arises from \(u\) by moving a ball from bin
\(k\) to bin \(j\), and \(v\) has more balls in bin \(j\) than \(u'\),
because \(v\) comes after \(u'\) in the row.

Suppose first that bin \(k\) of \(u\) is full. Every vertex has at most
\(t_1\) balls in bin \(i\) and at most \(a_k\) in bin \(k\), and \(u\)
has that many in both. So every vertex has at least as many balls in bin
\(j\) as \(u\), and a vertex with exactly as many has \(t_1\) balls in
bin \(i\) and \(a_k\) in bin \(k\), so it is \(u\). The graph without
\(u\) is therefore the subgraph \(x_j\ge u_j+1\). It contains
\(R_{t_1-1}\), \(u'\) and \(v\), so every coordinate takes two values on
it, and by Lemma 3.1 it is a proper three-bin graph, whose last row is
\(R_{t_1}\) without \(u\). By the induction hypothesis it has a Hamilton
path from \(u'\) to \(v\), and \(u\) followed by that path is a Hamilton
path from \(u\) to \(v\).

Suppose instead that bin \(k\) of \(u\) is not full. Split the graph
into the part with \(x_k\ge u_k\) and the part with \(x_k\le u_k-1\).
Let \(w\) be the vertex obtained from \(u\) by moving a ball from bin
\(i\) to bin \(j\). Moving a ball from bin \(k\) to bin \(i\) then
carries \(w\) to \(u'\). The first part contains \(u\), \(w\) and the
vertex obtained from \(u\) by moving a ball from bin \(i\) to bin \(k\).
The second part contains \(u'\), \(v\) and the vertex obtained from
\(u'\) by moving a ball from bin \(i\) to bin \(j\). These moves are
possible: bin \(i\) of \(u\) and of \(u'\) holds \(t_1\ge1\) balls by
(R1), bin \(j\) of \(u\) is not full because \(u'\) has more balls
there, bin \(k\) of \(u\) is not full, and bin \(j\) of \(u'\) is not
full because \(v\) has more balls there. So every coordinate takes two
values on each part, and by Lemma 3.1 both parts are proper three-bin
graphs, each smaller than the graph. In the first part take \(k\) as the
row coordinate. Its least value there is \(u_k\), so \(u\) and \(w\) lie
in the first row, and the induction hypothesis gives a Hamilton path of
the first part from \(u\) to \(w\). In the second part keep \(i\) as the
row coordinate. Then \(u'\) and \(v\) lie in its last row \(x_i=t_1\),
and the induction hypothesis gives a Hamilton path of the second part
from \(u'\) to \(v\). With the edge \(wu'\) the two paths form a
Hamilton path from \(u\) to \(v\). \(\blacksquare\)

\textbf{Corollary 3.3 (three bins).} \emph{Every proper three-bin graph
has a Hamilton cycle.}

\emph{Proof.} Let \(i\) be a coordinate of least capacity and \(j\),
\(k\) the other two, so that \(a_i<a_j+a_k\). Take the view with row
coordinate \(i\). By the proof of (R3), bins \(j\) and \(k\) of a row
with a single vertex are both empty or both full. By (2.4), bins \(j\)
and \(k\) hold \(\min(s,a_j+a_k)>0\) balls between them in the first row
and \(\max(0,s-a_i)<a_j+a_k\) in the last, since \(s\) is proper. So the
first row is a single vertex only if \(s\ge a_j+a_k\), and the last row
only if \(s\le a_i\). Since \(a_i<a_j+a_k\), these cannot both hold, so
some extreme row has at least two vertices, and two consecutive vertices
of a row are adjacent. Lemma 3.2 joins them by a Hamilton path. The
graph has at least three vertices (Lemma 2.1), so the path and the edge
form a Hamilton cycle. \(\blacksquare\)

Corollary 3.3 is Theorem 1.1 with three bins.

\hypertarget{four-or-more-bins}{%
\section{4. Four or more bins}\label{four-or-more-bins}}

This section proves Theorem 1.2: with four or more bins and a proper
sum, any two distinct vertices \(u\) and \(v\) are joined by a path of
every length from their distance to \(n-1\), where \(n\) is the order of
the graph. The proof is by induction on the total capacity. We cut the
graph in two along a coordinate in which \(u\) and \(v\) differ, so that
\(u\) lies in the first half and \(v\) in the second. The path starts at
\(u\), visits some number of vertices of the first half, crosses to the
second half, and ends at \(v\) by a path that induction provides. We can
choose how many vertices to visit in each half, and this gives every
length. For a long path one thing can go wrong: if the only place to
cross to is \(v\) itself, the path ends before it has used the second
half. We show that this happens at no more than one place, which a long
path can avoid. Short paths are built directly.

The induction needs a second half with at least four bins. In a first
half with three bins the Hamilton cycle of Corollary 3.3 is enough. If
the whole graph has four bins, a second half with four bins can still be
chosen, if necessary after passing to the complement, unless \(u\) and
\(v\) differ only in bins of capacity one. Section 4.3 treats these
pairs directly.

The \emph{distance} \(\operatorname{dist}(u,v)\) of two vertices is the
number of edges of a shortest path between them. It equals
\(\tfrac12\sum_i|u_i-v_i|\). A unit transfer lowers \(\sum_i|x_i-v_i|\)
by at most two, and while \(x\ne v\) some transfer lowers it by two:
since \(x\) and \(v\) have the same sum, there are bins with \(x_l>v_l\)
and \(x_i<v_i\), and a ball can move from bin \(l\) to bin \(i\) because
\(x_l>0\) and \(x_i<a_i\). We use Section 2 and Corollary 3.3.

\hypertarget{degrees-and-distances}{%
\subsection{4.1. Degrees and distances}\label{degrees-and-distances}}

\textbf{Lemma 4.1 (degrees and distances).} \emph{Let \(\Gamma(a,s)\)
have \(d\ge3\) bins, a proper sum and order \(n\).}

\begin{enumerate}
\def\labelenumi{\arabic{enumi}.}
\tightlist
\item
  \emph{Every vertex has at least \(d-1\) neighbors.}
\item
  \emph{Any two distinct vertices have distance at most \(n-2\).}
\end{enumerate}

\emph{Proof.} Let \(x\) be a vertex. By Lemma 2.1 it has a neighbor
\(y=x-e_i+e_j\). For each bin \(k\notin\{i,j\}\) the proof of Lemma 2.1
gives a common neighbor \(z_k\) of \(x\) and \(y\), which differs from
\(x\) in coordinate \(k\) and agrees with \(x\) outside \(\{i,j,k\}\).
So the \(d-2\) vertices \(z_k\) are distinct, and none of them is \(y\),
which agrees with \(x\) outside \(\{i,j\}\). With \(y\) they are \(d-1\)
neighbors of \(x\).

For the second statement, let \(w\) and \(v\) be distinct vertices. A
shortest path from \(w\) to \(v\) has \(\operatorname{dist}(w,v)+1\)
vertices and contains only one neighbor of \(w\). By the first statement
\(w\) has another one, so \(\operatorname{dist}(w,v)+2\le n\).
\(\blacksquare\)

Part 1 is used in Lemma 4.3, where it gives \(u\) two neighbors on the
interface of the first half, that is, among its vertices with an edge to
the second half (Section 2.3), so that a path can avoid ending at a
given vertex. Part 2 is used in Lemma 4.4, where it lets a path in the
second half have one vertex fewer than a Hamilton path.

\hypertarget{cutting-between-the-ends}{%
\subsection{4.2. Cutting between the
ends}\label{cutting-between-the-ends}}

Three lemmas carry out the plan. Lemma 4.2 shows that the crossing can
go wrong at no more than one vertex, Lemma 4.3 builds the first piece of
the path inside the first half, and Lemma 4.4 crosses the cut and
finishes the path by induction.

Let \(d\ge4\), let \(s\) be proper, and let \(u\) and \(v\) be distinct
vertices. Choose a separating coordinate \(i\) with \(u_i<v_i\) and use
the cut of \(x_i\) at \(c=u_i\). So \(u\) lies in the half \(H^-\),
where \(x_i\le c\), and \(v\) in the half \(H^+\), where \(x_i\ge c+1\).
We write \(n\) for the order of \(\Gamma(a,s)\), and \(n^-\) and \(n^+\)
for the orders of the halves. Lemma 4.4 assumes that

\[
 d\ge5\qquad\hbox{or}\qquad a_i\ge c+2,
 \tag{4.1}
\]

and Lemmas 4.2 and 4.3 do not. In \(H^+\) bin \(i\) has capacity
\(a_i-c-1\), and it is deleted only when \(a_i=c+1\) (Section 2.3). So
under (4.1) the half \(H^+\) has at least four bins. This half is the
single vertex \(v\) if \(s=c+1\), and otherwise its sum is proper: after
subtracting \(c+1\) from \(x_i\) the sum is \(s-c-1\) and the total
capacity is \(A-c-1\). The half \(H^-\) has \(d\) bins if \(c\ge1\) and
\(d-1\ge3\) bins if \(c=0\). It is the single vertex \(u\) or its sum is
proper.

A vertex \(x\) of \(H^-\) with \(x_i=c\) crosses the cut by moving one
ball into bin \(i\) from any other bin that is not empty. Bin \(i\) has
room because \(c+1\le v_i\le a_i\), and some other bin is not empty
because \(s\ge v_i>c\), so \(x\) has at least one neighbor in \(H^+\).
These neighbors are the vertices

\[
 x+e_i-e_l,\qquad l\ne i,\quad x_l>0,
 \tag{4.2}
\]

and any two of them are adjacent. In particular the interface of \(H^-\)
is the set of its vertices with \(x_i=c\), and it contains \(u\).

\textbf{Lemma 4.2 (crossing to the wrong vertex).} \emph{If
\(H^+\ne\{v\}\), then at most one vertex of the interface of \(H^-\) has
\(v\) as its only neighbor in \(H^+\).}

\emph{Proof.} Let \(x\) be such a vertex. By (4.2) all balls outside bin
\(i\) lie in one bin \(l\), so \(x=c\,e_i+(s-c)e_l\) and
\(v=(c+1)e_i+(s-c-1)e_l\). Since \(H^+\ne\{v\}\), we have \(s-c-1\ge1\).
So \(v\) determines \(l\), and hence \(x\). \(\blacksquare\)

\textbf{Lemma 4.3 (paths in the first half).} \emph{Suppose that Theorem
1.2 holds for all graphs with at least four bins and total capacity less
than \(A\). Let \(2\le t\le n^-\).}

\begin{enumerate}
\def\labelenumi{\arabic{enumi}.}
\tightlist
\item
  \emph{There is a path in \(H^-\) with \(t\) vertices from \(u\) to a
  vertex of the interface.}
\item
  \emph{Let \(z\) be a vertex of \(H^-\). For \(t'=t\) or for \(t'=t+1\)
  there is such a path with \(t'\le n^-\) vertices that does not end at
  \(z\).}
\end{enumerate}

Part 1 gives the first piece of the path with any prescribed number of
vertices. Part 2 lets it avoid ending at a given vertex, at the cost of
at most one more vertex.

\emph{Proof.} Since \(n^-\ge2\), the sum of \(H^-\) is proper.

Let \(c=0\). Then every vertex of \(H^-\) is on the interface, so it is
enough to walk from \(u\) along a Hamilton cycle of \(H^-\). The graph
\(H^-\) has such a cycle: with three bins by Corollary 3.3, and with
more because Theorem 1.2 joins two adjacent vertices by a Hamilton path.
The first \(t\) vertices of this cycle, starting at \(u\), are a path as
in part 1. The cycle can be followed in two directions. If the \(t\)-th
vertex is \(z\) in both, then \(t-1\) steps in either direction lead to
the same vertex, so \(n^-=2(t-1)\). Since \(n^-\ge3\) (Lemma 2.1), this
forces \(t\ge3\), so \(t<2(t-1)=n^-\), and the vertex after \(z\) is the
end of a path with \(t+1\) vertices.

Let \(c\ge1\). Then \(H^-\) has \(d\ge4\) bins and a total capacity less
than \(A\). So it is enough to find two neighbors of \(u\) in \(H^-\)
with \(x_i=c\). One of them is not \(z\), and by Theorem 1.2 for \(H^-\)
paths with any number of vertices from \(2\) to \(n^-\) lead to it. The
vertices of \(H^-\) with \(x_i=c\) form a graph on the other \(d-1\ge3\)
bins with sum \(s-c\). This sum is positive, and it is less than the
total capacity of these bins because the sum of \(H^-\) is proper. So by
Lemma 4.1 the vertex \(u\) has at least two neighbors in this graph.
\(\blacksquare\)

\textbf{Lemma 4.4 (every length across a cut).} \emph{Suppose that
Theorem 1.2 holds for all graphs with at least four bins and total
capacity less than \(A\), and that (4.1) holds. Then \(u\) and \(v\) are
joined by a path of every length from \(\operatorname{dist}(u,v)\) to
\(n-1\).}

\emph{Proof.} We treat the degenerate case \(H^+=\{v\}\) first.
Otherwise, for lengths at most \(n^+\) we build paths that enter \(H^+\)
on their first or second edge, and for longer ones paths that first
spend vertices in \(H^-\), by Lemma 4.3.

Suppose first that \(H^+=\{v\}\). By (4.2) every vertex of the interface
is adjacent to \(v\). So \(uv\) is an edge, of length \(1\), and for
\(2\le t\le n^-\) a path with \(t\) vertices from Lemma 4.3 can be
followed by \(v\), which gives a path with \(t+1\) vertices, of length
\(t\). The lengths are therefore \(1,\ldots,n^-\), and \(n^-=n-1\).

Now let \(H^+\ne\{v\}\), so that \(s\ge c+2\). Theorem 1.2 applies to
\(H^+\). Distances in \(H^+\) are distances in \(\Gamma(a,s)\): both are
half the sum of the absolute differences of the coordinates, and
subtracting \(c+1\) from \(x_i\), or deleting bin \(i\) when \(x_i\) is
constant on \(H^+\), does not change that sum.

\emph{Lengths from \(\operatorname{dist}(u,v)\) to \(n^+\).} If
\(\operatorname{dist}(u,v)\ge2\), choose a bin \(l\) with \(u_l>v_l\)
and put \(w=u+e_i-e_l\). This is a vertex of \(H^+\), and
\(\operatorname{dist}(w,v)=\operatorname{dist}(u,v)-1\ge1\). Go from
\(u\) to \(w\) and on to \(v\) in \(H^+\), by a path of any length from
\(\operatorname{dist}(u,v)-1\) to \(n^+-1\); with the edge \(uw\), the
lengths run from \(\operatorname{dist}(u,v)\) to \(n^+\).

If \(\operatorname{dist}(u,v)=1\), the edge \(uv\) has length \(1\). If
\(u\) has another neighbor \(w\) in \(H^+\), then \(w\) is adjacent to
\(v\), and going from \(u\) to \(w\) and on to \(v\) gives the lengths
from \(2\) to \(n^+\). Otherwise \(u=c\,e_i+(s-c)e_l\) for some \(l\),
as in Lemma 4.2. Choose a bin \(j\ne i,l\) and put

\[
 y=u-e_l+e_j,\qquad w=y+e_i-e_l.
\]

Both are vertices because \(s-c\ge2\). The vertex \(y\) is adjacent to
\(v=u+e_i-e_l\), so \(u,y,v\) is a path of length \(2\). The vertex
\(w\) of \(H^+\) is adjacent to \(y\) and to \(v\). So going from \(u\)
through \(y\) and \(w\) and on to \(v\) in \(H^+\) gives the lengths
from \(3\) to \(n^++1\).

\emph{Lengths \(\ell\) from \(n^++1\) to \(n-1\).} A path of length
\(\ell\) has \(\ell+1\) vertices, at most \(n^+\) of them in \(H^+\), so
it must spend at least \(\ell+1-n^+\) vertices in \(H^-\). Put
\(t=\ell+1-n^+\), so that \(2\le t\le n^-\). The danger is a crossing
that lands on \(v\) too early, and part 2 of Lemma 4.3 avoids it. Lemma
4.3 gives a path in \(H^-\) with \(t\) or \(t+1\) vertices from \(u\) to
a vertex \(x\) of the interface that has a neighbor \(w\ne v\) in
\(H^+\): for \(z\) take the vertex of Lemma 4.2, if there is one. Cross
to \(w\) and go on to \(v\) by a path in \(H^+\) with \(n^+\) vertices
in the first case and \(n^+-1\) in the second. The second is possible
because \(\operatorname{dist}(w,v)\le n^+-2\), by Lemma 4.1. In both
cases the path has \(t+n^+=\ell+1\) vertices. With the first range, this
gives every length from \(\operatorname{dist}(u,v)\) to \(n-1\).
\(\blacksquare\)

\hypertarget{separating-coordinates-of-capacity-one}{%
\subsection{4.3. Separating coordinates of capacity
one}\label{separating-coordinates-of-capacity-one}}

Lemma 4.4 does not apply when there are four bins and every separating
coordinate has capacity one. Each such cut leaves the half \(H^+\) with
three bins, also after passing to the complement. We write the paths
down instead.

\textbf{Lemma 4.5 (separating coordinates of capacity one).} \emph{Let
\(d=4\), let \(s\) be proper, and let \(u\) and \(v\) be distinct
vertices of \(\Gamma(a,s)\) such that every separating coordinate has
capacity one. Then \(u\) and \(v\) are joined by a path of every length
from \(\operatorname{dist}(u,v)\) to \(n-1\).}

\emph{Proof.} On a separating coordinate one of the two vertices has the
entry \(1\) and the other \(0\), and the two vertices have the same sum.
So there are two or four separating coordinates.

If there are four, the graph is the octahedron \(\Gamma((1,1,1,1),2)\),
and up to the order of the bins \(u=1010\) and \(v=0101\). The paths

\[
 \begin{aligned}
 &1010,\,1001,\,0101; & &1010,\,1100,\,0110,\,0101;\\
 &1010,\,1100,\,0110,\,0011,\,0101;\qquad & &1010,\,1100,\,0110,\,0011,\,1001,\,0101
 \end{aligned}
\]

have the lengths \(2\), \(3\), \(4\) and \(5\).

If there are two, number the bins so that \(a=(1,1,\alpha,\beta)\),
\(u=(1,0,y,z)\) and \(v=(0,1,y,z)\). The edge \(uv\) has length \(1\). A
path of length \(2\) goes through \((0,0,y+1,z)\) if \(y<\alpha\) and
through \((1,1,y-1,z)\) if \(y=\alpha\).

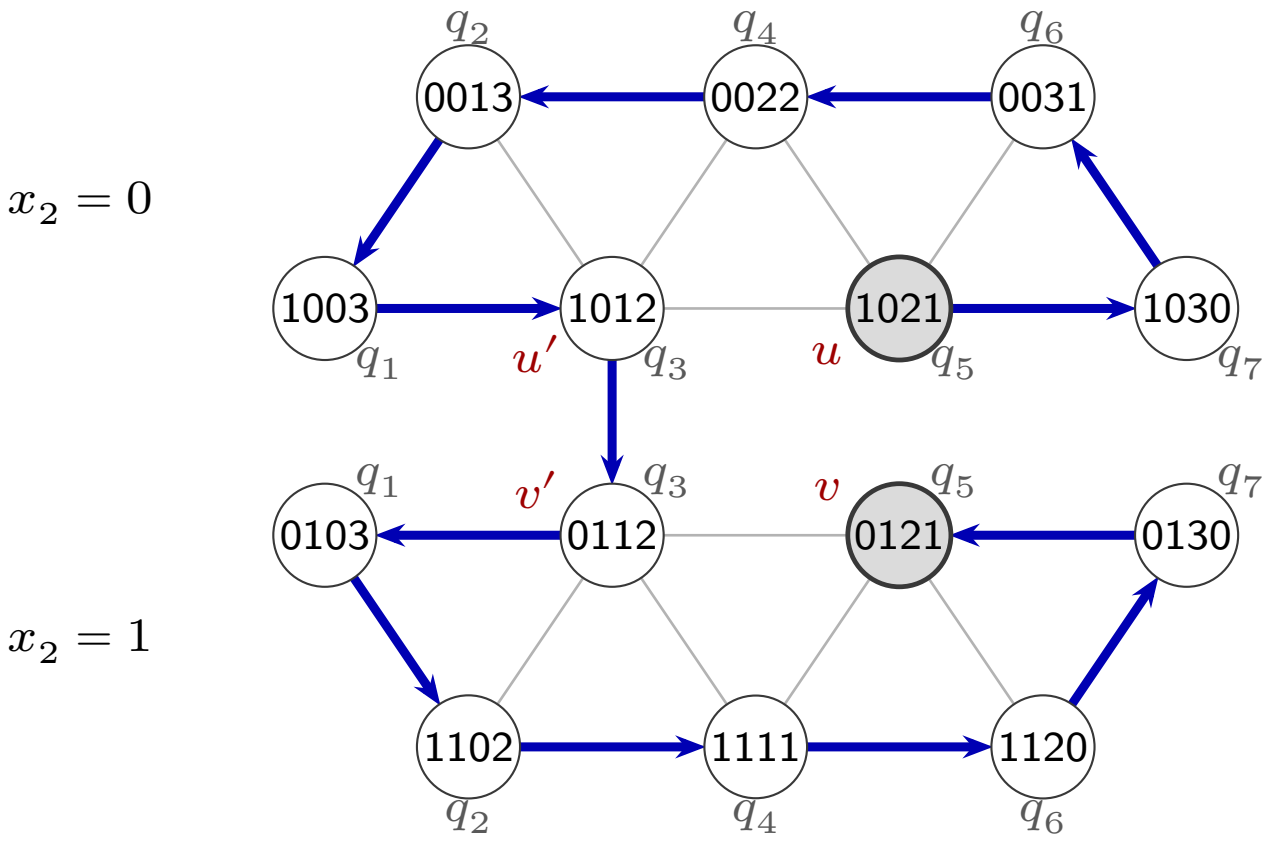
\begin{figure}[htbp]
\centering
% GENERATED by make_figs.py. Do not hand-edit. Paths are checked before emission.
\begin{tikzpicture}[
  graphedge/.style={black!30,line width=0.5pt},
  pathedge/.style={blue!70!black,line width=1.7pt},
  segedge/.style={red!62!black,line width=1.4pt,dashed},
  rayedge/.style={green!45!black,line width=1.2pt,densely dotted},
  vertex/.style={circle,draw=black!78,fill=white,minimum size=6.4mm,inner sep=0.6pt,font=\scriptsize},
  endvertex/.style={vertex,fill=black!14,line width=0.9pt},
  dot/.style={circle,fill=black!45,minimum size=2.6pt,inner sep=0pt},
  pdot/.style={circle,fill=blue!70!black,minimum size=4.6pt,inner sep=0pt},
  qdot/.style={circle,draw=green!45!black,fill=white,line width=1.1pt,minimum size=5.4pt,inner sep=0pt},
  lab/.style={font=\footnotesize},
]
\draw[graphedge] (0.950,2.900) -- (1.900,4.300);
\draw[graphedge] (1.900,4.300) -- (2.850,2.900);
\draw[graphedge] (2.850,2.900) -- (3.800,4.300);
\draw[graphedge] (3.800,4.300) -- (4.750,2.900);
\draw[graphedge] (4.750,2.900) -- (5.700,4.300);
\draw[graphedge] (5.700,4.300) -- (6.650,2.900);
\draw[graphedge] (0.950,2.900) -- (2.850,2.900);
\draw[graphedge] (1.900,4.300) -- (3.800,4.300);
\draw[graphedge] (2.850,2.900) -- (4.750,2.900);
\draw[graphedge] (3.800,4.300) -- (5.700,4.300);
\draw[graphedge] (4.750,2.900) -- (6.650,2.900);
\draw[graphedge] (0.950,1.400) -- (1.900,0.000);
\draw[graphedge] (1.900,0.000) -- (2.850,1.400);
\draw[graphedge] (2.850,1.400) -- (3.800,0.000);
\draw[graphedge] (3.800,0.000) -- (4.750,1.400);
\draw[graphedge] (4.750,1.400) -- (5.700,0.000);
\draw[graphedge] (5.700,0.000) -- (6.650,1.400);
\draw[graphedge] (0.950,1.400) -- (2.850,1.400);
\draw[graphedge] (1.900,0.000) -- (3.800,0.000);
\draw[graphedge] (2.850,1.400) -- (4.750,1.400);
\draw[graphedge] (3.800,0.000) -- (5.700,0.000);
\draw[graphedge] (4.750,1.400) -- (6.650,1.400);
\draw[pathedge,-{Stealth[length=2mm]},shorten <=3.3mm,shorten >=3.3mm] (4.750,2.900) -- (6.650,2.900);
\draw[pathedge,-{Stealth[length=2mm]},shorten <=3.3mm,shorten >=3.3mm] (6.650,2.900) -- (5.700,4.300);
\draw[pathedge,-{Stealth[length=2mm]},shorten <=3.3mm,shorten >=3.3mm] (5.700,4.300) -- (3.800,4.300);
\draw[pathedge,-{Stealth[length=2mm]},shorten <=3.3mm,shorten >=3.3mm] (3.800,4.300) -- (1.900,4.300);
\draw[pathedge,-{Stealth[length=2mm]},shorten <=3.3mm,shorten >=3.3mm] (1.900,4.300) -- (0.950,2.900);
\draw[pathedge,-{Stealth[length=2mm]},shorten <=3.3mm,shorten >=3.3mm] (0.950,2.900) -- (2.850,2.900);
\draw[pathedge,-{Stealth[length=2mm]},shorten <=3.3mm,shorten >=3.3mm] (2.850,2.900) -- (2.850,1.400);
\draw[pathedge,-{Stealth[length=2mm]},shorten <=3.3mm,shorten >=3.3mm] (2.850,1.400) -- (0.950,1.400);
\draw[pathedge,-{Stealth[length=2mm]},shorten <=3.3mm,shorten >=3.3mm] (0.950,1.400) -- (1.900,0.000);
\draw[pathedge,-{Stealth[length=2mm]},shorten <=3.3mm,shorten >=3.3mm] (1.900,0.000) -- (3.800,0.000);
\draw[pathedge,-{Stealth[length=2mm]},shorten <=3.3mm,shorten >=3.3mm] (3.800,0.000) -- (5.700,0.000);
\draw[pathedge,-{Stealth[length=2mm]},shorten <=3.3mm,shorten >=3.3mm] (5.700,0.000) -- (6.650,1.400);
\draw[pathedge,-{Stealth[length=2mm]},shorten <=3.3mm,shorten >=3.3mm] (6.650,1.400) -- (4.750,1.400);
\node[vertex] at (0.950,2.900) {$\mathsf{1003}$};
\node[lab,black!65] at (1.310,2.540) {$q_{1}$};
\node[vertex] at (1.900,4.300) {$\mathsf{0013}$};
\node[lab,black!65] at (1.900,4.760) {$q_{2}$};
\node[vertex] at (2.850,2.900) {$\mathsf{1012}$};
\node[lab,black!65] at (3.210,2.540) {$q_{3}$};
\node[vertex] at (3.800,4.300) {$\mathsf{0022}$};
\node[lab,black!65] at (3.800,4.760) {$q_{4}$};
\node[endvertex] at (4.750,2.900) {$\mathsf{1021}$};
\node[lab,black!65] at (5.110,2.540) {$q_{5}$};
\node[vertex] at (5.700,4.300) {$\mathsf{0031}$};
\node[lab,black!65] at (5.700,4.760) {$q_{6}$};
\node[vertex] at (6.650,2.900) {$\mathsf{1030}$};
\node[lab,black!65] at (7.010,2.540) {$q_{7}$};
\node[vertex] at (0.950,1.400) {$\mathsf{0103}$};
\node[lab,black!65] at (1.310,1.760) {$q_{1}$};
\node[vertex] at (1.900,0.000) {$\mathsf{1102}$};
\node[lab,black!65] at (1.900,-0.460) {$q_{2}$};
\node[vertex] at (2.850,1.400) {$\mathsf{0112}$};
\node[lab,black!65] at (3.210,1.760) {$q_{3}$};
\node[vertex] at (3.800,0.000) {$\mathsf{1111}$};
\node[lab,black!65] at (3.800,-0.460) {$q_{4}$};
\node[endvertex] at (4.750,1.400) {$\mathsf{0121}$};
\node[lab,black!65] at (5.110,1.760) {$q_{5}$};
\node[vertex] at (5.700,0.000) {$\mathsf{1120}$};
\node[lab,black!65] at (5.700,-0.460) {$q_{6}$};
\node[vertex] at (6.650,1.400) {$\mathsf{0130}$};
\node[lab,black!65] at (7.010,1.760) {$q_{7}$};
\node[lab,text=red!62!black] at (4.270,2.600) {$u$};
\node[lab,text=red!62!black] at (4.270,1.700) {$v$};
\node[lab,text=red!62!black] at (2.350,2.600) {$u'$};
\node[lab,text=red!62!black] at (2.350,1.700) {$v'$};
\node[lab,anchor=east] at (-0.050,3.6) {$x_2=0$};
\node[lab,anchor=east] at (-0.050,0.7) {$x_2=1$};
\end{tikzpicture}
\caption{Lemma 4.5 in $\Gamma((1,1,3,3),4)$, with $u=1021$ and $v=0121$. Above, the graph $G_0$ of the
vertices with $x_2=0$; below, the graph $G_1$ of those with $x_2=1$. In each, the vertices of its
strip are $q_1,\ldots,q_7$, counted in that strip, and $q_r$ is adjacent to $q_{r+1}$ and to
$q_{r+2}$. The arrows show the longest of the paths in the proof, with $u'=1012$ and $v'=0112$;
each half is the path of Lemma 2.9. Here $u$ and $u'$ are $q_5$ and $q_3$ of the first strip, and
$v$ and $v'$ are $q_5$ and $q_3$ of the second; the positions in the two strips need not agree,
and only the difference of two within each pair matters. Edges between $G_0$ and $G_1$ other than
$u'v'$ are not drawn.}
\label{fig:two-strips}
\end{figure}

\emph{Longer paths.} The value of \(x_2\) splits the graph into two
parts, one containing \(u\) and the other \(v\). We find a path with any
number of vertices inside each part and join the two paths by one edge;
Figure \ref{fig:two-strips} shows an example. Suppose that a ball of
\(u\) can move between bins \(3\) and \(4\), and let \(u'\) be the
resulting vertex. Moving the ball of bin \(1\) into bin \(2\) carries
\(u\) to \(v\), and it carries \(u'\) to a neighbor \(v'\) of \(u'\),
which arises from \(v\) by the same move between bins \(3\) and \(4\).
Let \(G_0\) be the graph on the vertices with \(x_2=0\), which contains
\(u\) and \(u'\), and \(G_1\) the graph on those with \(x_2=1\), which
contains \(v\) and \(v'\).

Each part is the strip of two rows of a three-bin graph. Since \(u'\)
exists, bins \(3\) and \(4\) of \(u\) hold at least one ball between
them and have at least one empty place, so
\(1\le y+z\le\alpha+\beta-1\). Delete the coordinate \(x_2\), which is
constant on each part, and keep the labels \(1\), \(3\), \(4\) of the
other three. Then \(G_0\) becomes \(\Gamma((1,\alpha,\beta),1+y+z)\) and
\(G_1\) becomes \(\Gamma((1,\alpha,\beta),y+z)\), and both sums are
proper, since the total capacity is \(1+\alpha+\beta\). In the view
\((1,3,4)\) each of these graphs consists of its two rows \(x_1=0\) and
\(x_1=1\), because \(a_1=1\), so its vertices, listed by the value of
\(2x_3+x_1\), form a strip (Section 2.4). Call it \(q_1,\ldots,q_h\) for
\(G_0\), where \(h=|G_0|\). The vertices \(u\) and \(u'\) agree in
\(x_1\), and their values of \(x_3\) differ by one, so they are \(q_m\)
and \(q_{m+2}\) for some \(m\), in one order or the other. In the same
way \(v\) and \(v'\) are two places apart in the strip of \(G_1\). The
places are counted in each strip separately; they need not be the same
in \(G_0\) and in \(G_1\).

\emph{For \(2\le t\le h\) there is a path with \(t\) vertices from
\(q_m\) to \(q_{m+2}\).} For \(t=2\) this is an edge. For \(t\ge3\)
extend the three terms \(q_m,q_{m+1},q_{m+2}\) one place at a time, on
either side where a term remains, until there are \(t\) of them. These
\(t\) consecutive terms form a strip in which \(q_m\) and \(q_{m+2}\)
are still two places apart, and Lemma 2.9 gives a path between them
through all \(t\) terms. The same holds in the strip of \(G_1\).

So \(G_0\) has a path from \(u\) to \(u'\) with any number of vertices
from \(2\) to \(|G_0|\), and \(G_1\) has a path from \(v'\) to \(v\)
with any number from \(2\) to \(|G_1|\). Joined by the edge \(u'v'\)
they give all lengths from \(3\) to \(n-1\).

\emph{No such \(u'\).} It remains to treat the case in which no ball of
\(u\) can move between bins \(3\) and \(4\). If one of these bins holds
a ball, then the other is full, so it holds a ball too, and the first is
also full. So the two bins are both empty or both full, and \(u\) is
\((1,0,0,0)\) or \((1,0,\alpha,\beta)\). Then \(s=1\) or \(s=A-1\), and
the graph is \(K_4\) (Lemma 2.1), in which any two vertices are also
joined by a path of length \(3\). \(\blacksquare\)

\hypertarget{proofs-of-theorems-1.2-and-1.1}{%
\subsection{4.4. Proofs of Theorems 1.2 and
1.1}\label{proofs-of-theorems-1.2-and-1.1}}

\emph{Proof of Theorem 1.2.} We use induction on the total capacity
\(A\), for all \(d\ge4\) at once. Every pair falls under Lemma 4.4 or
Lemma 4.5, possibly after passing to the complement. Let \(u\) and \(v\)
be distinct vertices. If \(d=4\) and every separating coordinate has
capacity one, use Lemma 4.5. Otherwise choose a separating coordinate
\(i\), with \(a_i\ge2\) if \(d=4\), and exchange the names \(u\) and
\(v\) if necessary so that \(u_i<v_i\). If (4.1) holds, use Lemma 4.4.
If not, then \(d=4\) and \(a_i=u_i+1=v_i\). In this case we pass to the
complement \(x\mapsto a-x\) of (2.3), which preserves distances, and
exchange the names of the ends. The new \(u_i\) is \(a_i-v_i=0\), and
\(a_i\ge2\), so now (4.1) holds. \(\blacksquare\)

\emph{Proof of Theorem 1.1.} With three bins this is Corollary 3.3. With
four or more bins take an edge \(uv\). By Theorem 1.2 there is a
Hamilton path from \(u\) to \(v\). It has at least three vertices by
Lemma 2.1, so together with the edge \(uv\) it is a Hamilton cycle.
\(\blacksquare\)

A note in the companion repository gives a second proof of Theorem 1.1
by an explicit construction. It builds a Hamilton cycle on every proper
level of the box at once, adding one bin at a time and splicing together
copies of the cycles of the smaller box. No proof in this paper uses it.

\hypertarget{part-ii.-hamilton-paths-with-three-bins}{%
\section{Part II. Hamilton paths with three
bins}\label{part-ii.-hamilton-paths-with-three-bins}}

Part II proves Theorem 1.3. Section 5 shows that a blocked pair is never
the pair of ends of a Hamilton path, and Section 6 that every other pair
is.

\hypertarget{blocked-pairs-are-obstructions}{%
\section{5. Blocked pairs are
obstructions}\label{blocked-pairs-are-obstructions}}

\emph{This section proves that no blocked pair is the pair of ends of a
Hamilton path (Propositions 5.1 and 5.2). Proposition 5.3 shows that the
corridor pairs are the only pairs whose deletion disconnects the graph.}

\textbf{Proposition 5.1 (corridor pairs).} \emph{A corridor pair cannot
be the ends of a Hamilton path.}

\emph{Proof.} Let \(\{u,v\}=R_t\) be the corridor pair, so that
\(t_0<t<t_1\) (Definition 2.4). An edge changes the row coordinate by at
most one. After \(u\) and \(v\) are deleted, the rows below \(t\) and
the rows above \(t\) are nonempty and lie in different components. If a
Hamilton path from \(u\) to \(v\) existed, deleting its ends would leave
a path through every remaining vertex, which is connected.
\(\blacksquare\)

\begin{figure}[tbp]
\centering
% GENERATED by make_figs_visual.py from make_fig_forced.py. Banded copy for paper/v7 (Proposition 5.2). Do not hand-edit.
% Forced edges of Proposition 5.2; degree-two vertices and neighbor sets checked.
\begin{tikzpicture}[x=1.22cm,y=1.22cm,
  ghost/.style={black!22,line width=0.5pt},
  pth/.style={blue!62!black,line width=1.5pt},
  brk/.style={orange!85!black,line width=1.5pt},
  hot/.style={red!75!black,line width=2.0pt,preaction={draw=red!18,line width=5.5pt,-}},
  hotdash/.style={red!75!black,line width=1.3pt,densely dashed},
  region/.style={fill=black!8,draw=black!8,line width=6mm,line join=round,line cap=round},
  vtx/.style={circle,draw=black!75,fill=white,minimum size=3.2mm,inner sep=0pt},
  endv/.style={vtx,fill=black!30},
  lab/.style={font=\scriptsize},
  rowlab/.style={font=\scriptsize,text=black!60,anchor=west},
  panellabel/.style={font=\scriptsize,align=center},
]
\draw[ghost] (0.000,0.000) -- (1.000,0.000);
\draw[ghost] (0.000,0.000) -- (0.500,0.866);
\draw[ghost] (1.000,0.000) -- (2.000,0.000);
\draw[ghost] (1.000,0.000) -- (0.500,0.866);
\draw[ghost] (1.000,0.000) -- (1.500,0.866);
\draw[ghost] (2.000,0.000) -- (1.500,0.866);
\draw[ghost] (0.500,0.866) -- (1.500,0.866);
\draw[ghost] (0.500,0.866) -- (1.000,1.732);
\draw[ghost] (1.500,0.866) -- (1.000,1.732);
\draw[pth] (1.000,1.732) -- (0.500,0.866);
\draw[pth] (2.000,0.000) -- (1.000,0.000);
\draw[hot] (1.000,1.732) -- (1.500,0.866);
\draw[hot] (2.000,0.000) -- (1.500,0.866);
\node[circle,draw=black!75,fill=black!25,inner sep=0pt,minimum size=7.4mm,font=\scriptsize] at (0.000,0.000) {002};
\node[circle,draw=black!75,fill=white,inner sep=0pt,minimum size=7.4mm,font=\scriptsize] at (1.000,0.000) {011};
\node[circle,draw=black!75,fill=white,inner sep=0pt,minimum size=7.4mm,font=\scriptsize] at (2.000,0.000) {020};
\node[circle,draw=black!75,fill=white,inner sep=0pt,minimum size=7.4mm,font=\scriptsize] at (0.500,0.866) {101};
\node[circle,draw=black!75,fill=black!25,inner sep=0pt,minimum size=7.4mm,font=\scriptsize] at (1.500,0.866) {110};
\node[circle,draw=black!75,fill=white,inner sep=0pt,minimum size=7.4mm,font=\scriptsize] at (1.000,1.732) {200};
\node[panellabel] at (1.000,-0.750) {$\mathsf{T}_2$};
\draw[ghost] (3.600,0.000) -- (4.600,0.000);
\draw[ghost] (3.600,0.000) -- (4.100,0.866);
\draw[ghost] (4.600,0.000) -- (5.600,0.000);
\draw[ghost] (4.600,0.000) -- (4.100,0.866);
\draw[ghost] (4.600,0.000) -- (5.100,0.866);
\draw[ghost] (5.600,0.000) -- (5.100,0.866);
\draw[ghost] (5.600,0.000) -- (6.100,0.866);
\draw[ghost] (4.100,0.866) -- (5.100,0.866);
\draw[ghost] (4.100,0.866) -- (4.600,1.732);
\draw[ghost] (5.100,0.866) -- (6.100,0.866);
\draw[ghost] (5.100,0.866) -- (4.600,1.732);
\draw[ghost] (5.100,0.866) -- (5.600,1.732);
\draw[ghost] (6.100,0.866) -- (5.600,1.732);
\draw[ghost] (6.100,0.866) -- (6.600,1.732);
\draw[ghost] (4.600,1.732) -- (5.600,1.732);
\draw[ghost] (5.600,1.732) -- (6.600,1.732);
\draw[pth] (3.600,0.000) -- (4.600,0.000);
\draw[pth] (3.600,0.000) -- (4.100,0.866);
\draw[pth] (6.600,1.732) -- (6.100,0.866);
\draw[pth] (6.600,1.732) -- (5.600,1.732);
\draw[hot] (5.600,0.000) -- (5.100,0.866);
\draw[red!75!black,line width=1.1pt] (5.010,-0.090) -- (5.190,0.090) (5.010,0.090) -- (5.190,-0.090);
\draw[red!75!black,line width=1.1pt] (5.760,0.343) -- (5.940,0.523) (5.760,0.523) -- (5.940,0.343);
\node[circle,draw=black!75,fill=white,inner sep=0pt,minimum size=7.4mm,font=\scriptsize] at (3.600,0.000) {004};
\node[circle,draw=black!75,fill=black!25,inner sep=0pt,minimum size=7.4mm,font=\scriptsize] at (4.600,0.000) {013};
\node[circle,draw=black!75,fill=white,inner sep=0pt,minimum size=7.4mm,font=\scriptsize] at (5.600,0.000) {022};
\node[circle,draw=black!75,fill=white,inner sep=0pt,minimum size=7.4mm,font=\scriptsize] at (4.100,0.866) {103};
\node[circle,draw=black!75,fill=white,inner sep=0pt,minimum size=7.4mm,font=\scriptsize] at (5.100,0.866) {112};
\node[circle,draw=black!75,fill=black!25,inner sep=0pt,minimum size=7.4mm,font=\scriptsize] at (6.100,0.866) {121};
\node[circle,draw=black!75,fill=white,inner sep=0pt,minimum size=7.4mm,font=\scriptsize] at (4.600,1.732) {202};
\node[circle,draw=black!75,fill=white,inner sep=0pt,minimum size=7.4mm,font=\scriptsize] at (5.600,1.732) {211};
\node[circle,draw=black!75,fill=white,inner sep=0pt,minimum size=7.4mm,font=\scriptsize] at (6.600,1.732) {220};
\node[panellabel] at (5.100,-0.750) {$\mathsf{Q}_2$};
\draw[ghost] (0.000,-4.100) -- (1.000,-4.100);
\draw[ghost] (0.000,-4.100) -- (0.500,-3.234);
\draw[ghost] (1.000,-4.100) -- (2.000,-4.100);
\draw[ghost] (1.000,-4.100) -- (0.500,-3.234);
\draw[ghost] (1.000,-4.100) -- (1.500,-3.234);
\draw[ghost] (2.000,-4.100) -- (3.000,-4.100);
\draw[ghost] (2.000,-4.100) -- (1.500,-3.234);
\draw[ghost] (2.000,-4.100) -- (2.500,-3.234);
\draw[ghost] (3.000,-4.100) -- (2.500,-3.234);
\draw[ghost] (0.500,-3.234) -- (1.500,-3.234);
\draw[ghost] (0.500,-3.234) -- (1.000,-2.368);
\draw[ghost] (1.500,-3.234) -- (2.500,-3.234);
\draw[ghost] (1.500,-3.234) -- (1.000,-2.368);
\draw[ghost] (1.500,-3.234) -- (2.000,-2.368);
\draw[ghost] (2.500,-3.234) -- (2.000,-2.368);
\draw[ghost] (1.000,-2.368) -- (2.000,-2.368);
\draw[pth] (0.000,-4.100) -- (1.000,-4.100);
\draw[pth] (0.000,-4.100) -- (0.500,-3.234);
\draw[pth] (3.000,-4.100) -- (2.000,-4.100);
\draw[pth] (3.000,-4.100) -- (2.500,-3.234);
\draw[hot] (1.000,-2.368) -- (2.000,-2.368);
\draw[hot] (1.000,-2.368) -- (1.500,-3.234);
\draw[hot] (2.000,-2.368) -- (1.500,-3.234);
\node[circle,draw=black!75,fill=white,inner sep=0pt,minimum size=7.4mm,font=\scriptsize] at (0.000,-4.100) {003};
\node[circle,draw=black!75,fill=white,inner sep=0pt,minimum size=7.4mm,font=\scriptsize] at (1.000,-4.100) {012};
\node[circle,draw=black!75,fill=white,inner sep=0pt,minimum size=7.4mm,font=\scriptsize] at (2.000,-4.100) {021};
\node[circle,draw=black!75,fill=white,inner sep=0pt,minimum size=7.4mm,font=\scriptsize] at (3.000,-4.100) {030};
\node[circle,draw=black!75,fill=black!25,inner sep=0pt,minimum size=7.4mm,font=\scriptsize] at (0.500,-3.234) {102};
\node[circle,draw=black!75,fill=white,inner sep=0pt,minimum size=7.4mm,font=\scriptsize] at (1.500,-3.234) {111};
\node[circle,draw=black!75,fill=black!25,inner sep=0pt,minimum size=7.4mm,font=\scriptsize] at (2.500,-3.234) {120};
\node[circle,draw=black!75,fill=white,inner sep=0pt,minimum size=7.4mm,font=\scriptsize] at (1.000,-2.368) {201};
\node[circle,draw=black!75,fill=white,inner sep=0pt,minimum size=7.4mm,font=\scriptsize] at (2.000,-2.368) {210};
\node[panellabel] at (1.500,-4.850) {$\mathsf{T}_3^-$};
\draw[ghost] (4.600,-4.100) -- (5.600,-4.100);
\draw[ghost] (4.600,-4.100) -- (5.100,-3.234);
\draw[ghost] (5.600,-4.100) -- (6.600,-4.100);
\draw[ghost] (5.600,-4.100) -- (5.100,-3.234);
\draw[ghost] (5.600,-4.100) -- (6.100,-3.234);
\draw[ghost] (6.600,-4.100) -- (7.600,-4.100);
\draw[ghost] (6.600,-4.100) -- (6.100,-3.234);
\draw[ghost] (6.600,-4.100) -- (7.100,-3.234);
\draw[ghost] (7.600,-4.100) -- (7.100,-3.234);
\draw[ghost] (5.100,-3.234) -- (6.100,-3.234);
\draw[ghost] (5.100,-3.234) -- (5.600,-2.368);
\draw[ghost] (6.100,-3.234) -- (7.100,-3.234);
\draw[ghost] (6.100,-3.234) -- (5.600,-2.368);
\draw[ghost] (6.100,-3.234) -- (6.600,-2.368);
\draw[ghost] (7.100,-3.234) -- (6.600,-2.368);
\draw[ghost] (5.600,-2.368) -- (6.600,-2.368);
\draw[ghost] (5.600,-2.368) -- (6.100,-1.502);
\draw[ghost] (6.600,-2.368) -- (6.100,-1.502);
\draw[pth] (4.600,-4.100) -- (5.600,-4.100);
\draw[pth] (4.600,-4.100) -- (5.100,-3.234);
\draw[pth] (6.100,-1.502) -- (5.600,-2.368);
\draw[pth] (6.100,-1.502) -- (6.600,-2.368);
\draw[pth] (7.600,-4.100) -- (6.600,-4.100);
\draw[pth] (7.600,-4.100) -- (7.100,-3.234);
\draw[hotdash] (5.100,-3.234) -- (5.600,-2.368);
\draw[hotdash] (5.100,-3.234) -- (6.100,-3.234);
\draw[hotdash] (6.100,-3.234) -- (5.600,-2.368);
\node[circle,draw=black!75,fill=white,inner sep=0pt,minimum size=7.4mm,font=\scriptsize] at (4.600,-4.100) {003};
\node[circle,draw=black!75,fill=black!25,inner sep=0pt,minimum size=7.4mm,font=\scriptsize] at (5.600,-4.100) {012};
\node[circle,draw=black!75,fill=white,inner sep=0pt,minimum size=7.4mm,font=\scriptsize] at (6.600,-4.100) {021};
\node[circle,draw=black!75,fill=white,inner sep=0pt,minimum size=7.4mm,font=\scriptsize] at (7.600,-4.100) {030};
\node[circle,draw=black!75,fill=white,inner sep=0pt,minimum size=7.4mm,font=\scriptsize] at (5.100,-3.234) {102};
\node[circle,draw=black!75,fill=white,inner sep=0pt,minimum size=7.4mm,font=\scriptsize] at (6.100,-3.234) {111};
\node[circle,draw=black!75,fill=white,inner sep=0pt,minimum size=7.4mm,font=\scriptsize] at (7.100,-3.234) {120};
\node[circle,draw=black!75,fill=white,inner sep=0pt,minimum size=7.4mm,font=\scriptsize] at (5.600,-2.368) {201};
\node[circle,draw=black!75,fill=black!25,inner sep=0pt,minimum size=7.4mm,font=\scriptsize] at (6.600,-2.368) {210};
\node[circle,draw=black!75,fill=white,inner sep=0pt,minimum size=7.4mm,font=\scriptsize] at (6.100,-1.502) {300};
\node[panellabel] at (6.100,-4.850) {$\mathsf{T}_3$};
\end{tikzpicture}
\caption{The forced edges in the proof of Proposition 5.2, for the four pairs of Figure \ref{fig:exceptional-graphs}; the two ends are shaded. Forced edges are thick, and the red edges, drawn on a pale band, mark where each case fails. In $\mathsf{T}_2$ both red edges are forced, so the end $110$ lies on two forced edges. In $\mathsf{Q}_2$ both ends lie on forced edges, so the edges from $022$ to the ends are excluded (crossed) and $022$ keeps only its edge to $112$ (red). In $\mathsf{T}_3^-$ the vertices $201$ and $210$ together force the triangle on $201$, $210$ and $111$ (red). In $\mathsf{T}_3$ the dashed edges are the alternatives for the second edges at $102$ and $201$; either choice joins the two ends through six or seven of the ten vertices.}
\label{fig:forced}
\end{figure}
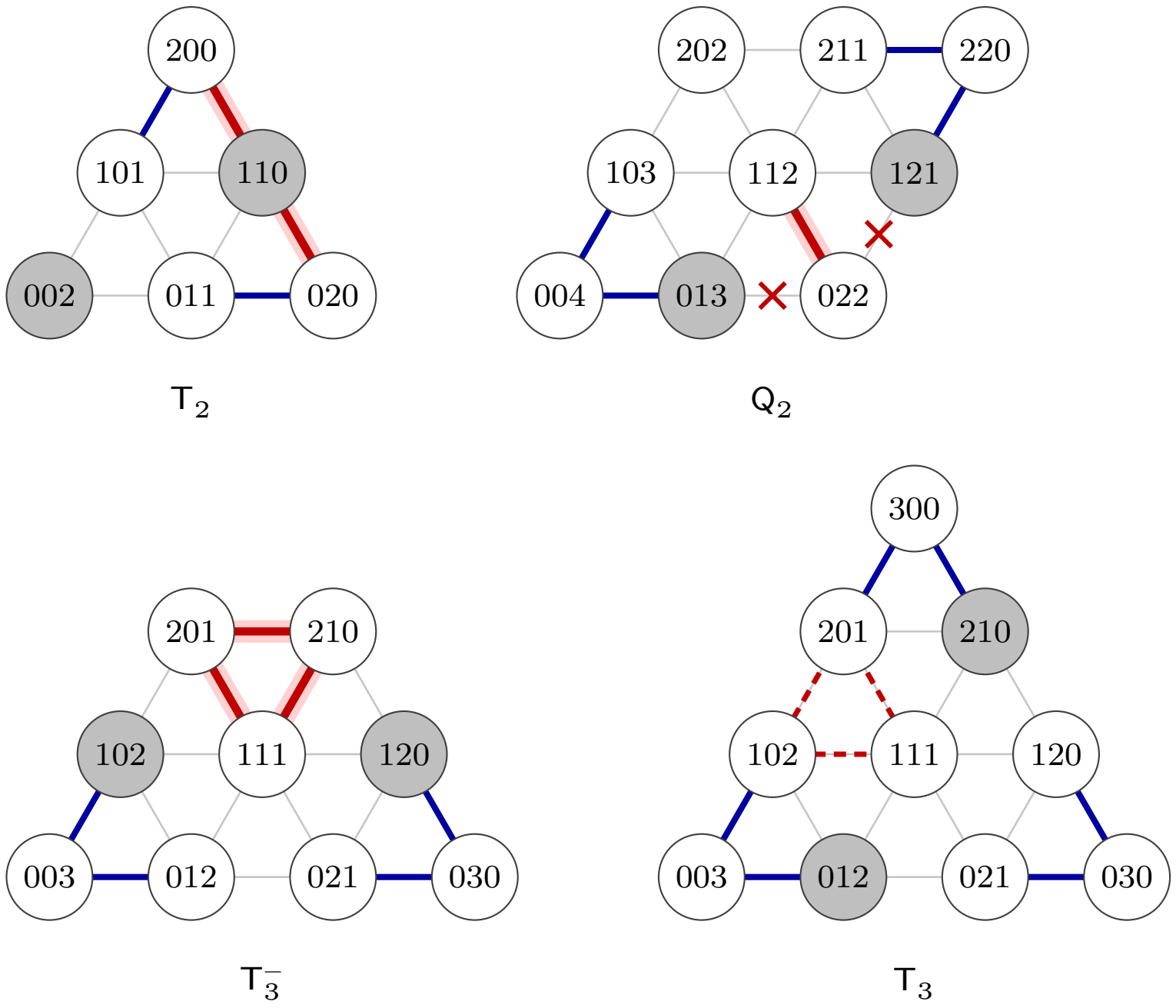

\textbf{Proposition 5.2 (exceptional pairs).} \emph{No exceptional pair
is the pair of ends of a Hamilton path.}

\emph{Proof.} The maps of Definition 2.5 are graph isomorphisms, which
carry Hamilton paths to Hamilton paths, so it suffices to treat the nine
pairs of Table 1. The pairs listed for each exceptional graph form one
orbit under the permutations of bins of equal capacity, as Table 1
shows, and these permutations carry the graph onto itself, so it
suffices to treat one pair on each graph. We take the four drawn in
Figure \ref{fig:exceptional-graphs}. Suppose a Hamilton path \(P\) joins
the prescribed ends. All four cases use one fact: \emph{in a Hamilton
path, a vertex of degree two that is not an end has both of its edges on
the path.} We call such edges \emph{forced}. An end lies on only one
edge of \(P\), so once an end lies on a forced edge, no other edge at
that end belongs to \(P\). Figure \ref{fig:forced} shows the forced
edges of the four cases and where each case fails.

\emph{The graph \(\mathsf{T}_2\), ends \(002\) and \(110\).} The
vertices \(200\) and \(020\) have degree two, with neighbors
\(\{110,101\}\) and \(\{110,011\}\). Each forces an edge at the end
\(110\), which lies on only one edge of \(P\).

\emph{The graph \(\mathsf{Q}_2\), ends \(013\) and \(121\).} The
vertices \(004\) and \(220\) have degree two and force
\(013\)--\(004\)--\(103\) and \(121\)--\(220\)--\(211\), so both ends
lie on a forced edge. The vertex \(022\) is not an end, and its
neighbors are \(013\), \(112\) and \(121\). Two of them are the ends, so
only the edge to \(112\) is available to it, and it needs two.

\emph{The graph \(\mathsf{T}_3^-\), ends \(102\) and \(120\).} The
vertices \(003\) and \(030\) have degree two and force
\(102\)--\(003\)--\(012\) and \(120\)--\(030\)--\(021\), so both ends
lie on a forced edge. The neighbors of \(201\) are \(102\), \(111\) and
\(210\), and those of \(210\) are \(120\), \(111\) and \(201\). With the
ends unavailable, each of \(201\) and \(210\) must use both of its
remaining edges, and \(P\) then contains the triangle on \(201\),
\(210\) and \(111\).

\emph{The graph \(\mathsf{T}_3\), ends \(012\) and \(210\).} The three
vertices of degree two force \(012\)--\(003\)--\(102\),
\(210\)--\(300\)--\(201\) and \(021\)--\(030\)--\(120\), so both ends
lie on a forced edge. The vertex \(102\) is not an end, so it needs a
second edge. Its neighbors are \(003\), \(012\), \(111\) and \(201\),
and the end \(012\) is unavailable, so the second edge at \(102\) goes
to \(201\) or to \(111\). Likewise the second edge at \(201\) goes to
\(102\) or to \(111\). If \(P\) contains the edge between \(102\) and
\(201\), it contains the path
\(012\)--\(003\)--\(102\)--\(201\)--\(300\)--\(210\), which joins the
two ends through six of the ten vertices. Otherwise both go to \(111\),
and \(P\) contains
\(012\)--\(003\)--\(102\)--\(111\)--\(201\)--\(300\)--\(210\), which
joins them through seven. In either case \(P\) is not a Hamilton path.
\(\blacksquare\)

The next proposition identifies the corridor pairs without coordinates.

\textbf{Proposition 5.3 (pairs that disconnect the graph).} \emph{Let
\(\Gamma(a,s)\) be a proper three-bin graph, and let \(u\) and \(v\) be
distinct vertices. Then \(\{u,v\}\) is a corridor pair if and only if
deleting \(u\) and \(v\) disconnects \(\Gamma(a,s)\).}

\emph{Proof.} If \(\{u,v\}\) is a corridor pair, the proof of
Proposition 5.1 shows that deleting it separates the rows below it from
the rows above it.

For the converse we use the rows of a view and the facts (R1)--(R3) of
Lemma 2.2. Each row is a path, so by (R2) any run of consecutive rows
that contains neither \(u\) nor \(v\) induces a connected subgraph.

Suppose deleting \(u\) and \(v\) disconnects the graph. Suppose first
that \(u\) and \(v\) differ in all three coordinates. The three
differences \(v_i-u_i\) are nonzero integers with sum zero. If each were
\(\pm1\) their sum would be odd, so some coordinate \(i\) has
\(|v_i-u_i|\ge2\); exchange \(u\) and \(v\) if necessary so that
\(v_i\ge u_i+2\). In the view with row coordinate \(i\), say
\(u\in R_t\) and \(v\in R_{t'}\), where \(t'\ge t+2\). The rows strictly
between them form a connected run, and by (R2) every remaining vertex of
\(R_t\) and of \(R_{t'}\) has a neighbor in it. If \(t>t_0\), then
\(R_t\) is internal, so by (R3) it has a vertex other than \(u\). By
(R2) that vertex also has a neighbor in the row below, and it joins the
rows below \(t\) to the run. The rows above \(t'\) are joined to the run
in the same way, so the graph stays connected, a contradiction.

So \(u\) and \(v\) agree in some coordinate \(i\), and they lie in one
row \(R_t\) of the view with row coordinate \(i\). If \(R_t\) had a
third vertex, then by (R2) every remaining vertex of \(R_t\) would have
a neighbor in each adjacent row, and the runs of rows below and above
\(t\) would be connected through them. So \(R_t=\{u,v\}\). If \(t=t_0\),
what remains is the run of rows \(t_0+1,\ldots,t_1\), which is
connected, and the case \(t=t_1\) is the same. Hence \(R_t\) is an
internal row, and \(\{u,v\}\) is a corridor pair. \(\blacksquare\)

\hypertarget{sufficiency-with-three-bins}{%
\section{6. Sufficiency with three
bins}\label{sufficiency-with-three-bins}}

\emph{This section proves that two distinct vertices that do not form a
blocked pair are the ends of a Hamilton path. With Section 5 this proves
Theorem 1.3.}

\begin{figure}[htbp]
\centering
% GENERATED by make_figs_visual.py from make_fig_walk.py. Arrowed copy for paper/v7 (Lemma 6.2). Do not hand-edit.
% The path is built as in Lemma 6.2 and verified to be a Hamilton path from u to v.
\begin{tikzpicture}[x=0.95cm,y=0.95cm,
  ghost/.style={black!22,line width=0.5pt},
  pth/.style={blue!62!black,line width=1.5pt},
  brk/.style={orange!85!black,line width=1.5pt},
  hot/.style={red!75!black,line width=2.0pt},
  hotdash/.style={red!75!black,line width=1.3pt,densely dashed},
  region/.style={fill=black!8,draw=black!8,line width=6mm,line join=round,line cap=round},
  vtx/.style={circle,draw=black!75,fill=white,minimum size=3.2mm,inner sep=0pt},
  endv/.style={vtx,fill=black!30},
  lab/.style={font=\scriptsize},
  rowlab/.style={font=\scriptsize,text=black!60,anchor=west},
  panellabel/.style={font=\scriptsize,align=center},
]
\filldraw[region] (0.500,0.866) -- (1.000,0.000) -- (2.000,0.000) -- (2.500,0.866) -- cycle;
\filldraw[region] (1.000,3.464) -- (2.000,3.464) -- (1.500,4.330) -- cycle;
\draw[ghost] (1.000,0.000) -- (2.000,0.000);
\draw[ghost] (1.000,0.000) -- (0.500,0.866);
\draw[ghost] (1.000,0.000) -- (1.500,0.866);
\draw[ghost] (2.000,0.000) -- (1.500,0.866);
\draw[ghost] (2.000,0.000) -- (2.500,0.866);
\draw[ghost] (0.500,0.866) -- (1.500,0.866);
\draw[ghost] (0.500,0.866) -- (0.000,1.732);
\draw[ghost] (0.500,0.866) -- (1.000,1.732);
\draw[ghost] (1.500,0.866) -- (2.500,0.866);
\draw[ghost] (1.500,0.866) -- (1.000,1.732);
\draw[ghost] (1.500,0.866) -- (2.000,1.732);
\draw[ghost] (2.500,0.866) -- (2.000,1.732);
\draw[ghost] (2.500,0.866) -- (3.000,1.732);
\draw[ghost] (0.000,1.732) -- (1.000,1.732);
\draw[ghost] (0.000,1.732) -- (0.500,2.598);
\draw[ghost] (1.000,1.732) -- (2.000,1.732);
\draw[ghost] (1.000,1.732) -- (0.500,2.598);
\draw[ghost] (1.000,1.732) -- (1.500,2.598);
\draw[ghost] (2.000,1.732) -- (3.000,1.732);
\draw[ghost] (2.000,1.732) -- (1.500,2.598);
\draw[ghost] (2.000,1.732) -- (2.500,2.598);
\draw[ghost] (3.000,1.732) -- (2.500,2.598);
\draw[ghost] (0.500,2.598) -- (1.500,2.598);
\draw[ghost] (0.500,2.598) -- (1.000,3.464);
\draw[ghost] (1.500,2.598) -- (2.500,2.598);
\draw[ghost] (1.500,2.598) -- (1.000,3.464);
\draw[ghost] (1.500,2.598) -- (2.000,3.464);
\draw[ghost] (2.500,2.598) -- (2.000,3.464);
\draw[ghost] (1.000,3.464) -- (2.000,3.464);
\draw[ghost] (1.000,3.464) -- (1.500,4.330);
\draw[ghost] (2.000,3.464) -- (1.500,4.330);
\draw[brk] (1.500,0.866) -- (2.500,0.866);
\draw[brk] (2.500,0.866) -- (2.000,0.000);
\draw[brk] (2.000,0.000) -- (1.000,0.000);
\draw[brk] (1.000,0.000) -- (0.500,0.866);
\draw[pth] (0.500,0.866) -- (0.000,1.732);
\draw[pth,-{Stealth[length=2.1mm,width=1.9mm]}] (0.500,0.866) -- (0.250,1.299);
\draw[pth] (0.000,1.732) -- (1.000,1.732);
\draw[pth,-{Stealth[length=2.1mm,width=1.9mm]}] (0.000,1.732) -- (0.500,1.732);
\draw[pth] (1.000,1.732) -- (2.000,1.732);
\draw[pth,-{Stealth[length=2.1mm,width=1.9mm]}] (1.000,1.732) -- (1.500,1.732);
\draw[pth] (2.000,1.732) -- (3.000,1.732);
\draw[pth,-{Stealth[length=2.1mm,width=1.9mm]}] (2.000,1.732) -- (2.500,1.732);
\draw[pth] (3.000,1.732) -- (2.500,2.598);
\draw[pth,-{Stealth[length=2.1mm,width=1.9mm]}] (3.000,1.732) -- (2.750,2.165);
\draw[pth] (2.500,2.598) -- (1.500,2.598);
\draw[pth,-{Stealth[length=2.1mm,width=1.9mm]}] (2.500,2.598) -- (2.000,2.598);
\draw[pth] (1.500,2.598) -- (0.500,2.598);
\draw[pth,-{Stealth[length=2.1mm,width=1.9mm]}] (1.500,2.598) -- (1.000,2.598);
\draw[pth] (0.500,2.598) -- (1.000,3.464);
\draw[pth,-{Stealth[length=2.1mm,width=1.9mm]}] (0.500,2.598) -- (0.750,3.031);
\draw[brk] (1.000,3.464) -- (1.500,4.330);
\draw[brk] (1.500,4.330) -- (2.000,3.464);
\node[vtx] at (1.000,0.000) {};
\node[vtx] at (2.000,0.000) {};
\node[vtx] at (0.500,0.866) {};
\node[endv] at (1.500,0.866) {};
\node[vtx] at (2.500,0.866) {};
\node[vtx] at (0.000,1.732) {};
\node[vtx] at (1.000,1.732) {};
\node[vtx] at (2.000,1.732) {};
\node[vtx] at (3.000,1.732) {};
\node[vtx] at (0.500,2.598) {};
\node[vtx] at (1.500,2.598) {};
\node[vtx] at (2.500,2.598) {};
\node[vtx] at (1.000,3.464) {};
\node[endv] at (2.000,3.464) {};
\node[vtx] at (1.500,4.330) {};
\node[lab,below right=1.1mm] at (1.500,0.866) {$u$};
\node[lab,above right=1.1mm] at (2.000,3.464) {$v$};
\node[lab,left=1.1mm] at (0.500,0.866) {$p$};
\node[lab,left=1.1mm] at (1.000,3.464) {$q$};
\node[rowlab] at (3.550,0.000) {$R_0$};
\node[rowlab] at (3.550,0.866) {$R_1$};
\node[rowlab] at (3.550,1.732) {$R_2$};
\node[rowlab] at (3.550,2.598) {$R_3$};
\node[rowlab] at (3.550,3.464) {$R_4$};
\node[rowlab] at (3.550,4.330) {$R_5$};
\end{tikzpicture}
\caption{The walk of Lemma 6.2 in $\Gamma((5,3,3),5)$, drawn with $x_1$ as the row coordinate,
from $u$ in $R_1$ to $v$ in $R_4$. A Hamilton path of the bottom two rows from $u$ ends at the
first vertex $p$ of $R_1$. The walk traverses $R_2$ and $R_3$ from end to end and enters $R_4$ at
$q$, and a Hamilton path of the top two rows from $q$ ends at $v$. The paths in the shaded regions
are orange, the rest of the path is blue, and the arrows follow the path.}
\label{fig:walk}
\end{figure}
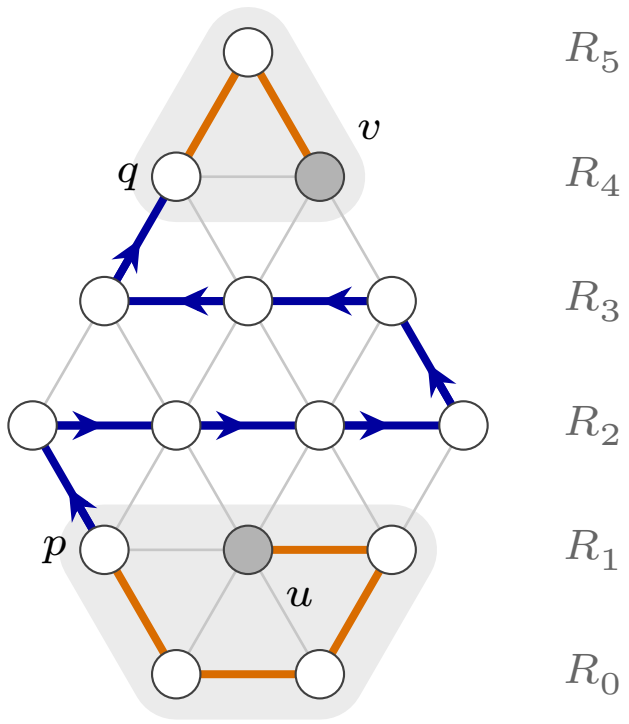

The idea is simple. Choose a coordinate in which \(u\) and \(v\) differ,
and look at its rows, with \(u\) in the lower row \(R_t\) and \(v\) in
the higher row \(R_{t'}\). A Hamilton path can start at \(u\), cover all
the rows up to \(R_t\) and stop at an end of \(R_t\), then traverse each
row strictly between \(R_t\) and \(R_{t'}\) from one end to the other,
and finally cover all the rows from \(R_{t'}\) on, ending at \(v\)
(Figure \ref{fig:walk}). Lemma 6.1, which rests on Lemma 3.2, provides
the first and the last piece. Lemma 6.2 shows that this works, when
neither vertex is an inner vertex of an extreme row, except in two
configurations, (W1) and (W2). Section 6.3 treats (W1), and also the
case of two ends of one row; Section 6.4 avoids (W2) by changing the
view. The proof does not use the list of exceptional pairs: it finds
them.

Throughout this section \(G=\Gamma(a,s)\) is a proper three-bin graph
given by an actively normalized presentation. So every coordinate takes
every value from \(0\) to its capacity (Section 2): in the view
\((i,j,k)\) the rows run from \(t_0=0\), where bin \(i\) is empty, to
\(t_1=a_i\), where it is full. Hence \(a_i\le s\le a_j+a_k\). We use two
symmetries. The complement map (2.3) carries \(G\) onto
\(\Gamma(a,A-s)\), which is again actively normalized; it reverses the
order of the rows of every view and, within each row, exchanges the
first and the last vertex. Exchanging the coordinates \(j\) and \(k\)
keeps the rows and exchanges the first and the last vertex of each. Both
preserve blocked pairs (Lemma 2.7) and Hamilton paths, and we call them
the \emph{symmetries} of the view.

\hypertarget{the-rows-on-one-side}{%
\subsection{6.1. The rows on one side}\label{the-rows-on-one-side}}

For \(0\le t\le a_i\) we write \(G_{\le t}\) for the subgraph induced by
the rows \(R_0,\ldots,R_t\), and \(G_{\ge t}\) for the one induced by
\(R_t,\ldots,R_{a_i}\). For \(t<a_i\), the subgraphs \(G_{\le t}\) and
\(G_{\ge t+1}\) are the halves \(H^-\) and \(H^+\) of a cut (Section
2.3). Here we keep \(t\) in the notation, because the proof of Lemma 6.2
uses \(G_{\le t}\) and \(G_{\ge t'}\) with \(t<t'\), often with other
rows between them.

\textbf{Lemma 6.1 (the rows on one side).} \emph{Let \(u\) and \(p\) be
vertices of the row \(R_t\). If \(t>0\) and \(p\ne u\), then
\(G_{\le t}\) has a Hamilton path from \(u\) to \(p\). If \(t=0\), it
has one when \(u\) and \(p\) are the two ends of \(R_0\), or when
\(R_0=\{u\}\) and \(p=u\). The same holds for \(G_{\ge t}\), with
\(t<a_i\) and \(t=a_i\) in place of \(t>0\) and \(t=0\).}

\emph{Proof.} Let \(t>0\). On \(G_{\le t}\) the coordinate \(x_i\) takes
the values \(0\) and \(t\), and \(x_j\) and \(x_k\) each take two values
on \(R_t\), which contains \(u\ne p\). By Lemma 3.1, \(G_{\le t}\) is a
proper three-bin graph whose last row is \(R_t\), and Lemma 3.2 gives
the path. If \(t=0\), then \(G_{\le0}\) is the row \(R_0\), a path from
its first vertex to its last. The complement map carries \(G_{\ge t}\)
onto \(G_{\le a_i-t}\) of \(\Gamma(a,A-s)\), which gives the last
sentence. \(\blacksquare\)

\hypertarget{walks}{%
\subsection{6.2. Walks}\label{walks}}

When every capacity is at least two,

\[
 \hbox{no two consecutive rows of a view both have length two.}
 \tag{6.1}
\]

Indeed, since \(a_j\) and \(a_k\) are at least two, (2.6) shows that a
row has length two only when bins \(j\) and \(k\) hold one ball between
them or have one empty place between them, that is, when they hold \(1\)
or \(a_j+a_k-1\) balls. These numbers differ by \(a_j+a_k-2\ge2\), and
the number of balls in bins \(j\) and \(k\) changes by one from one row
to the next, so no two consecutive rows both have length two.

\textbf{Lemma 6.2 (walks).} \emph{Suppose that every capacity is at
least two. Fix a view, and let \(u\in R_t\) and \(v\in R_{t'}\) with
\(t<t'\), neither of them an inner vertex of an extreme row. Then \(u\)
and \(v\) are the ends of a Hamilton path, except possibly in the
following two cases.}

\begin{itemize}
\tightlist
\item
  \emph{(W1) \(t'=t+2\), the rows \(R_t\) and \(R_{t'}\) have at least
  two vertices each, and \(u\) and \(v\) are both first vertices or both
  last vertices of their rows.}
\item
  \emph{(W2) \(t'=t+1\), and after symmetries of the view, and possibly
  exchanging the names \(u\) and \(v\), we have \(a_j=s\), bin \(i\) of
  \(u\) is empty and its bin \(k\) is full, and bin \(i\) of \(v\) holds
  one ball and its bin \(k\) is empty. In view order,
  \(u=(0,s-a_k,a_k)\) and \(v=(1,s-1,0)\).}
\end{itemize}

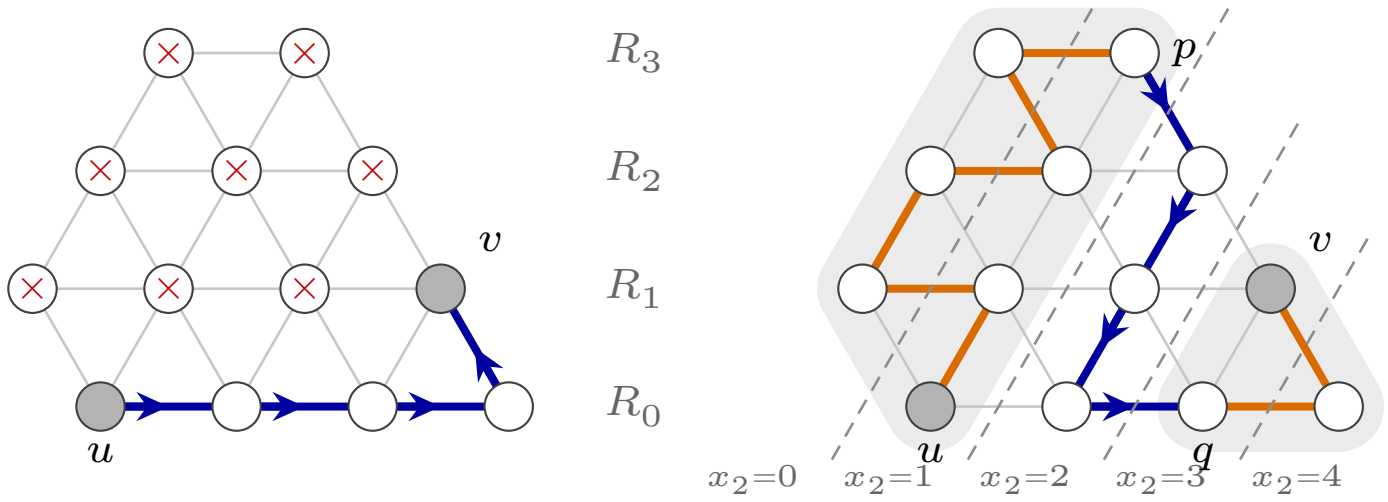
\begin{figure}[htbp]
\centering
% GENERATED by make_figs_visual.py from make_fig_w2.py. Arrowed copy for paper/v7 (Theorem 1.3). Do not hand-edit.
% (W2) and the change of view; the walk of (b) is verified.
\begin{tikzpicture}[x=0.9cm,y=0.9cm,
  ghost/.style={black!22,line width=0.5pt},
  pth/.style={blue!62!black,line width=1.5pt},
  brk/.style={orange!85!black,line width=1.5pt},
  hot/.style={red!75!black,line width=2.0pt},
  hotdash/.style={red!75!black,line width=1.3pt,densely dashed},
  region/.style={fill=black!8,draw=black!8,line width=6mm,line join=round,line cap=round},
  vtx/.style={circle,draw=black!75,fill=white,minimum size=3.2mm,inner sep=0pt},
  endv/.style={vtx,fill=black!30},
  lab/.style={font=\scriptsize},
  rowlab/.style={font=\scriptsize,text=black!60,anchor=west},
  panellabel/.style={font=\scriptsize,align=center},
]
\draw[ghost] (0.500,0.000) -- (1.500,0.000);
\draw[ghost] (0.500,0.000) -- (0.000,0.866);
\draw[ghost] (0.500,0.000) -- (1.000,0.866);
\draw[ghost] (1.500,0.000) -- (2.500,0.000);
\draw[ghost] (1.500,0.000) -- (1.000,0.866);
\draw[ghost] (1.500,0.000) -- (2.000,0.866);
\draw[ghost] (2.500,0.000) -- (3.500,0.000);
\draw[ghost] (2.500,0.000) -- (2.000,0.866);
\draw[ghost] (2.500,0.000) -- (3.000,0.866);
\draw[ghost] (3.500,0.000) -- (3.000,0.866);
\draw[ghost] (0.000,0.866) -- (1.000,0.866);
\draw[ghost] (0.000,0.866) -- (0.500,1.732);
\draw[ghost] (1.000,0.866) -- (2.000,0.866);
\draw[ghost] (1.000,0.866) -- (0.500,1.732);
\draw[ghost] (1.000,0.866) -- (1.500,1.732);
\draw[ghost] (2.000,0.866) -- (3.000,0.866);
\draw[ghost] (2.000,0.866) -- (1.500,1.732);
\draw[ghost] (2.000,0.866) -- (2.500,1.732);
\draw[ghost] (3.000,0.866) -- (2.500,1.732);
\draw[ghost] (0.500,1.732) -- (1.500,1.732);
\draw[ghost] (0.500,1.732) -- (1.000,2.598);
\draw[ghost] (1.500,1.732) -- (2.500,1.732);
\draw[ghost] (1.500,1.732) -- (1.000,2.598);
\draw[ghost] (1.500,1.732) -- (2.000,2.598);
\draw[ghost] (2.500,1.732) -- (2.000,2.598);
\draw[ghost] (1.000,2.598) -- (2.000,2.598);
\draw[pth] (0.500,0.000) -- (1.500,0.000);
\draw[pth,-{Stealth[length=2.1mm,width=1.9mm]}] (0.500,0.000) -- (1.000,0.000);
\draw[pth] (1.500,0.000) -- (2.500,0.000);
\draw[pth,-{Stealth[length=2.1mm,width=1.9mm]}] (1.500,0.000) -- (2.000,0.000);
\draw[pth] (2.500,0.000) -- (3.500,0.000);
\draw[pth,-{Stealth[length=2.1mm,width=1.9mm]}] (2.500,0.000) -- (3.000,0.000);
\draw[pth] (3.500,0.000) -- (3.000,0.866);
\draw[pth,-{Stealth[length=2.1mm,width=1.9mm]}] (3.500,0.000) -- (3.250,0.433);
\node[endv] at (0.500,0.000) {};
\node[vtx] at (1.500,0.000) {};
\node[vtx] at (2.500,0.000) {};
\node[vtx] at (3.500,0.000) {};
\node[vtx] at (0.000,0.866) {};
\node[vtx] at (1.000,0.866) {};
\node[vtx] at (2.000,0.866) {};
\node[endv] at (3.000,0.866) {};
\node[vtx] at (0.500,1.732) {};
\node[vtx] at (1.500,1.732) {};
\node[vtx] at (2.500,1.732) {};
\node[vtx] at (1.000,2.598) {};
\node[vtx] at (2.000,2.598) {};
\node[lab,below=1.1mm] at (0.500,0.000) {$u$};
\node[lab,above right=1.1mm] at (3.000,0.866) {$v$};
\node[font=\scriptsize,text=red!75!black] at (0.000,0.866) {$\times$};
\node[font=\scriptsize,text=red!75!black] at (1.000,0.866) {$\times$};
\node[font=\scriptsize,text=red!75!black] at (2.000,0.866) {$\times$};
\node[font=\scriptsize,text=red!75!black] at (0.500,1.732) {$\times$};
\node[font=\scriptsize,text=red!75!black] at (1.500,1.732) {$\times$};
\node[font=\scriptsize,text=red!75!black] at (2.500,1.732) {$\times$};
\node[font=\scriptsize,text=red!75!black] at (1.000,2.598) {$\times$};
\node[font=\scriptsize,text=red!75!black] at (2.000,2.598) {$\times$};
\node[rowlab] at (4.050,0.000) {$R_0$};
\node[rowlab] at (4.050,0.866) {$R_1$};
\node[rowlab] at (4.050,1.732) {$R_2$};
\node[rowlab] at (4.050,2.598) {$R_3$};
\node[panellabel] at (1.750,-1.350) {(a) rows of $x_1$: the walk\\reaches $v$ at once};
\filldraw[region] (6.100,0.866) -- (6.600,0.000) -- (8.100,2.598) -- (7.100,2.598) -- cycle;
\filldraw[region] (8.600,0.000) -- (9.600,0.000) -- (9.100,0.866) -- cycle;
\draw[ghost] (6.600,0.000) -- (7.600,0.000);
\draw[ghost] (6.600,0.000) -- (6.100,0.866);
\draw[ghost] (6.600,0.000) -- (7.100,0.866);
\draw[ghost] (7.600,0.000) -- (8.600,0.000);
\draw[ghost] (7.600,0.000) -- (7.100,0.866);
\draw[ghost] (7.600,0.000) -- (8.100,0.866);
\draw[ghost] (8.600,0.000) -- (9.600,0.000);
\draw[ghost] (8.600,0.000) -- (8.100,0.866);
\draw[ghost] (8.600,0.000) -- (9.100,0.866);
\draw[ghost] (9.600,0.000) -- (9.100,0.866);
\draw[ghost] (6.100,0.866) -- (7.100,0.866);
\draw[ghost] (6.100,0.866) -- (6.600,1.732);
\draw[ghost] (7.100,0.866) -- (8.100,0.866);
\draw[ghost] (7.100,0.866) -- (6.600,1.732);
\draw[ghost] (7.100,0.866) -- (7.600,1.732);
\draw[ghost] (8.100,0.866) -- (9.100,0.866);
\draw[ghost] (8.100,0.866) -- (7.600,1.732);
\draw[ghost] (8.100,0.866) -- (8.600,1.732);
\draw[ghost] (9.100,0.866) -- (8.600,1.732);
\draw[ghost] (6.600,1.732) -- (7.600,1.732);
\draw[ghost] (6.600,1.732) -- (7.100,2.598);
\draw[ghost] (7.600,1.732) -- (8.600,1.732);
\draw[ghost] (7.600,1.732) -- (7.100,2.598);
\draw[ghost] (7.600,1.732) -- (8.100,2.598);
\draw[ghost] (8.600,1.732) -- (8.100,2.598);
\draw[ghost] (7.100,2.598) -- (8.100,2.598);
\draw[brk] (6.600,0.000) -- (7.100,0.866);
\draw[brk] (7.100,0.866) -- (6.100,0.866);
\draw[brk] (6.100,0.866) -- (6.600,1.732);
\draw[brk] (6.600,1.732) -- (7.600,1.732);
\draw[brk] (7.600,1.732) -- (7.100,2.598);
\draw[brk] (7.100,2.598) -- (8.100,2.598);
\draw[pth] (8.100,2.598) -- (8.600,1.732);
\draw[pth,-{Stealth[length=2.1mm,width=1.9mm]}] (8.100,2.598) -- (8.350,2.165);
\draw[pth] (8.600,1.732) -- (8.100,0.866);
\draw[pth,-{Stealth[length=2.1mm,width=1.9mm]}] (8.600,1.732) -- (8.350,1.299);
\draw[pth] (8.100,0.866) -- (7.600,0.000);
\draw[pth,-{Stealth[length=2.1mm,width=1.9mm]}] (8.100,0.866) -- (7.850,0.433);
\draw[pth] (7.600,0.000) -- (8.600,0.000);
\draw[pth,-{Stealth[length=2.1mm,width=1.9mm]}] (7.600,0.000) -- (8.100,0.000);
\draw[brk] (8.600,0.000) -- (9.600,0.000);
\draw[brk] (9.600,0.000) -- (9.100,0.866);
\draw[black!45,densely dashed,line width=0.5pt] (5.875,-0.390) -- (7.825,2.988);
\draw[black!45,densely dashed,line width=0.5pt] (6.875,-0.390) -- (8.825,2.988);
\draw[black!45,densely dashed,line width=0.5pt] (7.875,-0.390) -- (9.325,2.122);
\draw[black!45,densely dashed,line width=0.5pt] (8.875,-0.390) -- (9.825,1.256);
\node[font=\tiny,text=black!60] at (5.290,-0.537) {$x_2{=}0$};
\node[font=\tiny,text=black!60] at (6.290,-0.537) {$x_2{=}1$};
\node[font=\tiny,text=black!60] at (7.290,-0.537) {$x_2{=}2$};
\node[font=\tiny,text=black!60] at (8.290,-0.537) {$x_2{=}3$};
\node[font=\tiny,text=black!60] at (9.290,-0.537) {$x_2{=}4$};
\node[endv] at (6.600,0.000) {};
\node[vtx] at (7.600,0.000) {};
\node[vtx] at (8.600,0.000) {};
\node[vtx] at (9.600,0.000) {};
\node[vtx] at (6.100,0.866) {};
\node[vtx] at (7.100,0.866) {};
\node[vtx] at (8.100,0.866) {};
\node[endv] at (9.100,0.866) {};
\node[vtx] at (6.600,1.732) {};
\node[vtx] at (7.600,1.732) {};
\node[vtx] at (8.600,1.732) {};
\node[vtx] at (7.100,2.598) {};
\node[vtx] at (8.100,2.598) {};
\node[lab,below=1.1mm] at (6.600,0.000) {$u$};
\node[lab,above right=1.1mm] at (9.100,0.866) {$v$};
\node[lab,right=1.1mm] at (8.100,2.598) {$p$};
\node[lab,below=1.1mm] at (8.600,0.000) {$q$};
\node[panellabel] at (7.850,-1.350) {(b) rows of $x_2$: the walk\\of Lemma 6.2 succeeds};
\end{tikzpicture}
\caption{The configuration (W2) and the change of view in the proof of Theorem 1.3, in $\Gamma((3,4,3),4)$ with $u=(0,1,3)$ and $v=(1,3,0)$, so that $a_2=s=4$. (a) With $x_1$ as the row coordinate, $u$ is the first vertex of $R_0$ and $v$ the last vertex of $R_1$. The walk from the last vertex of $R_0$ reaches $v$ while the crossed vertices remain, and the walk from the other side fails at once. (b) With $x_2$ as the row coordinate and $x_1$ as the column coordinate, the rows are the slanted lines, and the dashed lines separate them. Now $u$ is the first vertex of the row $x_2=1$ and $v$ the last vertex of the row $x_2=3$, and the walk of Lemma 6.2 joins them: a path of $x_2\le1$ from $u$ to $p$, the row $x_2=2$ from end to end, and a path of $x_2\ge3$ from $q$ to $v$; the two paths are orange, in the shaded regions.}
\label{fig:w2}
\end{figure}

In both (W1) and (W2), the walk described at the start of this section
fails on both sides: on one side it fails at the start, and on the other
it arrives at \(v\) before all the vertices have been visited. In (W1),
\(u\) and \(v\) are on the same side of the drawing with one row between
them. A walk that leaves \(R_t\) on the other side crosses \(R_{t+1}\)
and so arrives at \(v\). In (W2), all \(s\) balls fit in bin \(j\), and
the last vertex of \(R_0\) is \(o=(0,s,0)\), which has only two
neighbors, the vertex before it in \(R_0\) and \(v\). So a path that
starts at \(u\) and runs along \(R_0\) can go on from \(o\) only to
\(v\); Figure \ref{fig:w2}(a) shows an example. The proof of Theorem 1.3
deals with both cases: (W1) with a path constructed in Section 6.3, and
(W2) by changing the view (Section 6.4).

\emph{Proof.} The idea is to control the side on which the path arrives
in \(R_{t'}\). By Lemma 6.1 the rows up to \(R_t\) can be covered by a
path from \(u\) to any other vertex of \(R_t\), unless \(R_t\) is
extreme, and similarly for \(v\) and the rows from \(R_{t'}\) on. We
first cross the rows strictly between one at a time, each from one end
to the other. Then the side on which the path leaves \(R_t\) determines
the side on which it arrives in \(R_{t'}\), so there are two walks to
try. Both fail only when \(u\) and \(v\) are ends of their rows and the
walk that leaves \(R_t\) at the end other than \(u\) arrives at \(v\).
Then the path has to arrive on the other side. If there are at least two
rows between \(R_t\) and \(R_{t'}\), we cover two of them together, by a
path through their strip that leaves them on the other side. If there is
only one, a path of this kind can only cross it from end to end, and we
have (W1). If there is none, we cross from \(R_t\) to \(R_{t'}\) by a
rung that is not an end rung, which is possible except in (W2).

Choose a side, first or last, and let \(p\) be the end of \(R_t\) on
that side. Start with a Hamilton path of \(G_{\le t}\) from \(u\) to
\(p\). Go to the end of \(R_{t+1}\) on the same side by an end rung,
traverse \(R_{t+1}\), take the end rung at its other end up to
\(R_{t+2}\), and so on: this \emph{walk} traverses each of the rows
\(R_{t+1},\ldots,R_{t'-1}\) from one end to the other, and then enters
\(R_{t'}\) at an end \(q\). Finish with a Hamilton path of
\(G_{\ge t'}\) from \(q\) to \(v\). Since \(u\) and \(v\) are not inner
vertices of extreme rows, Lemma 6.1 provides the first piece if
\(p\ne u\) or \(R_t=\{u\}\), and the last piece if \(q\ne v\) or
\(R_{t'}=\{v\}\). A row with one vertex is extreme by (R3), so
\(R_t=\{u\}\) happens only when \(t=0\), and \(R_{t'}=\{v\}\) only when
\(t'=a_i\). The pieces partition the vertices, so the walk fails only in
two ways: \(p=u\) although \(R_t\) has other vertices, or \(q=v\)
although \(R_{t'}\) has other vertices.

\begin{figure}[tbp]
\centering
\input{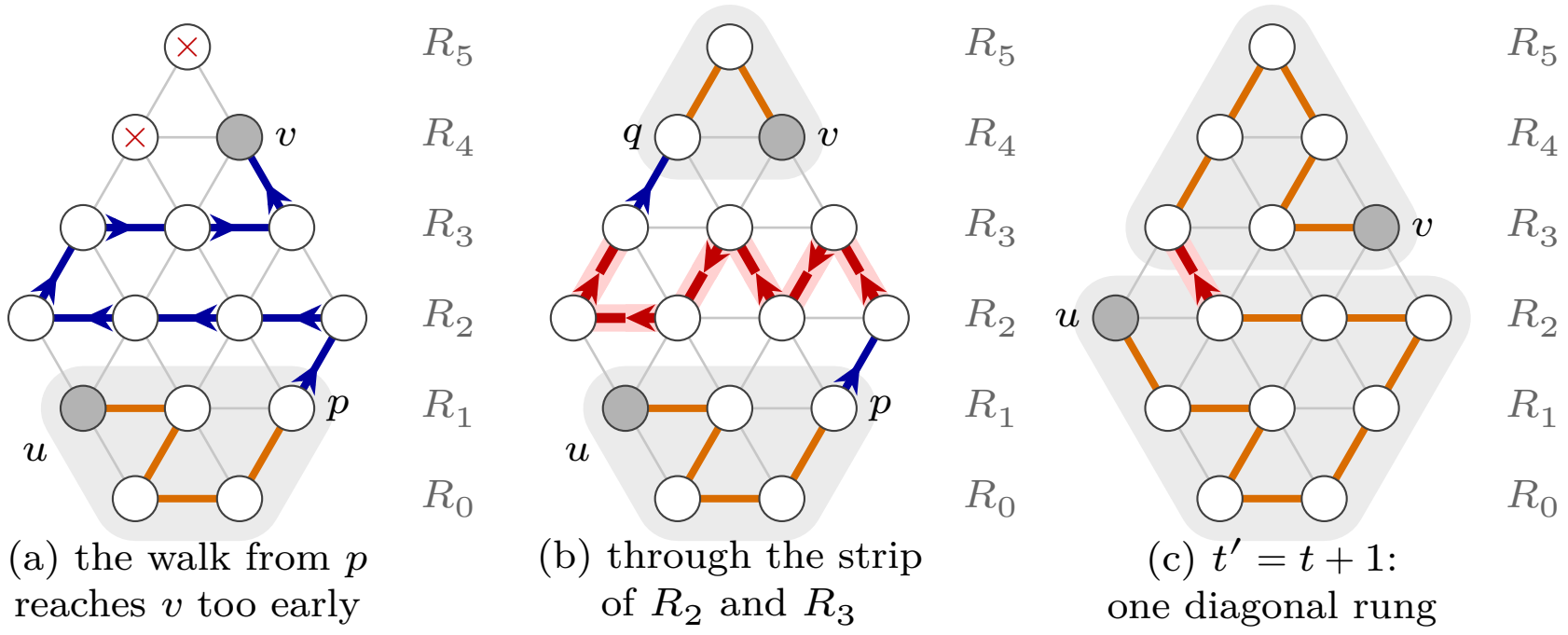}
\caption{The proof of Lemma 6.2 in $\Gamma((5,3,3),5)$, the graph of Figure \ref{fig:walk}. The orange paths in the shaded regions are Hamilton paths of $G_{\le t}$ and $G_{\ge t'}$ given by Lemma 6.1. (a) Here $u$ is the first vertex of $R_1$ and $v$ the last vertex of $R_4$. The walk that leaves $R_1$ at its last vertex $p$ arrives in $R_4$ at $v$ while the crossed vertices remain, and the walk from the other side fails at once, since its end of $R_1$ is $u$. (b) The change for $t'-t\ge3$: the traversals of $R_2$ and $R_3$ are replaced by the path of Lemma 2.9 through their strip (red), from the vertex where the walk enters $R_2$ to the end of $R_3$ on the other side. The walk then enters $R_4$ at $q$, the end other than $v$. (c) The case $t'=t+1$ with both rows internal: a path of $G_{\le2}$ from $u$ to the second vertex of $R_2$, the diagonal rung to $R_3$ (red), and a path of $G_{\ge3}$ to $v$.}
\label{fig:walk-repair}
\end{figure}

Suppose that the walk fails for both sides. The two sides give the two
ends \(p\) of \(R_t\), and, since the number of rows traversed does not
depend on the side, the two ends \(q\) of \(R_{t'}\). If \(R_t=\{u\}\),
both walks fail at \(q=v\), so the two ends of \(R_{t'}\) both equal
\(v\), and then \(R_{t'}=\{v\}\), a contradiction. So \(R_t\) has at
least two vertices, and so has \(R_{t'}\), by the same argument. Then at
most one side has \(p=u\) and at most one has \(q=v\), so one walk fails
because \(p=u\) and the other because \(q=v\). Hence \(u\) and \(v\) are
ends of their rows, and the walk that leaves \(R_t\) at its end other
than \(u\) arrives at \(v\). The walk changes side in each row it
traverses, so \(u\) and \(v\) are ends on the same side if \(t'-t\) is
even and on different sides if it is odd. It remains to treat this
position; Figure \ref{fig:walk-repair} shows a walk that fails and the
constructions below.

\emph{Let \(t'-t\ge3\).} Traversing two consecutive rows in the usual
way brings the walk back to the side on which it entered them. We
instead cover the rows \(R_{t+1}\) and \(R_{t+2}\) by a path that leaves
them on the opposite side. These rows are internal, so each has at least
two vertices by (R3), not both exactly two by (6.1), and their strip has
\(M\ge5\) terms. The path runs through the strip from the vertex where
the walk enters \(R_{t+1}\) to the end of \(R_{t+2}\) on the other side.
The first two terms of the strip are the first vertices of the two rows
and the last two are their last vertices, so of the entry vertex and the
target end, one is among the first two terms and the other among the
last two. Their positions therefore differ by at least
\((M-1)-2=M-3\ge2\), and Lemma 2.9 gives the path. From there the walk
continues as before, from the other side. It now arrives at the end of
\(R_{t'}\) other than \(v\), and Lemma 6.1 finishes.

\emph{Let \(t'-t=2\).} This is (W1).

\emph{Let \(t'-t=1\).} After exchanging \(j\) and \(k\) we may assume
that \(u\) is the first vertex of \(R_t\) and \(v\) the last vertex of
\(R_{t+1}\). Suppose first that both rows are internal. It is enough to
find a vertex \(x\ne u\) of \(R_t\) with a neighbor \(x'\ne v\) in
\(R_{t+1}\). Then a Hamilton path of \(G_{\le t}\) from \(u\) to \(x\),
the edge \(xx'\) and a Hamilton path of \(G_{\ge t+1}\) from \(x'\) to
\(v\), both given by Lemma 6.1, form the path. If \(R_t\) has at least
three vertices, let \(x\) be its second vertex. It is an inner vertex,
so by (R4) it has two neighbors in \(R_{t+1}\), and one of them is not
\(v\). Otherwise \(R_t\) has two vertices, by (R3), and so \(R_{t+1}\)
has at least three, by (R3) and (6.1). Let \(x'\) be an inner vertex of
\(R_{t+1}\), so that \(x'\ne v\). By (R4) it is adjacent to both
vertices of \(R_t\), and we let \(x\) be the one other than \(u\).

Suppose now that one of the two rows is extreme. Not both are, since
\(a_i\ge2\). The complement map followed by exchanging the names \(u\)
and \(v\) exchanges the first and the last row and keeps \(u\) first in
the lower row and \(v\) last in the higher row, so we may assume
\(t=0\). Then \(G_{\le0}\) is the row \(R_0\), so a path from \(u\)
covers it and arrives at its last vertex \(o\). If the last vertices of
\(R_0\) and \(R_1\) have the same column value, then moving a ball from
bin \(j\) to bin \(i\) carries \(o\) to the second-to-last vertex of
\(R_1\), by a diagonal rung (2.9). That vertex is not \(v\), because
\(R_1\) is internal and so has at least two vertices (R3), and Lemma 6.1
gives a Hamilton path of \(G_{\ge1}\) from there to \(v\). Otherwise, by
(2.7), \(v\) has one ball fewer in bin \(j\) than \(o\). The last vertex
of a row \(R_t\) has \(\min(a_j,s-t)\) balls in bin \(j\), as many as
the row allows, so, comparing \(R_1\) with \(R_0\),
\(\min(a_j,s-1)<\min(a_j,s)\). Hence \(a_j\ge s\), and so \(a_j=s\),
because the presentation is actively normalized. So the \(s-1\) balls of
\(v\) outside bin \(i\) all lie in bin \(j\), and bin \(k\) of \(v\) is
empty. The first vertex \(u\) of \(R_0\) has as many balls in bin \(k\)
as the row allows, which is \(\min(a_k,s)=a_k\), so bin \(k\) of \(u\)
is full. This is (W2). \(\blacksquare\)

\hypertarget{two-special-positions}{%
\subsection{6.3. Two special positions}\label{two-special-positions}}

Lemma 6.2 does the main work in the proof of Theorem 1.3. This
subsection constructs the paths for the two positions in which that
proof does not get them from Lemma 6.2: first the two ends of one row,
and then the pairs that (W1) leaves, which are two rows apart and have a
common neighbor. Some of these pairs are not the ends of a Hamilton
path, and three of the four exceptional graphs appear here in this way.

For the two ends of a row a change of view does not always help: in
\(\Gamma((4,3,3),4)\) the vertices \(u=202\) and \(v=220\) are the ends
of the row \(x_1=2\), but \(u\) is an inner vertex of the extreme row
\(x_2=0\) and \(v\) is an inner vertex of the extreme row \(x_3=0\), so
Lemma 6.2 applies in no view.

\textbf{Lemma 6.3 (the ends of a row).} \emph{Suppose that every
capacity is at least two, and let \(u\) and \(v\) be the first and the
last vertex of an internal row \(R_t\). Then \(u\) and \(v\) are the
ends of a Hamilton path unless \(\{u,v\}\) is a corridor pair or an
exceptional pair.}

\emph{Proof.} If \(R_t\) has two vertices, then \(\{u,v\}\) is a
corridor pair, so let it have \(L\ge3\) vertices,
\(p_1=u,p_2,\ldots,p_L=v\) in order. The plan is to cover the rows below
\(R_t\) by one path \(D\) and the rows above \(R_t\) by another path
\(U\), and to join the two paths through \(R_t\). Lemma 6.1 provides
\(D\) and \(U\). If the row next to \(R_t\) on one side is internal, the
rows on that side have a Hamilton path between any two distinct vertices
of that row. If it is extreme, it is the only row on that side, so a
path that covers it in one visit runs from one end to the other.

There are three cases. In (a) both rows next to \(R_t\) are internal,
and we can choose the ends of \(D\) and \(U\). In (b) and (c) a row next
to \(R_t\) is extreme. In (b) such a row is longer than \(R_t\), and the
path visits it in two pieces; the exceptional pairs of the lemma arise
here, when \(L=3\). In (c) no such row is longer than \(R_t\), and one
visit is enough. In each case we say where the pieces of the path begin
and end, and then list the route.

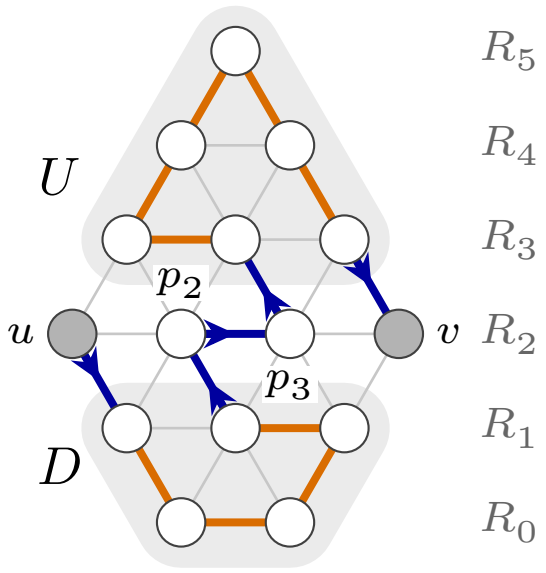
\begin{figure}[!htbp]
\centering
% GENERATED by make_fig_row_ends_v7.py. Do not hand-edit.
% Lemma 6.3(a): the route p_1, D, p_2, ..., p_{L-1}, U, p_L.
\begin{tikzpicture}[x=0.72cm,y=0.72cm,
  ghost/.style={black!22,line width=0.5pt},
  pth/.style={blue!62!black,line width=1.5pt},
  brk/.style={orange!85!black,line width=1.5pt},
  hot/.style={red!75!black,line width=2.0pt},
  hotdash/.style={red!75!black,line width=1.3pt,densely dashed},
  region/.style={fill=black!8,draw=black!8,line width=6mm,line join=round,line cap=round},
  vtx/.style={circle,draw=black!75,fill=white,minimum size=3.2mm,inner sep=0pt},
  endv/.style={vtx,fill=black!30},
  lab/.style={font=\scriptsize},
  rowlab/.style={font=\scriptsize,text=black!60,anchor=west},
  panellabel/.style={font=\scriptsize,align=center},
]
\filldraw[region] (0.500,0.866) -- (1.000,0.000) -- (2.000,0.000) -- (2.500,0.866) -- cycle;
\filldraw[region] (0.500,2.598) -- (2.500,2.598) -- (1.500,4.330) -- cycle;
\draw[ghost] (1.000,0.000) -- (2.000,0.000);
\draw[ghost] (1.000,0.000) -- (0.500,0.866);
\draw[ghost] (1.000,0.000) -- (1.500,0.866);
\draw[ghost] (2.000,0.000) -- (1.500,0.866);
\draw[ghost] (2.000,0.000) -- (2.500,0.866);
\draw[ghost] (0.500,0.866) -- (1.500,0.866);
\draw[ghost] (0.500,0.866) -- (0.000,1.732);
\draw[ghost] (0.500,0.866) -- (1.000,1.732);
\draw[ghost] (1.500,0.866) -- (2.500,0.866);
\draw[ghost] (1.500,0.866) -- (1.000,1.732);
\draw[ghost] (1.500,0.866) -- (2.000,1.732);
\draw[ghost] (2.500,0.866) -- (2.000,1.732);
\draw[ghost] (2.500,0.866) -- (3.000,1.732);
\draw[ghost] (0.000,1.732) -- (1.000,1.732);
\draw[ghost] (0.000,1.732) -- (0.500,2.598);
\draw[ghost] (1.000,1.732) -- (2.000,1.732);
\draw[ghost] (1.000,1.732) -- (0.500,2.598);
\draw[ghost] (1.000,1.732) -- (1.500,2.598);
\draw[ghost] (2.000,1.732) -- (3.000,1.732);
\draw[ghost] (2.000,1.732) -- (1.500,2.598);
\draw[ghost] (2.000,1.732) -- (2.500,2.598);
\draw[ghost] (3.000,1.732) -- (2.500,2.598);
\draw[ghost] (0.500,2.598) -- (1.500,2.598);
\draw[ghost] (0.500,2.598) -- (1.000,3.464);
\draw[ghost] (1.500,2.598) -- (2.500,2.598);
\draw[ghost] (1.500,2.598) -- (1.000,3.464);
\draw[ghost] (1.500,2.598) -- (2.000,3.464);
\draw[ghost] (2.500,2.598) -- (2.000,3.464);
\draw[ghost] (1.000,3.464) -- (2.000,3.464);
\draw[ghost] (1.000,3.464) -- (1.500,4.330);
\draw[ghost] (2.000,3.464) -- (1.500,4.330);
\draw[pth] (0.000,1.732) -- (0.500,0.866);
\draw[pth,-{Stealth[length=2.1mm,width=1.9mm]}] (0.000,1.732) -- (0.250,1.299);
\draw[brk] (0.500,0.866) -- (1.000,0.000);
\draw[brk] (1.000,0.000) -- (2.000,0.000);
\draw[brk] (2.000,0.000) -- (2.500,0.866);
\draw[brk] (2.500,0.866) -- (1.500,0.866);
\draw[pth] (1.500,0.866) -- (1.000,1.732);
\draw[pth,-{Stealth[length=2.1mm,width=1.9mm]}] (1.500,0.866) -- (1.250,1.299);
\draw[pth] (1.000,1.732) -- (2.000,1.732);
\draw[pth,-{Stealth[length=2.1mm,width=1.9mm]}] (1.000,1.732) -- (1.500,1.732);
\draw[pth] (2.000,1.732) -- (1.500,2.598);
\draw[pth,-{Stealth[length=2.1mm,width=1.9mm]}] (2.000,1.732) -- (1.750,2.165);
\draw[brk] (1.500,2.598) -- (0.500,2.598);
\draw[brk] (0.500,2.598) -- (1.000,3.464);
\draw[brk] (1.000,3.464) -- (1.500,4.330);
\draw[brk] (1.500,4.330) -- (2.000,3.464);
\draw[brk] (2.000,3.464) -- (2.500,2.598);
\draw[pth] (2.500,2.598) -- (3.000,1.732);
\draw[pth,-{Stealth[length=2.1mm,width=1.9mm]}] (2.500,2.598) -- (2.750,2.165);
\node[vtx] at (1.000,0.000) {};
\node[vtx] at (2.000,0.000) {};
\node[vtx] at (0.500,0.866) {};
\node[vtx] at (1.500,0.866) {};
\node[vtx] at (2.500,0.866) {};
\node[endv] at (0.000,1.732) {};
\node[vtx] at (1.000,1.732) {};
\node[vtx] at (2.000,1.732) {};
\node[endv] at (3.000,1.732) {};
\node[vtx] at (0.500,2.598) {};
\node[vtx] at (1.500,2.598) {};
\node[vtx] at (2.500,2.598) {};
\node[vtx] at (1.000,3.464) {};
\node[vtx] at (2.000,3.464) {};
\node[vtx] at (1.500,4.330) {};
\node[lab,left=1.1mm] at (0.000,1.732) {$u$};
\node[lab,right=1.1mm] at (3.000,1.732) {$v$};
\node[lab,fill=white,inner sep=0.6pt,above=2.1mm] at (1.000,1.732) {$p_{2}$};
\node[lab,fill=white,inner sep=0.6pt,below=2.1mm] at (2.000,1.732) {$p_{3}$};
\node[font=\small] at (-0.120,0.520) {$D$};
\node[font=\small] at (-0.120,3.175) {$U$};
\node[rowlab] at (3.550,0.000) {$R_0$};
\node[rowlab] at (3.550,0.866) {$R_1$};
\node[rowlab] at (3.550,1.732) {$R_2$};
\node[rowlab] at (3.550,2.598) {$R_3$};
\node[rowlab] at (3.550,3.464) {$R_4$};
\node[rowlab] at (3.550,4.330) {$R_5$};
\end{tikzpicture}
\caption{Lemma 6.3(a) in $\Gamma((5,3,3),5)$, drawn with $x_1$ as the row coordinate, with $t=2$ and
$L=4$. The arrows follow the route $p_1,D,p_2,p_3,U,p_4$ from $u=p_1$ to $v=p_4$; the orange paths
in the shaded regions are $D$ and $U$, given by Lemma 6.1.}
\label{fig:row-ends-a}
\end{figure}

\emph{(a) Both rows next to \(R_t\) are internal, that is,
\(2\le t\le a_i-2\).} The path goes from \(u\) down to the rows below,
returns to \(R_t\) at \(p_2\), runs along \(R_t\) to \(p_{L-1}\), and
goes up to the rows above before it ends at \(v\). By (R4) \(p_2\) has a
neighbor in the row below other than the first vertex of that row, and
\(p_{L-1}\) has a neighbor in the row above other than the last vertex
of that row. Let \(D\) run through the rows below \(R_t\) from the first
vertex of the row below to that neighbor of \(p_2\), and let \(U\) run
through the rows above \(R_t\) from that neighbor of \(p_{L-1}\) to the
last vertex of the row above. The end rungs join \(u\) to the start of
\(D\) and the end of \(U\) to \(v\), so the path is \[
 p_1,\ D,\ p_2,\ \ldots,\ p_{L-1},\ U,\ p_L .
\] When \(L=3\), the run \(p_2,\ldots,p_{L-1}\) is the single vertex
\(p_2\). Figure \ref{fig:row-ends-a} shows an example.

\emph{(b) An extreme row next to \(R_t\) has one vertex more than
\(R_t\).} The extreme row is below \(R_t\) if \(t=1\) and above it if
\(t=a_i-1\). The complement map turns the rows upside down, and if we
then exchange the names \(u\) and \(v\), \(u\) is still the first and
\(v\) the last vertex of \(R_t\). So we may take \(t=1\), with \(R_0\)
one vertex longer than \(R_1\). We first show that then \(a_j=a_k=s\),
so that every row is one vertex shorter than the row below it. Then we
see why the path must visit \(R_0\) in two pieces, and give the route.

Since \(R_0\) is one vertex longer than \(R_1\), (2.7) gives
\(\ell_1=\ell_0\) and \(r_1=r_0-1\). The first gives \(\ell_0=0\), so
\(a_k\ge s\), and the second gives \(s-1<a_j\). No capacity exceeds
\(s\) in an actively normalized presentation, so \(a_j=a_k=s\). Then
\(\ell_m=0\) and \(r_m=s-m\) for every \(m\): the row \(R_m\) consists
of all the ways to split the other \(s-m\) balls between bins \(j\) and
\(k\), and \(L=s\). So each row from \(R_1\) on has one vertex fewer
than the row below it and sits on it like a row of triangles on their
bases: by (2.8) and (2.9), each of its vertices is adjacent to the
vertex with the same column value in the row below and to the one after
it. Let \(o_1,\ldots,o_{L+1}\) be the vertices of \(R_0\) in order, so
that \(p_m\) is adjacent to \(o_m\) and \(o_{m+1}\).

The first and last vertices of \(R_0\) have degree two. Bins \(i\) and
\(j\) of \(o_1\) are empty, so its only moves send a ball from bin \(k\)
to bin \(j\) or to bin \(i\), giving \(o_2\) and \(u\); likewise the
only neighbors of \(o_{L+1}\) are \(o_L\) and \(v\). So a Hamilton path
from \(u\) to \(v\) must begin \(u,o_1,o_2\) and end \(o_L,o_{L+1},v\),
and if it ran along all of \(R_0\) at once it would reach \(v\) too
soon. We therefore leave \(R_0\) at \(o_2\) and return to it at \(o_3\).

\begin{figure}[!htbp]
\centering
% GENERATED by make_fig_row_ends_v7.py. Do not hand-edit.
% Lemma 6.3(b) on Gamma((3,6,6),6): p_1, o_1, o_2, p_2, U, p_{L-1}, ..., p_3, o_3, ..., o_{L+1}, p_L.
\begin{tikzpicture}[x=1.05cm,y=1.05cm,
  ghost/.style={black!22,line width=0.5pt},
  pth/.style={blue!62!black,line width=1.5pt},
  brk/.style={orange!85!black,line width=1.5pt},
  hot/.style={red!75!black,line width=2.0pt},
  hotdash/.style={red!75!black,line width=1.3pt,densely dashed},
  region/.style={fill=black!8,draw=black!8,line width=6mm,line join=round,line cap=round},
  vtx/.style={circle,draw=black!75,fill=white,minimum size=3.2mm,inner sep=0pt},
  endv/.style={vtx,fill=black!30},
  lab/.style={font=\scriptsize},
  rowlab/.style={font=\scriptsize,text=black!60,anchor=west},
  panellabel/.style={font=\scriptsize,align=center},
]
\filldraw[region] (1.000,1.732) -- (5.000,1.732) -- (4.500,2.598) -- (1.500,2.598) -- cycle;
\draw[ghost] (0.000,0.000) -- (1.000,0.000);
\draw[ghost] (0.000,0.000) -- (0.500,0.866);
\draw[ghost] (1.000,0.000) -- (2.000,0.000);
\draw[ghost] (1.000,0.000) -- (0.500,0.866);
\draw[ghost] (1.000,0.000) -- (1.500,0.866);
\draw[ghost] (2.000,0.000) -- (3.000,0.000);
\draw[ghost] (2.000,0.000) -- (1.500,0.866);
\draw[ghost] (2.000,0.000) -- (2.500,0.866);
\draw[ghost] (3.000,0.000) -- (4.000,0.000);
\draw[ghost] (3.000,0.000) -- (2.500,0.866);
\draw[ghost] (3.000,0.000) -- (3.500,0.866);
\draw[ghost] (4.000,0.000) -- (5.000,0.000);
\draw[ghost] (4.000,0.000) -- (3.500,0.866);
\draw[ghost] (4.000,0.000) -- (4.500,0.866);
\draw[ghost] (5.000,0.000) -- (6.000,0.000);
\draw[ghost] (5.000,0.000) -- (4.500,0.866);
\draw[ghost] (5.000,0.000) -- (5.500,0.866);
\draw[ghost] (6.000,0.000) -- (5.500,0.866);
\draw[ghost] (0.500,0.866) -- (1.500,0.866);
\draw[ghost] (0.500,0.866) -- (1.000,1.732);
\draw[ghost] (1.500,0.866) -- (2.500,0.866);
\draw[ghost] (1.500,0.866) -- (1.000,1.732);
\draw[ghost] (1.500,0.866) -- (2.000,1.732);
\draw[ghost] (2.500,0.866) -- (3.500,0.866);
\draw[ghost] (2.500,0.866) -- (2.000,1.732);
\draw[ghost] (2.500,0.866) -- (3.000,1.732);
\draw[ghost] (3.500,0.866) -- (4.500,0.866);
\draw[ghost] (3.500,0.866) -- (3.000,1.732);
\draw[ghost] (3.500,0.866) -- (4.000,1.732);
\draw[ghost] (4.500,0.866) -- (5.500,0.866);
\draw[ghost] (4.500,0.866) -- (4.000,1.732);
\draw[ghost] (4.500,0.866) -- (5.000,1.732);
\draw[ghost] (5.500,0.866) -- (5.000,1.732);
\draw[ghost] (1.000,1.732) -- (2.000,1.732);
\draw[ghost] (1.000,1.732) -- (1.500,2.598);
\draw[ghost] (2.000,1.732) -- (3.000,1.732);
\draw[ghost] (2.000,1.732) -- (1.500,2.598);
\draw[ghost] (2.000,1.732) -- (2.500,2.598);
\draw[ghost] (3.000,1.732) -- (4.000,1.732);
\draw[ghost] (3.000,1.732) -- (2.500,2.598);
\draw[ghost] (3.000,1.732) -- (3.500,2.598);
\draw[ghost] (4.000,1.732) -- (5.000,1.732);
\draw[ghost] (4.000,1.732) -- (3.500,2.598);
\draw[ghost] (4.000,1.732) -- (4.500,2.598);
\draw[ghost] (5.000,1.732) -- (4.500,2.598);
\draw[ghost] (1.500,2.598) -- (2.500,2.598);
\draw[ghost] (2.500,2.598) -- (3.500,2.598);
\draw[ghost] (3.500,2.598) -- (4.500,2.598);
\draw[pth] (0.500,0.866) -- (0.000,0.000);
\draw[pth,-{Stealth[length=2.1mm,width=1.9mm]}] (0.500,0.866) -- (0.250,0.433);
\draw[pth] (0.000,0.000) -- (1.000,0.000);
\draw[pth,-{Stealth[length=2.1mm,width=1.9mm]}] (0.000,0.000) -- (0.500,0.000);
\draw[pth] (1.000,0.000) -- (1.500,0.866);
\draw[pth,-{Stealth[length=2.1mm,width=1.9mm]}] (1.000,0.000) -- (1.250,0.433);
\draw[pth] (1.500,0.866) -- (1.000,1.732);
\draw[pth,-{Stealth[length=2.1mm,width=1.9mm]}] (1.500,0.866) -- (1.250,1.299);
\draw[brk] (1.000,1.732) -- (1.500,2.598);
\draw[brk] (1.500,2.598) -- (2.500,2.598);
\draw[brk] (2.500,2.598) -- (2.000,1.732);
\draw[brk] (2.000,1.732) -- (3.000,1.732);
\draw[brk] (3.000,1.732) -- (3.500,2.598);
\draw[brk] (3.500,2.598) -- (4.500,2.598);
\draw[brk] (4.500,2.598) -- (4.000,1.732);
\draw[brk] (4.000,1.732) -- (5.000,1.732);
\draw[pth] (5.000,1.732) -- (4.500,0.866);
\draw[pth,-{Stealth[length=2.1mm,width=1.9mm]}] (5.000,1.732) -- (4.750,1.299);
\draw[pth] (4.500,0.866) -- (3.500,0.866);
\draw[pth,-{Stealth[length=2.1mm,width=1.9mm]}] (4.500,0.866) -- (4.000,0.866);
\draw[pth] (3.500,0.866) -- (2.500,0.866);
\draw[pth,-{Stealth[length=2.1mm,width=1.9mm]}] (3.500,0.866) -- (3.000,0.866);
\draw[pth] (2.500,0.866) -- (2.000,0.000);
\draw[pth,-{Stealth[length=2.1mm,width=1.9mm]}] (2.500,0.866) -- (2.250,0.433);
\draw[pth] (2.000,0.000) -- (3.000,0.000);
\draw[pth,-{Stealth[length=2.1mm,width=1.9mm]}] (2.000,0.000) -- (2.500,0.000);
\draw[pth] (3.000,0.000) -- (4.000,0.000);
\draw[pth,-{Stealth[length=2.1mm,width=1.9mm]}] (3.000,0.000) -- (3.500,0.000);
\draw[pth] (4.000,0.000) -- (5.000,0.000);
\draw[pth,-{Stealth[length=2.1mm,width=1.9mm]}] (4.000,0.000) -- (4.500,0.000);
\draw[pth] (5.000,0.000) -- (6.000,0.000);
\draw[pth,-{Stealth[length=2.1mm,width=1.9mm]}] (5.000,0.000) -- (5.500,0.000);
\draw[pth] (6.000,0.000) -- (5.500,0.866);
\draw[pth,-{Stealth[length=2.1mm,width=1.9mm]}] (6.000,0.000) -- (5.750,0.433);
\node[vtx] at (0.000,0.000) {};
\node[vtx] at (1.000,0.000) {};
\node[vtx] at (2.000,0.000) {};
\node[vtx] at (3.000,0.000) {};
\node[vtx] at (4.000,0.000) {};
\node[vtx] at (5.000,0.000) {};
\node[vtx] at (6.000,0.000) {};
\node[endv] at (0.500,0.866) {};
\node[vtx] at (1.500,0.866) {};
\node[vtx] at (2.500,0.866) {};
\node[vtx] at (3.500,0.866) {};
\node[vtx] at (4.500,0.866) {};
\node[endv] at (5.500,0.866) {};
\node[vtx] at (1.000,1.732) {};
\node[vtx] at (2.000,1.732) {};
\node[vtx] at (3.000,1.732) {};
\node[vtx] at (4.000,1.732) {};
\node[vtx] at (5.000,1.732) {};
\node[vtx] at (1.500,2.598) {};
\node[vtx] at (2.500,2.598) {};
\node[vtx] at (3.500,2.598) {};
\node[vtx] at (4.500,2.598) {};
\node[lab,left=1.1mm] at (0.500,0.866) {$u$};
\node[lab,right=1.1mm] at (5.500,0.866) {$v$};
\node[lab,fill=white,inner sep=0.6pt,above right=2.1mm] at (1.500,0.866) {$p_{2}$};
\node[lab,fill=white,inner sep=0.6pt,above=2.1mm] at (2.500,0.866) {$p_{3}$};
\node[lab,fill=white,inner sep=0.6pt,above=2.1mm] at (3.500,0.866) {$p_{4}$};
\node[lab,fill=white,inner sep=0.6pt,below=2.1mm] at (4.500,0.866) {$p_{5}$};
\node[lab,below=1.1mm] at (0.000,0.000) {$o_{1}$};
\node[lab,below=1.1mm] at (1.000,0.000) {$o_{2}$};
\node[lab,below=1.1mm] at (2.000,0.000) {$o_{3}$};
\node[lab,below=1.1mm] at (3.000,0.000) {$o_{4}$};
\node[lab,below=1.1mm] at (4.000,0.000) {$o_{5}$};
\node[lab,below=1.1mm] at (5.000,0.000) {$o_{6}$};
\node[lab,below=1.1mm] at (6.000,0.000) {$o_{7}$};
\node[font=\small] at (0.380,2.117) {$U$};
\node[rowlab] at (6.550,0.000) {$R_0$};
\node[rowlab] at (6.550,0.866) {$R_1$};
\node[rowlab] at (6.550,1.732) {$R_2$};
\node[rowlab] at (6.550,2.598) {$R_3$};
\end{tikzpicture}
\caption{Lemma 6.3(b) in $\Gamma((3,6,6),6)$ with $t=1$, so that $R_1$ has $L=6$ vertices and $R_0$
has seven. The path leaves $R_0$ at $o_2$, covers the shaded rows by the orange path $U$, runs
backward along $R_1$ from $p_5$ to $p_3$, and returns to $R_0$ at $o_3$.}
\label{fig:row-ends-b}
\end{figure}
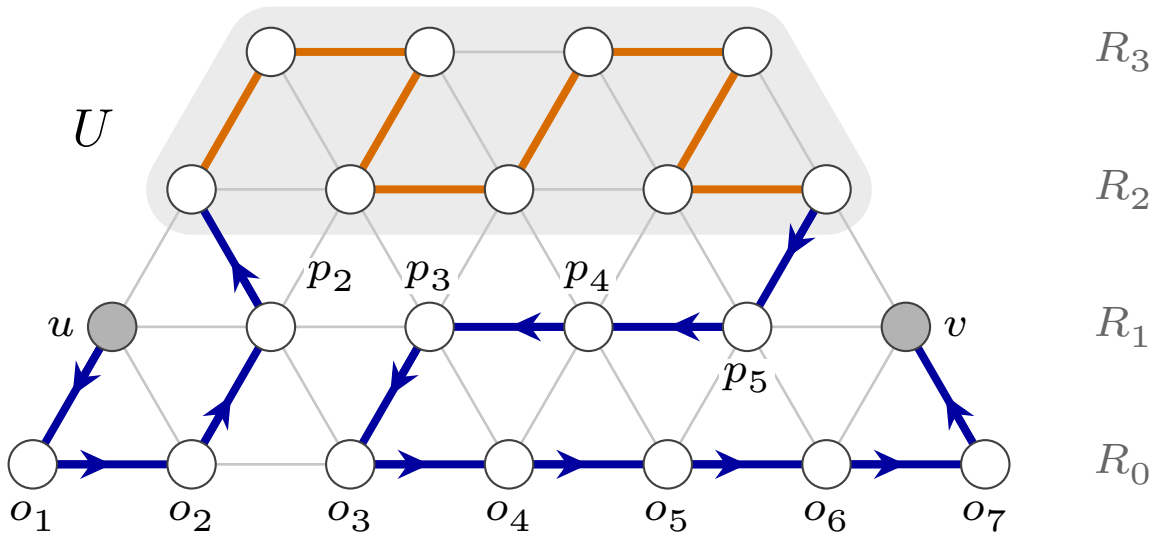

If \(L\ge4\), let \(U\) run through the rows above \(R_1\) from the
first to the last vertex of \(R_2\). The first vertex of \(R_2\) is
adjacent to \(p_2\), and its last vertex to \(p_{L-1}\), so the path is
\[
 p_1,\ o_1,\ o_2,\ p_2,\ U,\ p_{L-1},\ \ldots,\ p_3,\ o_3,\ \ldots,\ o_{L+1},\ p_L .
\] The run \(p_{L-1},\ldots,p_3\) goes backward along \(R_1\) and visits
exactly the inner vertices of \(R_1\) other than \(p_2\); it is the
single vertex \(p_3\) when \(L=4\). Figure \ref{fig:row-ends-b} shows an
example with \(L=6\).

If \(L=3\), this route would return to \(p_2\). Then \(s=L=3\) and
\(a_i\in\{2,3\}\), and in view order \(\{u,v\}=\{(1,0,2),(1,2,0)\}\), an
exceptional pair of \(\mathsf{T}_3^-\) or of \(\mathsf{T}_3\) (Table 1).

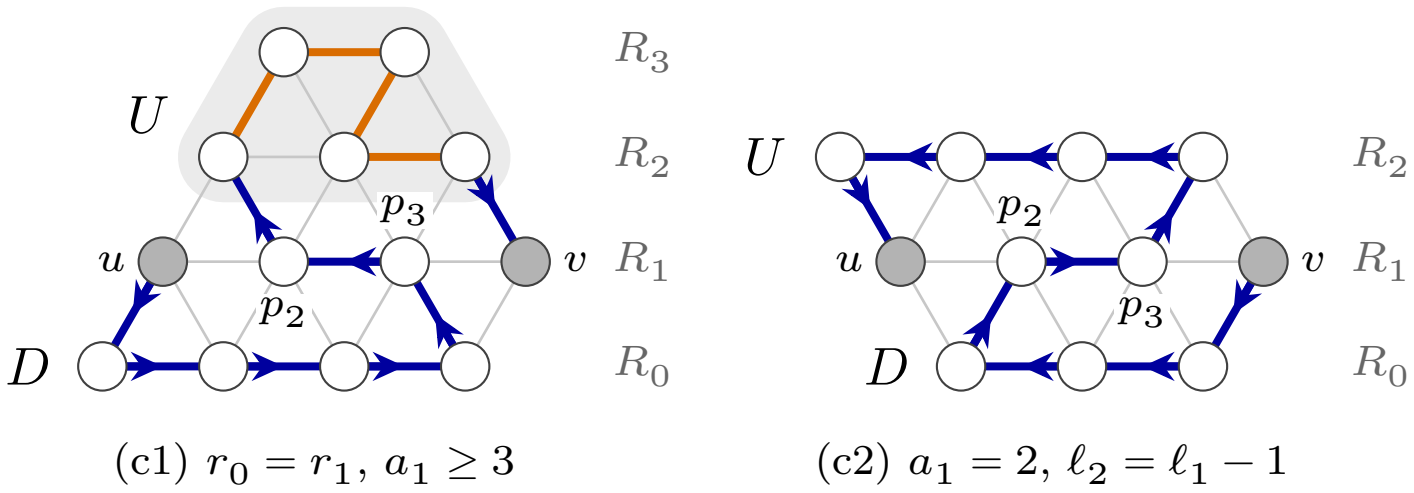
\begin{figure}[!htbp]
\centering
% GENERATED by make_fig_row_ends_v7.py. Do not hand-edit.
% Lemma 6.3(c1) and (c2).
\begin{tikzpicture}[x=0.8cm,y=0.8cm,
  ghost/.style={black!22,line width=0.5pt},
  pth/.style={blue!62!black,line width=1.5pt},
  brk/.style={orange!85!black,line width=1.5pt},
  hot/.style={red!75!black,line width=2.0pt},
  hotdash/.style={red!75!black,line width=1.3pt,densely dashed},
  region/.style={fill=black!8,draw=black!8,line width=6mm,line join=round,line cap=round},
  vtx/.style={circle,draw=black!75,fill=white,minimum size=3.2mm,inner sep=0pt},
  endv/.style={vtx,fill=black!30},
  lab/.style={font=\scriptsize},
  rowlab/.style={font=\scriptsize,text=black!60,anchor=west},
  panellabel/.style={font=\scriptsize,align=center},
]
\filldraw[region] (1.000,1.732) -- (3.000,1.732) -- (2.500,2.598) -- (1.500,2.598) -- cycle;
\draw[ghost] (0.000,0.000) -- (1.000,0.000);
\draw[ghost] (0.000,0.000) -- (0.500,0.866);
\draw[ghost] (1.000,0.000) -- (2.000,0.000);
\draw[ghost] (1.000,0.000) -- (0.500,0.866);
\draw[ghost] (1.000,0.000) -- (1.500,0.866);
\draw[ghost] (2.000,0.000) -- (3.000,0.000);
\draw[ghost] (2.000,0.000) -- (1.500,0.866);
\draw[ghost] (2.000,0.000) -- (2.500,0.866);
\draw[ghost] (3.000,0.000) -- (2.500,0.866);
\draw[ghost] (3.000,0.000) -- (3.500,0.866);
\draw[ghost] (0.500,0.866) -- (1.500,0.866);
\draw[ghost] (0.500,0.866) -- (1.000,1.732);
\draw[ghost] (1.500,0.866) -- (2.500,0.866);
\draw[ghost] (1.500,0.866) -- (1.000,1.732);
\draw[ghost] (1.500,0.866) -- (2.000,1.732);
\draw[ghost] (2.500,0.866) -- (3.500,0.866);
\draw[ghost] (2.500,0.866) -- (2.000,1.732);
\draw[ghost] (2.500,0.866) -- (3.000,1.732);
\draw[ghost] (3.500,0.866) -- (3.000,1.732);
\draw[ghost] (1.000,1.732) -- (2.000,1.732);
\draw[ghost] (1.000,1.732) -- (1.500,2.598);
\draw[ghost] (2.000,1.732) -- (3.000,1.732);
\draw[ghost] (2.000,1.732) -- (1.500,2.598);
\draw[ghost] (2.000,1.732) -- (2.500,2.598);
\draw[ghost] (3.000,1.732) -- (2.500,2.598);
\draw[ghost] (1.500,2.598) -- (2.500,2.598);
\draw[pth] (0.500,0.866) -- (0.000,0.000);
\draw[pth,-{Stealth[length=2.1mm,width=1.9mm]}] (0.500,0.866) -- (0.250,0.433);
\draw[pth] (0.000,0.000) -- (1.000,0.000);
\draw[pth,-{Stealth[length=2.1mm,width=1.9mm]}] (0.000,0.000) -- (0.500,0.000);
\draw[pth] (1.000,0.000) -- (2.000,0.000);
\draw[pth,-{Stealth[length=2.1mm,width=1.9mm]}] (1.000,0.000) -- (1.500,0.000);
\draw[pth] (2.000,0.000) -- (3.000,0.000);
\draw[pth,-{Stealth[length=2.1mm,width=1.9mm]}] (2.000,0.000) -- (2.500,0.000);
\draw[pth] (3.000,0.000) -- (2.500,0.866);
\draw[pth,-{Stealth[length=2.1mm,width=1.9mm]}] (3.000,0.000) -- (2.750,0.433);
\draw[pth] (2.500,0.866) -- (1.500,0.866);
\draw[pth,-{Stealth[length=2.1mm,width=1.9mm]}] (2.500,0.866) -- (2.000,0.866);
\draw[pth] (1.500,0.866) -- (1.000,1.732);
\draw[pth,-{Stealth[length=2.1mm,width=1.9mm]}] (1.500,0.866) -- (1.250,1.299);
\draw[brk] (1.000,1.732) -- (1.500,2.598);
\draw[brk] (1.500,2.598) -- (2.500,2.598);
\draw[brk] (2.500,2.598) -- (2.000,1.732);
\draw[brk] (2.000,1.732) -- (3.000,1.732);
\draw[pth] (3.000,1.732) -- (3.500,0.866);
\draw[pth,-{Stealth[length=2.1mm,width=1.9mm]}] (3.000,1.732) -- (3.250,1.299);
\node[vtx] at (0.000,0.000) {};
\node[vtx] at (1.000,0.000) {};
\node[vtx] at (2.000,0.000) {};
\node[vtx] at (3.000,0.000) {};
\node[endv] at (0.500,0.866) {};
\node[vtx] at (1.500,0.866) {};
\node[vtx] at (2.500,0.866) {};
\node[endv] at (3.500,0.866) {};
\node[vtx] at (1.000,1.732) {};
\node[vtx] at (2.000,1.732) {};
\node[vtx] at (3.000,1.732) {};
\node[vtx] at (1.500,2.598) {};
\node[vtx] at (2.500,2.598) {};
\node[lab,left=1.1mm] at (0.500,0.866) {$u$};
\node[lab,right=1.1mm] at (3.500,0.866) {$v$};
\node[lab,fill=white,inner sep=0.6pt,below=2.1mm] at (1.500,0.866) {$p_{2}$};
\node[lab,fill=white,inner sep=0.6pt,above=2.1mm] at (2.500,0.866) {$p_{3}$};
\node[font=\small] at (0.380,2.078) {$U$};
\node[font=\small] at (-0.620,0.000) {$D$};
\node[rowlab] at (4.050,0.000) {$R_0$};
\node[rowlab] at (4.050,0.866) {$R_1$};
\node[rowlab] at (4.050,1.732) {$R_2$};
\node[rowlab] at (4.050,2.598) {$R_3$};
\node[panellabel] at (1.750,-0.800) {(c1) $r_0=r_1$, $a_1\ge3$};
\draw[ghost] (7.100,0.000) -- (8.100,0.000);
\draw[ghost] (7.100,0.000) -- (6.600,0.866);
\draw[ghost] (7.100,0.000) -- (7.600,0.866);
\draw[ghost] (8.100,0.000) -- (9.100,0.000);
\draw[ghost] (8.100,0.000) -- (7.600,0.866);
\draw[ghost] (8.100,0.000) -- (8.600,0.866);
\draw[ghost] (9.100,0.000) -- (8.600,0.866);
\draw[ghost] (9.100,0.000) -- (9.600,0.866);
\draw[ghost] (6.600,0.866) -- (7.600,0.866);
\draw[ghost] (6.600,0.866) -- (6.100,1.732);
\draw[ghost] (6.600,0.866) -- (7.100,1.732);
\draw[ghost] (7.600,0.866) -- (8.600,0.866);
\draw[ghost] (7.600,0.866) -- (7.100,1.732);
\draw[ghost] (7.600,0.866) -- (8.100,1.732);
\draw[ghost] (8.600,0.866) -- (9.600,0.866);
\draw[ghost] (8.600,0.866) -- (8.100,1.732);
\draw[ghost] (8.600,0.866) -- (9.100,1.732);
\draw[ghost] (9.600,0.866) -- (9.100,1.732);
\draw[ghost] (6.100,1.732) -- (7.100,1.732);
\draw[ghost] (7.100,1.732) -- (8.100,1.732);
\draw[ghost] (8.100,1.732) -- (9.100,1.732);
\draw[pth] (9.600,0.866) -- (9.100,0.000);
\draw[pth,-{Stealth[length=2.1mm,width=1.9mm]}] (9.600,0.866) -- (9.350,0.433);
\draw[pth] (9.100,0.000) -- (8.100,0.000);
\draw[pth,-{Stealth[length=2.1mm,width=1.9mm]}] (9.100,0.000) -- (8.600,0.000);
\draw[pth] (8.100,0.000) -- (7.100,0.000);
\draw[pth,-{Stealth[length=2.1mm,width=1.9mm]}] (8.100,0.000) -- (7.600,0.000);
\draw[pth] (7.100,0.000) -- (7.600,0.866);
\draw[pth,-{Stealth[length=2.1mm,width=1.9mm]}] (7.100,0.000) -- (7.350,0.433);
\draw[pth] (7.600,0.866) -- (8.600,0.866);
\draw[pth,-{Stealth[length=2.1mm,width=1.9mm]}] (7.600,0.866) -- (8.100,0.866);
\draw[pth] (8.600,0.866) -- (9.100,1.732);
\draw[pth,-{Stealth[length=2.1mm,width=1.9mm]}] (8.600,0.866) -- (8.850,1.299);
\draw[pth] (9.100,1.732) -- (8.100,1.732);
\draw[pth,-{Stealth[length=2.1mm,width=1.9mm]}] (9.100,1.732) -- (8.600,1.732);
\draw[pth] (8.100,1.732) -- (7.100,1.732);
\draw[pth,-{Stealth[length=2.1mm,width=1.9mm]}] (8.100,1.732) -- (7.600,1.732);
\draw[pth] (7.100,1.732) -- (6.100,1.732);
\draw[pth,-{Stealth[length=2.1mm,width=1.9mm]}] (7.100,1.732) -- (6.600,1.732);
\draw[pth] (6.100,1.732) -- (6.600,0.866);
\draw[pth,-{Stealth[length=2.1mm,width=1.9mm]}] (6.100,1.732) -- (6.350,1.299);
\node[vtx] at (7.100,0.000) {};
\node[vtx] at (8.100,0.000) {};
\node[vtx] at (9.100,0.000) {};
\node[endv] at (6.600,0.866) {};
\node[vtx] at (7.600,0.866) {};
\node[vtx] at (8.600,0.866) {};
\node[endv] at (9.600,0.866) {};
\node[vtx] at (6.100,1.732) {};
\node[vtx] at (7.100,1.732) {};
\node[vtx] at (8.100,1.732) {};
\node[vtx] at (9.100,1.732) {};
\node[lab,left=1.1mm] at (6.600,0.866) {$u$};
\node[lab,right=1.1mm] at (9.600,0.866) {$v$};
\node[lab,fill=white,inner sep=0.6pt,above=2.1mm] at (7.600,0.866) {$p_{2}$};
\node[lab,fill=white,inner sep=0.6pt,below=2.1mm] at (8.600,0.866) {$p_{3}$};
\node[font=\small] at (6.480,0.000) {$D$};
\node[font=\small] at (5.480,1.732) {$U$};
\node[rowlab] at (10.150,0.000) {$R_0$};
\node[rowlab] at (10.150,0.866) {$R_1$};
\node[rowlab] at (10.150,1.732) {$R_2$};
\node[panellabel] at (7.850,-0.800) {(c2) $a_1=2$, $\ell_2=\ell_1-1$};
\end{tikzpicture}
\caption{Lemma 6.3(c), with $t=1$. (c1) $\Gamma((3,3,4),4)$: $D$ is the row $R_0$, and the orange
path $U$ covers the shaded rows; the route is $p_1,D,p_3,p_2,U,p_4$. (c2) $\Gamma((2,4,3),5)$: the
zigzag $p_4,D,p_2,p_3,U,p_1$, drawn from $v$ to $u$ as the proof lists it.}
\label{fig:row-ends-c}
\end{figure}

\emph{(c) The remaining cases.} As in (b), we may take \(t=1\). Since
(b) does not apply, \(R_0\) has no more vertices than \(R_1\), so
\(r_1=r_0\) or \(\ell_1=\ell_0-1\) by (2.7). Exchanging \(j\) and \(k\),
together with the names \(u\) and \(v\), exchanges these two conditions,
so let \(r_1=r_0\). Then the last vertex of \(R_0\) is adjacent to
\(p_{L-1}\) and to \(p_L\), by (2.8) and (2.9). Figure
\ref{fig:row-ends-c} shows the two routes below. In (c1) the path covers
\(R_0\) first, runs backward along \(R_1\), and covers the rows above
last. In (c2), where there are only three rows and this route fails, the
path zigzags through them.

\emph{(c1)} If \(a_i\ge3\), then \(R_2\) is internal, and by (R4)
\(p_2\) has a neighbor in \(R_2\) other than the last vertex of \(R_2\).
Let \(D\) be the row \(R_0\), run from its first vertex to its last, and
let \(U\) run through the rows above \(R_1\) from that neighbor of
\(p_2\) to the last vertex of \(R_2\). With the end rungs at \(u\) and
at \(v\), the path is \[
 p_1,\ D,\ p_{L-1},\ \ldots,\ p_2,\ U,\ p_L ,
\] in which the run \(p_{L-1},\ldots,p_2\) goes backward along \(R_1\).
If \(a_i=2\), then \(R_2\) is the last row, and it has no more vertices
than \(R_1\), since (b) does not apply. If \(\ell_2=\ell_1\), the first
vertex of \(R_2\) is adjacent to \(p_2\) by (2.9), and the same route
works, with \(U\) the row \(R_2\) run from its first vertex to its last.

\emph{(c2)} Otherwise \(a_i=2\) and \(\ell_2=\ell_1-1\). Then
\(\ell_1=\ell_0-1\) by (2.7), and \(r_2=r_1-1\) because \(R_2\) is no
longer than \(R_1\). So the first vertex of \(R_0\) is adjacent to
\(p_2\), since both have the column value \(\ell_0=\ell_1+1\), and the
last vertex of \(R_2\) to \(p_{L-1}\), since both have the column value
\(r_2=r_1-1\), both by (2.8). Now let \(D\) be the row \(R_0\) run from
its last vertex to its first, and \(U\) the row \(R_2\) run from its
last vertex to its first. The path zigzags: \[
 p_L,\ D,\ p_2,\ \ldots,\ p_{L-1},\ U,\ p_1 .
 \qquad\blacksquare
\]

\textbf{Lemma 6.4 (two vertices with a common neighbor).} \emph{Suppose
that every capacity is at least two, and let \(u=(t,1,a_k)\) and
\(v=(t+2,0,a_k-1)\) be vertices, in view order. Then \(u\) and \(v\) are
the ends of a Hamilton path unless \(\{u,v\}\) is an exceptional pair of
\(\mathsf{Q}_2\).}

These are the pairs that (W1) leaves in the proof of Theorem 1.3 when
\(u\) and \(v\) differ in all three coordinates (Section 6.4).

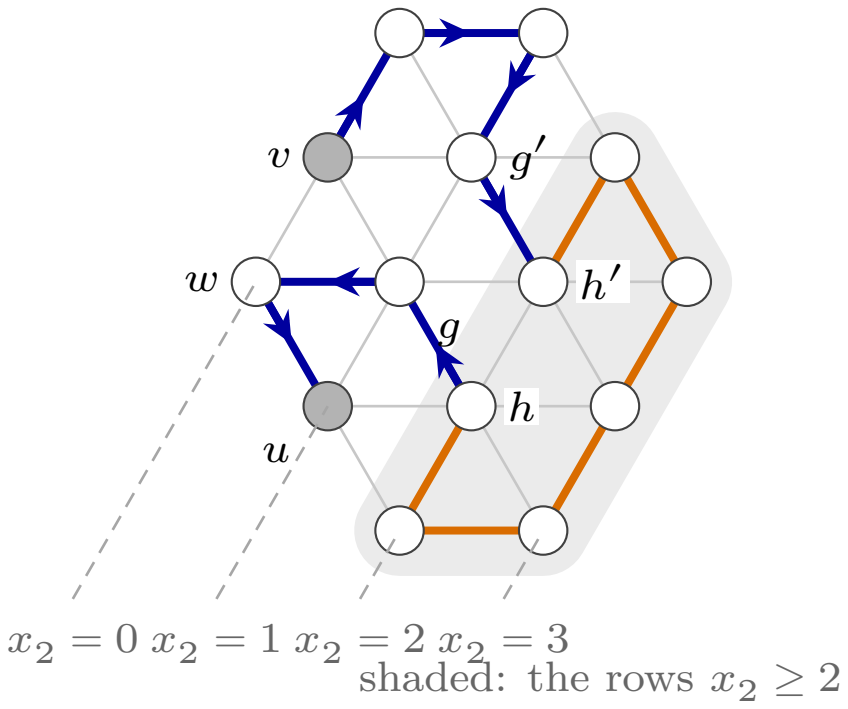
\begin{figure}[!tbp]
\centering
% GENERATED by make_figs_visual.py (common_neighbor). Do not hand-edit.
% The route of Lemma 6.4 (case a_j >= 3) as the v7 text describes it, verified.
\begin{tikzpicture}[x=0.95cm,y=0.95cm,
  ghost/.style={black!22,line width=0.5pt},
  pth/.style={blue!62!black,line width=1.5pt},
  brk/.style={orange!85!black,line width=1.5pt},
  hot/.style={red!75!black,line width=2.0pt},
  hotdash/.style={red!75!black,line width=1.3pt,densely dashed},
  region/.style={fill=black!8,draw=black!8,line width=6mm,line join=round,line cap=round},
  vtx/.style={circle,draw=black!75,fill=white,minimum size=3.2mm,inner sep=0pt},
  endv/.style={vtx,fill=black!30},
  lab/.style={font=\scriptsize},
  rowlab/.style={font=\scriptsize,text=black!60,anchor=west},
  panellabel/.style={font=\scriptsize,align=center},
  rowtag/.style={font=\scriptsize,text=black!60},
]
\filldraw[region] (1.000,0.000) -- (2.000,0.000) -- (3.000,1.732) -- (2.500,2.598) -- cycle;
\draw[ghost] (1.000,0.000) -- (2.000,0.000);
\draw[ghost] (1.000,0.000) -- (0.500,0.866);
\draw[ghost] (1.000,0.000) -- (1.500,0.866);
\draw[ghost] (2.000,0.000) -- (1.500,0.866);
\draw[ghost] (2.000,0.000) -- (2.500,0.866);
\draw[ghost] (0.500,0.866) -- (1.500,0.866);
\draw[ghost] (0.500,0.866) -- (0.000,1.732);
\draw[ghost] (0.500,0.866) -- (1.000,1.732);
\draw[ghost] (1.500,0.866) -- (2.500,0.866);
\draw[ghost] (1.500,0.866) -- (1.000,1.732);
\draw[ghost] (1.500,0.866) -- (2.000,1.732);
\draw[ghost] (2.500,0.866) -- (2.000,1.732);
\draw[ghost] (2.500,0.866) -- (3.000,1.732);
\draw[ghost] (0.000,1.732) -- (1.000,1.732);
\draw[ghost] (0.000,1.732) -- (0.500,2.598);
\draw[ghost] (1.000,1.732) -- (2.000,1.732);
\draw[ghost] (1.000,1.732) -- (0.500,2.598);
\draw[ghost] (1.000,1.732) -- (1.500,2.598);
\draw[ghost] (2.000,1.732) -- (3.000,1.732);
\draw[ghost] (2.000,1.732) -- (1.500,2.598);
\draw[ghost] (2.000,1.732) -- (2.500,2.598);
\draw[ghost] (3.000,1.732) -- (2.500,2.598);
\draw[ghost] (0.500,2.598) -- (1.500,2.598);
\draw[ghost] (0.500,2.598) -- (1.000,3.464);
\draw[ghost] (1.500,2.598) -- (2.500,2.598);
\draw[ghost] (1.500,2.598) -- (1.000,3.464);
\draw[ghost] (1.500,2.598) -- (2.000,3.464);
\draw[ghost] (2.500,2.598) -- (2.000,3.464);
\draw[ghost] (1.000,3.464) -- (2.000,3.464);
\draw[pth] (0.500,2.598) -- (1.000,3.464);
\draw[pth,-{Stealth[length=2.1mm,width=1.9mm]}] (0.500,2.598) -- (0.750,3.031);
\draw[pth] (1.000,3.464) -- (2.000,3.464);
\draw[pth,-{Stealth[length=2.1mm,width=1.9mm]}] (1.000,3.464) -- (1.500,3.464);
\draw[pth] (2.000,3.464) -- (1.500,2.598);
\draw[pth,-{Stealth[length=2.1mm,width=1.9mm]}] (2.000,3.464) -- (1.750,3.031);
\draw[pth] (1.500,2.598) -- (2.000,1.732);
\draw[pth,-{Stealth[length=2.1mm,width=1.9mm]}] (1.500,2.598) -- (1.750,2.165);
\draw[brk] (2.000,1.732) -- (2.500,2.598);
\draw[brk] (2.500,2.598) -- (3.000,1.732);
\draw[brk] (3.000,1.732) -- (2.500,0.866);
\draw[brk] (2.500,0.866) -- (2.000,0.000);
\draw[brk] (2.000,0.000) -- (1.000,0.000);
\draw[brk] (1.000,0.000) -- (1.500,0.866);
\draw[pth] (1.500,0.866) -- (1.000,1.732);
\draw[pth,-{Stealth[length=2.1mm,width=1.9mm]}] (1.500,0.866) -- (1.250,1.299);
\draw[pth] (1.000,1.732) -- (0.000,1.732);
\draw[pth,-{Stealth[length=2.1mm,width=1.9mm]}] (1.000,1.732) -- (0.500,1.732);
\draw[pth] (0.000,1.732) -- (0.500,0.866);
\draw[pth,-{Stealth[length=2.1mm,width=1.9mm]}] (0.000,1.732) -- (0.250,1.299);
\node[vtx] at (1.000,0.000) {};
\node[vtx] at (2.000,0.000) {};
\node[endv] at (0.500,0.866) {};
\node[vtx] at (1.500,0.866) {};
\node[vtx] at (2.500,0.866) {};
\node[vtx] at (0.000,1.732) {};
\node[vtx] at (1.000,1.732) {};
\node[vtx] at (2.000,1.732) {};
\node[vtx] at (3.000,1.732) {};
\node[endv] at (0.500,2.598) {};
\node[vtx] at (1.500,2.598) {};
\node[vtx] at (2.500,2.598) {};
\node[vtx] at (1.000,3.464) {};
\node[vtx] at (2.000,3.464) {};
\node[lab,below left=1.1mm] at (0.500,0.866) {$u$};
\node[lab,left=1.1mm] at (0.500,2.598) {$v$};
\node[lab,left=1.1mm] at (0.000,1.732) {$w$};
\node[lab,below right=1.1mm] at (1.000,1.732) {$g$};
\node[lab,right=1.1mm] at (1.500,2.598) {$g'$};
\node[lab,fill=white,inner sep=0.6pt,right=2.1mm] at (2.000,1.732) {$h'$};
\node[lab,fill=white,inner sep=0.6pt,right=2.1mm] at (1.500,0.866) {$h$};
\draw[black!35,densely dashed,line width=0.5pt] (-1.275,-0.476) -- (0.000,1.732);
\node[rowtag,below=0.3mm] at (-1.275,-0.476) {$x_2=0$};
\draw[black!35,densely dashed,line width=0.5pt] (-0.275,-0.476) -- (0.500,0.866);
\node[rowtag,below=0.3mm] at (-0.275,-0.476) {$x_2=1$};
\draw[black!35,densely dashed,line width=0.5pt] (0.725,-0.476) -- (1.000,0.000);
\node[rowtag,below=0.3mm] at (0.725,-0.476) {$x_2=2$};
\draw[black!35,densely dashed,line width=0.5pt] (1.725,-0.476) -- (2.000,0.000);
\node[rowtag,below=0.3mm] at (1.725,-0.476) {$x_2=3$};
\node[font=\scriptsize,text=black!60] at (2.400,-1.050) {shaded: the rows $x_2\ge2$};
\end{tikzpicture}
\caption{Lemma 6.4 for $a_j\ge3$, in $\Gamma((4,3,3),5)$ with the view $(1,2,3)$ and $t=1$, so that $u=(1,1,3)$, $v=(3,0,2)$ and $w=(2,0,3)$. The proof uses the view with row coordinate $2$ and column coordinate $1$, whose rows are the slanted lines $x_2=0$, $x_2=1$ and so on, and the arrows follow the path. It runs from $v$ along the row $x_2=0$, crosses by the end rung, comes back along the row $x_2=1$ to $g'=311$, moves to $h'=221$, covers the shaded rows $x_2\ge2$ by a path from Lemma 3.2 (orange) from $h'$ to $h=122$, and ends with $g=212$, $w$ and $u$.}
\label{fig:common-neighbor}
\end{figure}

\emph{Proof.} Here \(s=t+1+a_k\). All triples in this proof stay in the
order \((i,j,k)\) of the statement. We use the view with row coordinate
\(j\) and column coordinate \(i\), whose rows are the sets \(x_j=0\),
\(x_j=1\), and so on, each ordered by \(x_i\). Moving the ball of bin
\(j\) of \(u\) into bin \(i\) gives a vertex \(w\), and moving a ball
from bin \(k\) to bin \(i\) carries \(w\) to \(v\). So \(w=(t+1,0,a_k)\)
is a common neighbor of \(u\) and \(v\). Bin \(k\) is the third
coordinate of this view as well, so by Section 2.1 a vertex with bin
\(k\) full is the first vertex of its row. So the row \(x_j=0\) begins
with \(w\) and \(v\), and the row \(x_j=1\) begins with \(u\) and two
more vertices \(g\) and \(g'\), which have \(t+1\) and \(t+2\) balls in
bin \(i\). They exist because \(a_k\ge2\) and because bin \(i\) holds
\(t+2\) balls in \(v\). In coordinates, \(g=(t+1,1,a_k-1)\) and
\(g'=(t+2,1,a_k-2)\).

\emph{Let \(a_j\ge3\).} Figure \ref{fig:common-neighbor} shows the route
on an example. It starts at \(v\), runs along the row \(x_j=0\) away
from \(w\) to its last vertex, takes the end rung to the last vertex of
the row \(x_j=1\), and runs back along that row to \(g'\); either run
may be a single vertex. Moving a ball from bin \(i\) to bin \(j\)
carries \(g'\) and \(g\) into the row \(x_j=2\), to \[
 h'=(t+1,2,a_k-2)\quad\hbox{and}\quad h=(t,2,a_k-1).
\] From \(g'\) the route moves to \(h'\), covers all of the rows
\(x_j\ge2\) by a Hamilton path from \(h'\) to \(h\), moves back to
\(g\), moves the ball of bin \(j\) of \(g\) into bin \(k\) to reach
\(w\), and ends at \(u\). The Hamilton path from \(h'\) to \(h\) is
given by Lemma 6.1 in this view, since \(h'\) and \(h\) are distinct
vertices of the row \(x_j=2\) and \(2<a_j\).

\emph{Let \(a_j=2\) and \(a_k\ge3\).} The complement map followed by
exchanging \(j\) and \(k\) carries \(v\) to \((t^*,1,a_j)\) and \(u\) to
\((t^*+2,0,a_j-1)\), where \(t^*=a_i-t-2\), in a graph with the
capacities \(a_j\) and \(a_k\) exchanged. This is the case already done.

\emph{Let \(a_j=a_k=2\).} Then \(s=t+3\le a_j+a_k=4\). If \(t=0\), then
\(u\) and \(w\) are the only vertices with \(x_k=2\). The path is \(u\),
\(w\), followed by a Hamilton path from \(g\) to \(v\) of the subgraph
\(x_k\le1\), which Lemma 3.2 gives: this subgraph contains \(g\), \(v\)
and \((2,1,0)\), so Lemma 3.1 applies, and \(g\) and \(v\) lie in its
last row \(x_k=1\). If \(t=1\), then \(s=4\) and \(a_i\in\{3,4\}\). For
\(a_i=3\) the map of the previous paragraph gives \(t^*=0\) and keeps
\(a_j=a_k=2\), which is the case \(t=0\). For \(a_i=4\) the pair is
\(\{(1,1,2),(3,0,1)\}\). In the order \((j,k,i)\) the capacities are
\((2,2,4)\) and the pair is \(\{121,013\}\), the first exceptional pair
of \(\mathsf{Q}_2\) in Table 1. \(\blacksquare\)

\hypertarget{proof-of-theorem-1.3}{%
\subsection{6.4. Proof of Theorem 1.3}\label{proof-of-theorem-1.3}}

Theorem 1.3 says that, with three bins and a proper sum, two distinct
vertices are the ends of a Hamilton path if and only if they do not form
a blocked pair, that is, a corridor pair or an exceptional pair. We now
combine the lemmas to prove it. If some capacity is one, the graph is a
strip, and Lemma 2.9 applies. Otherwise two vertices of an extreme row
are joined by Lemma 3.2, and the two ends of an internal row by Lemma
6.3. For every other pair we choose a view in which Lemma 6.2 applies.
If (W1) holds in that view, Lemma 6.4 gives the path, and if (W2) holds,
we change the view.

\textbf{Proof of Theorem 1.3.} A blocked pair is not the pair of ends of
a Hamilton path, by Propositions 5.1 and 5.2. For the converse let
\(\{u,v\}\) be a pair of distinct vertices that is not blocked. Active
normalization is a standard isomorphism, so by Lemma 2.7 we may assume
that \(G\) is actively normalized.

\emph{Some capacity is one.} Let \(a_i=1\). The two rows \(R_0\) and
\(R_1\) of this view are the whole graph, which is therefore a strip. By
Lemma 2.9, \(u\) and \(v\) are the ends of a Hamilton path unless they
are consecutive terms of the strip with at least one term before them
and at least one after them. Suppose that this happens. Each step along
the strip either moves a ball from bin \(k\) into bin \(i\) or moves one
from bin \(i\) into bin \(j\), so along the strip \(x_j\) never
decreases and \(x_k\) never increases. The step between \(u\) and \(v\)
leaves one of these two coordinates unchanged; call it \(x_l\). Every
vertex has \(x_i=0\) or \(x_i=1\), so at most two vertices share a value
of \(x_l\), and \(u\) and \(v\) form a row of the view with row
coordinate \(l\). No third vertex shares this value of \(x_l\), and
\(x_l\) is monotone along the strip, so the terms just before and just
after \(u\) and \(v\) lie on opposite sides of it. So this row is
internal, and \(\{u,v\}\) is a corridor pair, which is excluded.

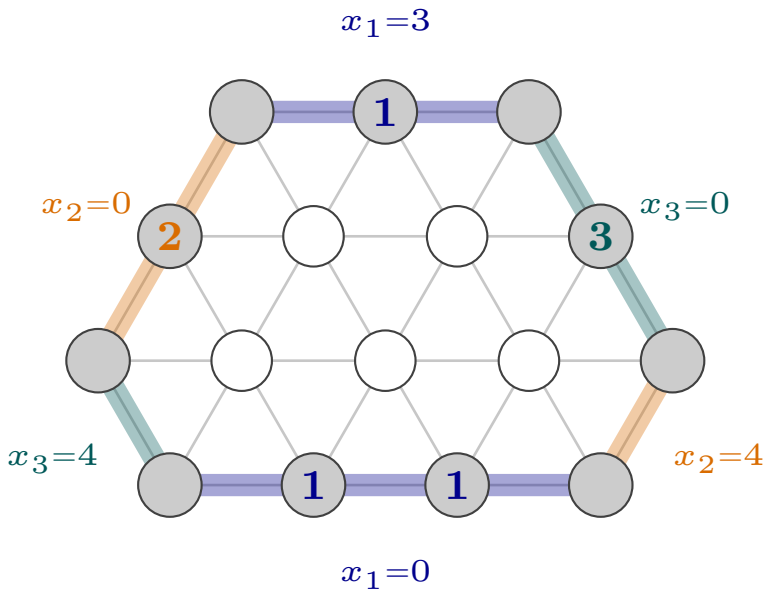
\begin{figure}[htbp]
\centering
% GENERATED by make_fig_spoil.py. Do not hand-edit.
% Boundary vertices and spoiled coordinates; the facts of Section 6.4 checked.
\begin{tikzpicture}[x=0.95cm,y=0.95cm,
  ghost/.style={black!22,line width=0.5pt},
  pth/.style={blue!62!black,line width=1.5pt},
  brk/.style={orange!85!black,line width=1.5pt},
  hot/.style={red!75!black,line width=2.0pt},
  hotdash/.style={red!75!black,line width=1.3pt,densely dashed},
  region/.style={fill=black!8,draw=black!8,line width=6mm,line join=round,line cap=round},
  vtx/.style={circle,draw=black!75,fill=white,minimum size=3.2mm,inner sep=0pt},
  endv/.style={vtx,fill=black!30},
  lab/.style={font=\scriptsize},
  rowlab/.style={font=\scriptsize,text=black!60,anchor=west},
  panellabel/.style={font=\scriptsize,align=center},
  side/.style={line width=4.2pt,line cap=round,opacity=0.35},
  bv/.style={circle,draw=black!75,fill=black!20,minimum size=4.2mm,inner sep=0pt,font=\scriptsize},
  iv/.style={circle,draw=black!75,fill=white,minimum size=4.0mm,inner sep=0pt},
]
\draw[ghost] (0.500,0.000) -- (1.500,0.000);
\draw[ghost] (0.500,0.000) -- (0.000,0.866);
\draw[ghost] (0.500,0.000) -- (1.000,0.866);
\draw[ghost] (1.500,0.000) -- (2.500,0.000);
\draw[ghost] (1.500,0.000) -- (1.000,0.866);
\draw[ghost] (1.500,0.000) -- (2.000,0.866);
\draw[ghost] (2.500,0.000) -- (3.500,0.000);
\draw[ghost] (2.500,0.000) -- (2.000,0.866);
\draw[ghost] (2.500,0.000) -- (3.000,0.866);
\draw[ghost] (3.500,0.000) -- (3.000,0.866);
\draw[ghost] (3.500,0.000) -- (4.000,0.866);
\draw[ghost] (0.000,0.866) -- (1.000,0.866);
\draw[ghost] (0.000,0.866) -- (0.500,1.732);
\draw[ghost] (1.000,0.866) -- (2.000,0.866);
\draw[ghost] (1.000,0.866) -- (0.500,1.732);
\draw[ghost] (1.000,0.866) -- (1.500,1.732);
\draw[ghost] (2.000,0.866) -- (3.000,0.866);
\draw[ghost] (2.000,0.866) -- (1.500,1.732);
\draw[ghost] (2.000,0.866) -- (2.500,1.732);
\draw[ghost] (3.000,0.866) -- (4.000,0.866);
\draw[ghost] (3.000,0.866) -- (2.500,1.732);
\draw[ghost] (3.000,0.866) -- (3.500,1.732);
\draw[ghost] (4.000,0.866) -- (3.500,1.732);
\draw[ghost] (0.500,1.732) -- (1.500,1.732);
\draw[ghost] (0.500,1.732) -- (1.000,2.598);
\draw[ghost] (1.500,1.732) -- (2.500,1.732);
\draw[ghost] (1.500,1.732) -- (1.000,2.598);
\draw[ghost] (1.500,1.732) -- (2.000,2.598);
\draw[ghost] (2.500,1.732) -- (3.500,1.732);
\draw[ghost] (2.500,1.732) -- (2.000,2.598);
\draw[ghost] (2.500,1.732) -- (3.000,2.598);
\draw[ghost] (3.500,1.732) -- (3.000,2.598);
\draw[ghost] (1.000,2.598) -- (2.000,2.598);
\draw[ghost] (2.000,2.598) -- (3.000,2.598);
\draw[side,draw=blue!55!black] (0.500,0.000) -- (3.500,0.000);
\node[font=\tiny,text=blue!55!black] at (2.000,-0.620) {$x_1{=}0$};
\draw[side,draw=blue!55!black] (1.000,2.598) -- (3.000,2.598);
\node[font=\tiny,text=blue!55!black] at (2.000,3.218) {$x_1{=}3$};
\draw[side,draw=orange!85!black] (0.000,0.866) -- (1.000,2.598);
\node[font=\tiny,text=orange!85!black] at (-0.083,1.942) {$x_2{=}0$};
\draw[side,draw=orange!85!black] (3.500,0.000) -- (4.000,0.866);
\node[font=\tiny,text=orange!85!black] at (4.319,0.187) {$x_2{=}4$};
\draw[side,draw=teal!70!black] (4.000,0.866) -- (3.000,2.598);
\node[font=\tiny,text=teal!70!black] at (4.083,1.942) {$x_3{=}0$};
\draw[side,draw=teal!70!black] (0.500,0.000) -- (0.000,0.866);
\node[font=\tiny,text=teal!70!black] at (-0.319,0.187) {$x_3{=}4$};
\node[bv] at (0.500,0.000) {};
\node[bv,text=blue!55!black] at (1.500,0.000) {\textbf{1}};
\node[bv,text=blue!55!black] at (2.500,0.000) {\textbf{1}};
\node[bv] at (3.500,0.000) {};
\node[bv] at (0.000,0.866) {};
\node[iv] at (1.000,0.866) {};
\node[iv] at (2.000,0.866) {};
\node[iv] at (3.000,0.866) {};
\node[bv] at (4.000,0.866) {};
\node[bv,text=orange!85!black] at (0.500,1.732) {\textbf{2}};
\node[iv] at (1.500,1.732) {};
\node[iv] at (2.500,1.732) {};
\node[bv,text=teal!70!black] at (3.500,1.732) {\textbf{3}};
\node[bv] at (1.000,2.598) {};
\node[bv,text=blue!55!black] at (2.000,2.598) {\textbf{1}};
\node[bv] at (3.000,2.598) {};
\end{tikzpicture}
\caption{Vertices on the boundary and the coordinates they spoil, in $\Gamma((3,4,4),5)$. The shaded vertices are on the boundary. The six sides of the drawing are the extreme rows, two for each row coordinate, labeled by their equations and colored by their row coordinate. A vertex labeled $i$ is an inner vertex of an extreme row with row coordinate $i$, so it spoils coordinate $i$. Each vertex spoils at most one coordinate. The six unlabeled shaded vertices each lie in two extreme rows and spoil no coordinate, and the white vertices, which are not on the boundary, spoil none.}
\label{fig:spoil}
\end{figure}

\emph{Every capacity is at least two.} If \(u\) and \(v\) lie in a
common extreme row of some view, Lemma 3.2 gives the path. Suppose that
they do not. A vertex is \emph{on the boundary} if some coordinate
equals \(0\) or its capacity. The first and the last vertex of every row
are on the boundary, since each has a bin that is empty or full (Section
2.1). A vertex on the boundary that lies in an internal row is an end of
that row: its row coordinate lies strictly between \(0\) and its
capacity, because the presentation is actively normalized, so its
coordinate \(x_j\) or \(x_k\) takes its least or greatest value in the
row. A vertex \emph{spoils} the coordinate \(i\) if it is an inner
vertex of an extreme row of the view with row coordinate \(i\). Such a
vertex has \(0<x_j<a_j\) and \(0<x_k<a_k\), so it spoils no other
coordinate, and a vertex that is not on the boundary spoils none. Figure
\ref{fig:spoil} marks both on an example.

\emph{Case 1: \(u\) and \(v\) agree in a coordinate \(i\).} Then they
differ in the other two, and they lie in a row \(R_t\) of the view with
row coordinate \(i\), which is internal. If both are on the boundary,
they are the two ends of \(R_t\), and Lemma 6.3 applies. Otherwise one
of them, say \(u\), is not on the boundary, and so lies in no extreme
row. Choose a coordinate other than \(i\) that \(v\) does not spoil, and
apply Lemma 6.2 to the view with that row coordinate, taking the two
vertices in the order of their rows. Neither (W1) nor (W2) holds, since
both need two ends of rows and \(u\) is not an end of a row, so \(u\)
and \(v\) are the ends of a Hamilton path.

\emph{Case 2: \(u\) and \(v\) differ in all three coordinates.} Some
coordinate is spoiled by neither of them, and we apply Lemma 6.2 to the
view with that row coordinate. It gives the path unless (W1) or (W2)
holds.

Let (W1) hold, with \(u\in R_t\) and \(v\in R_{t+2}\); after exchanging
\(j\) and \(k\), both are first vertices of their rows. By (2.7), the
first vertex of each row has one ball fewer in bin \(j\) than the first
vertex of the row before, until bin \(j\) is empty, and from then on bin
\(j\) stays empty. Each step up adds one ball to bin \(i\). If the first
vertices lose no ball from bin \(j\) between \(R_t\) and \(R_{t+2}\),
then \(u\) and \(v\) agree in \(x_j\), and if they lose two, then \(u\)
and \(v\) agree in \(x_k\). So they lose exactly one. A step without a
loss happens only once bin \(j\) is empty, and no loss follows it, so
the single loss comes at the first step: \(u\) has one ball in bin \(j\)
and \(v\) has none. A first vertex with a ball in bin \(j\) has bin
\(k\) full. Hence \(u=(t,1,a_k)\) and \(v=(t+2,0,a_k-1)\), and Lemma 6.4
applies.

Let (W2) hold; after the symmetries and renaming, \(a_j=s\),
\(u=(0,s-a_k,a_k)\) and \(v=(1,s-1,0)\). Take \(j\) as the row
coordinate and \(i\) as the column coordinate. Figure \ref{fig:w2} shows
an example. Then \(u_j<v_j\), \(u\) is the first vertex of its row
because \(u_i=0\), and \(v\) is the last vertex of its row because
\(v_k=0\). So Lemma 6.2 applies to this view. Since \(u\) is a first
vertex and \(v\) a last vertex, they are both first or both last
vertices only if one of the two rows has a single vertex, so (W1) does
not hold. If (W2) holds for this view too, then \(v_j-u_j=1\); since
\(v_j-u_j=(s-1)-(s-a_k)=a_k-1\), this means \(a_k=2\), and one of the
two rows is extreme. As \(v_j=s-1\) is neither \(0\) nor \(a_j=s\), the
extreme row is that of \(u\), so \(u_j=s-a_k=0\). Then \(s=2\), every
capacity is two, and \(\{u,v\}=\{(0,0,2),(1,1,0)\}\) is an exceptional
pair of \(\mathsf{T}_2\). In all other cases \(u\) and \(v\) are the
ends of a Hamilton path. \(\blacksquare\)

Up to the symmetries and the order of the coordinates, the pairs that
the proof cannot join are the corridor pairs, the pairs of
\(\mathsf{T}_3^-\) and \(\mathsf{T}_3\) in Lemma 6.3(b), the pair of
\(\mathsf{Q}_2\) in Lemma 6.4 and the pair of \(\mathsf{T}_2\) in the
last step. Theorem 1.3 also shows that nothing is lost by allowing only
the maps of Definition 2.5.

\textbf{Corollary 6.5 (exceptional pairs up to isomorphism).} \emph{A
pair of vertices of a proper three-bin graph \(G\) is an exceptional
pair if and only if some graph isomorphism from \(G\) onto one of the
four graphs of Table 1 carries it to one of the pairs listed there. In
particular, \(G\) is an exceptional graph if and only if it is
isomorphic to one of those four graphs.}

\emph{Proof.} The maps of Definition 2.5 are graph isomorphisms, which
gives one direction. Conversely, let \(\varphi\) be a graph isomorphism
from \(G\) onto a graph of Table 1 that carries the pair \(\{u,v\}\) to
a listed pair. The listed pair is not the pair of ends of a Hamilton
path, by Proposition 5.2, and its two vertices are not adjacent, by
Lemma 2.8. Since \(\varphi\) is a graph isomorphism, the same holds for
\(\{u,v\}\). The two vertices of a corridor pair are adjacent, so
\(\{u,v\}\) is not a corridor pair, and by Theorem 1.3 it is an
exceptional pair. For the last sentence, apply this to the preimage of a
listed pair; every graph of Table 1 has one. \(\blacksquare\)

\hypertarget{part-iii.-consequences-computation-and-questions}{%
\section{Part III. Consequences, computation and
questions}\label{part-iii.-consequences-computation-and-questions}}

\hypertarget{consequences}{%
\section{7. Consequences}\label{consequences}}

Theorems 1.2 and 1.3 say which pairs of vertices are the ends of a
Hamilton path. This section draws their consequences for the whole
graph: when it is Hamilton-connected, which of its edges lie on a
Hamilton cycle, and which cycle lengths occur. With three bins the
answers are different descriptions of one phenomenon, the corridor pair:
by row lengths (Corollary 7.1), by an inequality in the capacities and
the sum (Corollary 7.2), by pairs that disconnect the graph (Theorem
7.3), by connectivity and the minimum degree (Corollary 7.4), and by the
edges that lie on no Hamilton cycle (Corollary 7.7). Corollaries 7.5 and
7.6 apply the theorems to two families of graphs from the Gray-code
literature. The proof of Theorem 1.4 in Section 7.3 does not use Theorem
1.3.

\hypertarget{hamilton-connectedness}{%
\subsection{7.1. Hamilton-connectedness}\label{hamilton-connectedness}}

\textbf{Corollary 7.1 (row lengths).} \emph{Let \(\Gamma(a,s)\) be a
proper three-bin graph. It is Hamilton-connected if and only if no view
has an internal row of length two, that is,}

\[
 L_t\neq 2 \quad\hbox{for every view and every }t\hbox{ with }t_0<t<t_1.
 \tag{7.1}
\]

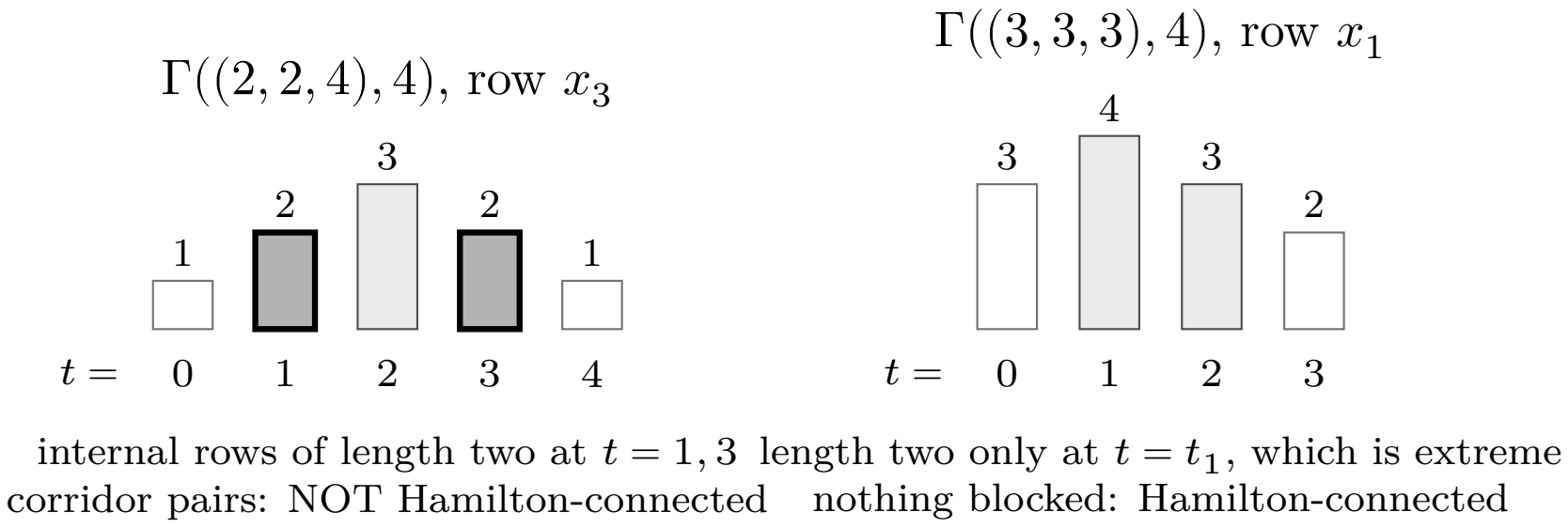
\begin{figure}[htbp]
\centering
% GENERATED by make_fig_row_profile.py — do not edit by hand.
\begin{tikzpicture}[
  rpbar/.style={draw=black!70,fill=black!8},
  rpbad/.style={draw=black,very thick,fill=black!30},
  rpend/.style={draw=black!55,fill=white},
  rplb/.style={font=\scriptsize},
  rpttl/.style={font=\small},
  rpvd/.style={font=\scriptsize,align=center}]
\draw[rpend] (0.000,0) rectangle (0.420,0.340);
\node[rplb] at (0.210,0.540) {1};
\node[rplb,anchor=north] at (0.210,-0.08) {$0$};
\draw[rpbad] (0.720,0) rectangle (1.140,0.680);
\node[rplb] at (0.930,0.880) {2};
\node[rplb,anchor=north] at (0.930,-0.08) {$1$};
\draw[rpbar] (1.440,0) rectangle (1.860,1.020);
\node[rplb] at (1.650,1.220) {3};
\node[rplb,anchor=north] at (1.650,-0.08) {$2$};
\draw[rpbad] (2.160,0) rectangle (2.580,0.680);
\node[rplb] at (2.370,0.880) {2};
\node[rplb,anchor=north] at (2.370,-0.08) {$3$};
\draw[rpend] (2.880,0) rectangle (3.300,0.340);
\node[rplb] at (3.090,0.540) {1};
\node[rplb,anchor=north] at (3.090,-0.08) {$4$};
\node[rplb,anchor=north] at (-0.450,-0.08) {$t=$};
\node[rpttl] at (1.650,1.740) {$\Gamma((2,2,4),4)$, row $x_3$};
\node[rpvd,anchor=north] at (1.650,-0.62) {internal rows of length two at $t=1,3$\\ corridor pairs: NOT Hamilton-connected};
\draw[rpend] (5.800,0) rectangle (6.220,1.020);
\node[rplb] at (6.010,1.220) {3};
\node[rplb,anchor=north] at (6.010,-0.08) {$0$};
\draw[rpbar] (6.520,0) rectangle (6.940,1.360);
\node[rplb] at (6.730,1.560) {4};
\node[rplb,anchor=north] at (6.730,-0.08) {$1$};
\draw[rpbar] (7.240,0) rectangle (7.660,1.020);
\node[rplb] at (7.450,1.220) {3};
\node[rplb,anchor=north] at (7.450,-0.08) {$2$};
\draw[rpend] (7.960,0) rectangle (8.380,0.680);
\node[rplb] at (8.170,0.880) {2};
\node[rplb,anchor=north] at (8.170,-0.08) {$3$};
\node[rplb,anchor=north] at (5.350,-0.08) {$t=$};
\node[rpttl] at (7.090,2.080) {$\Gamma((3,3,3),4)$, row $x_1$};
\node[rpvd,anchor=north] at (7.090,-0.62) {length two only at $t=t_1$, which is extreme\\ nothing blocked: Hamilton-connected};
\end{tikzpicture}
\caption{Two profiles and condition (7.1). Each bar is a row, and its height is the length
$L_t$. On the left, $\Gamma((2,2,4),4)$ with row coordinate $x_3$: two internal rows have length
two, each is a corridor pair, and the graph is not Hamilton-connected. On the right,
$\Gamma((3,3,3),4)$: the only row of length two is the extreme row at $t=t_1$, which is not a
corridor pair. Its capacities are equal, so the three row coordinates give the same profile, and
(7.1) holds in every view. Condition (7.1) ranges over all row coordinates, but the proof of
Corollary 7.2 shows that any failure appears in a view whose row coordinate has the largest
capacity.}
\label{fig:row-profile}
\end{figure}

In terms of balls, (7.1) says that when the number of balls in one bin
is neither the least nor the greatest possible, there are never exactly
two ways to distribute the remaining balls over the other two bins.
Figure \ref{fig:row-profile} shows a profile that violates (7.1) and one
that satisfies it.

\emph{Proof.} By Theorem 1.3 the graph is Hamilton-connected if and only
if it has no blocked pair. By Definition 2.4, a corridor pair is an
internal row of length two, so the graph has a corridor pair if and only
if (7.1) fails. It remains to show that a graph with an exceptional pair
also violates (7.1). Such a graph is an exceptional graph, so it is
isomorphic to one of the four graphs of Table 1. Each of those has at
least six vertices and has a corner, a vertex of degree two: \(200\) in
\(\mathsf{T}_2\), \(004\) in \(\mathsf{Q}_2\), and \(003\) in
\(\mathsf{T}_3^-\) and \(\mathsf{T}_3\). Deleting the two neighbors of a
corner isolates it, so deleting them disconnects the graph. This
property of the graph does not depend on the presentation, so two
vertices of \(\Gamma(a,s)\) also disconnect it. By Proposition 5.3 they
form a corridor pair, so (7.1) fails. \(\blacksquare\)

Large graphs can fail (7.1): \(\Gamma((9,9,9),18)\) has 55 vertices, and
in every view \(t_0=0\), \(t_1=9\) and the profile is
\((1,2,\ldots,10)\), so the internal row \(R_1\) has length two and the
graph is not Hamilton-connected.

Condition (7.1) reduces to one inequality in the capacities and the sum.

\textbf{Corollary 7.2 (numerical criterion).} \emph{Let \(\Gamma(a,s)\)
be a proper three-bin graph. Then \(\Gamma(a,s)\) is Hamilton-connected
if and only if there is only one ball or only one empty place, or no
single bin can hold all of the balls or all of the empty places. In
terms of \(m=\min(s,A-s)\), the condition is}

\[
 m=1\qquad\hbox{or}\qquad m>\max(a_1,a_2,a_3).
 \tag{7.2}
\]

\emph{Proof.} The complement map (2.3) preserves the capacities and
\(m\), so we may assume \(s\le A/2\) and \(m=s\). If \(s=1\) the graph
is \(K_3\), which is Hamilton-connected. Let \(s\ge2\).

Suppose \(s\le a_i\) for some \(i\), and take \(i\) as the row
coordinate. Then \(t_1=s\), and \(t_0\le s-2\) because \(a_j+a_k\ge2\).
A vertex of the row \(R_{s-1}\) has one ball outside bin \(i\), so
\(R_{s-1}=\{(s-1)e_i+e_j,\ (s-1)e_i+e_k\}\). This row is internal and
has length two, so (7.1) fails.

Suppose instead that \(s\) exceeds every capacity, and let \(a_{\max}\)
be the largest capacity. No capacity is one: otherwise
\(A\le 1+2a_{\max}\), and \(s\le A/2\) would give \(s\le a_{\max}\). Fix
a view \((i,j,k)\) and an internal row \(R_t\). By (2.6), \(L_t-1\) is
the least of \(a_j\), \(a_k\), the number \(w\) of balls outside bin
\(i\) and the number \(a_j+a_k-w\) of empty places outside bin \(i\).
Since \(t_0<t<t_1=a_i\), bin \(i\) holds at least one ball and has at
least one empty place. So at least \(s-a_i+1\) balls and at least
\((A-s)-a_i+1\) empty places lie outside bin \(i\), and both numbers are
at least two because \(a_i<s\le A-s\). All four terms are at least two,
so \(L_t\ge3\) and (7.1) holds. Corollary 7.1 finishes both directions.
\(\blacksquare\)

With equal capacities \((n,n,n)\) the proper sums for which the graph is
Hamilton-connected are \(1\), \(3n-1\), and those with \(n<s<2n\).

The next theorem holds for every \(d\ge3\).

\textbf{Theorem 7.3 (pairs that disconnect the graph).} \emph{Let
\(d\ge3\) and \(s\) be proper. Then \(\Gamma(a,s)\) is
Hamilton-connected if and only if no two vertices disconnect it.}

\emph{Proof.} If deleting \(u\) and \(v\) disconnects the graph, then
\(u\) and \(v\) are not the ends of a Hamilton path, since deleting the
two ends of a Hamilton path leaves a path through every other vertex,
which is connected. Conversely, suppose that no two vertices disconnect
the graph. When \(d\ge4\) it is Hamilton-connected by Theorem 1.2. When
\(d=3\) it has no corridor pair, since a corridor pair disconnects the
graph (Proposition 5.3), so (7.1) holds and Corollary 7.1 applies.
\(\blacksquare\)

A graph is \emph{3-connected} when it has at least four vertices and
stays connected when any one or two of them are deleted. A proper
three-bin graph contains a triangle (Lemma 2.1), so it has at least four
vertices unless it is \(K_3\).

\textbf{Corollary 7.4 (3-connectedness).} \emph{Let \(\Gamma(a,s)\) be a
proper three-bin graph with at least four vertices, and put
\(m=\min(s,A-s)\). The following are equivalent.}

\begin{itemize}
\tightlist
\item
  \emph{(i) \(\Gamma(a,s)\) is Hamilton-connected.}
\item
  \emph{(ii) \(\Gamma(a,s)\) is 3-connected.}
\item
  \emph{(iii) Every vertex of \(\Gamma(a,s)\) has degree at least
  three.}
\item
  \emph{(iv) \(m>\max(a_1,a_2,a_3)\).}
\end{itemize}

\emph{Proof.} If \(m=1\), then \(s=1\) or \(s=A-1\), and the graph is
\(K_3\) by Lemma 2.1. So \(m\ge2\), and Corollary 7.2 gives the
equivalence of (i) and (iv). We show that (i) implies (ii), (ii) implies
(iii), and (iii) implies (iv).

Suppose (i). By Theorem 7.3 no two vertices disconnect it. No single
vertex disconnects it either (Lemma 2.3), and it has at least four
vertices, so it is 3-connected.

Suppose (ii). If a vertex had degree at most two, deleting its neighbors
would separate it from the remaining vertices, and at least one vertex
remains. So (iii) holds.

Suppose (iv) fails. The complement map preserves degrees, the capacities
and \(m\), so we may assume \(m=s\). Then \(s\le a_i\) for some bin
\(i\), and \(se_i\) is a vertex. Its only nonempty bin is \(i\), so its
only neighbors are \((s-1)e_i+e_j\) and \((s-1)e_i+e_k\), where \(j\)
and \(k\) are the other two bins. It has degree two, and (iii) fails.
\(\blacksquare\)

The graph \(K_3\), which the hypothesis excludes, is Hamilton-connected,
but it fails (ii), (iii) and (iv); the clause \(m=1\) of (7.2) accounts
for it. So a three-bin graph with a proper sum is Hamilton-connected if
and only if it is 3-connected or is \(K_3\).

\emph{Two related families.} We now turn to two families of graphs that
were mentioned in Section 1: the bounded compositions whose sum lies in
an interval, and the permutations with a fixed number of inversions.
Both are bounded-composition graphs in another form, so the theorems of
Section 1 apply to them. We begin with the sums in an interval. For
\(0\le s_1\le s_2\le A\), let \(\Gamma(a;s_1,s_2)\) be the graph on the
bounded compositions \(x\) with \(s_1\le\sum_i x_i\le s_2\), two of them
adjacent when they differ by a unit transfer or by a change of one in a
single coordinate. Vajnovszki and Vernay list its vertices (Vajnovszki
and Vernay 2011).

\textbf{Corollary 7.5 (sums in an interval).} \emph{Let
\(0\le s_1<s_2\le A\). Then \(\Gamma(a;s_1,s_2)\) is isomorphic to
\(\Gamma((a,s_2-s_1),s_2)\), a bounded-composition graph with \(d+1\)
bins and a proper sum. So it is panconnected, and in particular
Hamilton-connected, if \(d\ge3\), and if \(d=2\) it has a Hamilton cycle
and Theorem 1.3 names the pairs of its vertices that are not the ends of
a Hamilton path.}

\emph{Proof.} Append the slack coordinate \(s_2-\sum_i x_i\), which
ranges over \([0,s_2-s_1]\). A unit change in \(x_i\) becomes a transfer
between coordinate \(i\) and the slack, a transfer between two original
coordinates is unchanged, and deleting the slack inverts the map. The
image has sum \(s_2\), which is proper because \(0<s_2\) and
\(s_2<A+s_2-s_1\). Theorems 1.1, 1.2 and 1.3 give the rest.
\(\blacksquare\)

The \emph{inversion table} of a permutation of \(\{1,\ldots,n\}\) has as
its \(j\)-th entry the number of values smaller than \(j\) that follow
\(j\) in the permutation. This entry lies between \(0\) and \(j-1\), the
entries add up to the number of inversions, and every such vector is the
inversion table of exactly one permutation. So the permutations with
\(s\) inversions correspond to the bounded compositions of \(s\) with
capacity vector \((0,1,\ldots,n-1)\); the first bin has capacity zero
and is deleted, leaving the capacity vector \((1,\ldots,n-1)\). Walsh
uses this identification to list these permutations, and Effler and
Ruskey generate them in constant amortized time, that is, with a bounded
average amount of work per permutation (Walsh 2000; Effler and Ruskey
2003). A unit transfer is the elementary move on inversion tables: one
entry goes up by one and another goes down by one.

\textbf{Corollary 7.6 (permutations with a fixed number of inversions).}
\emph{Let \(n\ge5\) and \(0<s<\binom{n}{2}\), and let \(P(n,s)\) be the
graph on the permutations of \(\{1,\ldots,n\}\) with exactly \(s\)
inversions, two of them adjacent when their inversion tables differ by
one elementary move. Then \(P(n,s)\) is panconnected; in particular it
is Hamilton-connected and has a Hamilton cycle.}

\emph{Proof.} \(P(n,s)\) is isomorphic to \(\Gamma((1,\ldots,n-1),s)\),
which has \(d=n-1\ge4\) bins and total capacity \(\binom n2\), so \(s\)
is proper and Theorem 1.2 applies. A Hamilton path between adjacent
vertices closes to a Hamilton cycle. \(\blacksquare\)

The hypothesis \(n\ge5\) is needed. For \(n\le3\) the graph \(P(n,s)\)
has at most two vertices, and for \(n=4\) it is the three-bin graph
\(\Gamma((1,2,3),s)\), which is Hamilton-connected for \(s=1\) and
\(s=5\) and not for \(s=2,3,4\), by Corollary 7.2. One pair of ends was
already known, the lexicographically first and last compositions, which
for \(P(n,s)\) are inversion tables, not permutations: Ruskey and
Savage's \emph{extreme} Gray code runs between them whenever the
capacities are non-decreasing (Ruskey and Savage 1996, 496).

\hypertarget{edges-on-hamilton-cycles}{%
\subsection{7.2. Edges on Hamilton
cycles}\label{edges-on-hamilton-cycles}}

Theorems 1.2 and 1.3 also say which edges lie on a Hamilton cycle, which
sharpens Theorem 1.1.

\textbf{Corollary 7.7 (edges on Hamilton cycles).} \emph{Let \(d\ge3\)
and \(s\) be proper. An edge \(uv\) of \(\Gamma(a,s)\) lies on a
Hamilton cycle if and only if \(\{u,v\}\) is not a corridor pair. In
particular every edge lies on a Hamilton cycle when \(d\ge4\), and when
\(d=3\) and (7.2) holds.}

\emph{Proof.} The graph has at least three vertices, so a Hamilton cycle
through \(uv\) is a Hamilton path from \(u\) to \(v\) together with the
edge \(uv\). By Theorems 1.2 and 1.3 such a path exists unless \(d=3\)
and the pair is blocked. An exceptional pair is never adjacent (Lemma
2.8), so an adjacent blocked pair is a corridor pair. When \(d=3\) and
(7.2) holds, the graph is Hamilton-connected by Corollary 7.2, so it has
no corridor pair. \(\blacksquare\)

\hypertarget{paths-and-cycles-of-every-length}{%
\subsection{7.3. Paths and cycles of every
length}\label{paths-and-cycles-of-every-length}}

We prove Theorem 1.5 for three bins, deduce Theorem 1.4, and find the
longest paths between the two vertices of a blocked pair.

With three bins we draw the graph in the plane, with the convention of
the figures of Section 2: the vertex \(x\) goes to the point
\(x_2(1,0)+x_1(1/2,\sqrt3/2)\). This point determines \(x\), because
\(x_3=s-x_1-x_2\). A unit transfer changes \((x_2,x_1)\) by
\(\pm(1,0)\), \(\pm(0,1)\) or \(\pm(1,-1)\), so the six unit transfers
\(e_i-e_j\) are the six steps of the triangular lattice, and neighboring
steps make an angle of \(60^\circ\). The bounds \(0\le x_i\le a_i\) cut
out a convex region. Every lattice point of the region is a vertex, and
two vertices at Euclidean distance one in the plane are adjacent. So a
cycle of \(\Gamma(a,s)\) encloses a union of lattice triangles whose
vertices and edges all belong to \(\Gamma(a,s)\).

A \emph{segment} is a path whose steps are all equal. By convexity, two
vertices on a common line of the lattice are joined by a segment. The
idea of the proof is as follows. If a path is not shortest, some segment
is a shortcut between two of its vertices. Path and segment enclose a
region. For the shortcut with the smallest region, this region is a
\emph{band of height one}: it lies between the line of the segment and
the next parallel line of the lattice, with the segment on one side and
the path on the other. The path around such a strip has exactly one edge
more than the segment, so taking this shortcut shortens the path by one.

\textbf{Lemma 7.8 (shortest paths).} \emph{Let \(\Gamma(a,s)\) have
three bins.}

\begin{enumerate}
\def\labelenumi{\arabic{enumi}.}
\tightlist
\item
  \emph{A segment is the only shortest path between its ends.}
\item
  \emph{If every step of a path is one of two fixed steps at an angle of
  \(60^\circ\), the path is shortest.}
\end{enumerate}

\emph{Proof.} If the steps of a segment are \(e_i-e_j\), each of them
raises \(x_i-x_j\) by two, and every other unit transfer raises it by at
most one. This proves the first statement. Two steps at an angle of
\(60^\circ\) both raise the same coordinate or both lower the same
coordinate. So along the path in the second statement this coordinate
changes by one in every step, always in the same direction, and no unit
transfer changes a coordinate by more than one. \(\blacksquare\)

For vertices \(x\) and \(y\) of a path \(P\) we write \(P[x,y]\) for the
part of \(P\) between them. A \emph{shortcut} of \(P\) is a segment
\(\sigma\) with distinct ends \(x\) and \(y\) on \(P\) and no other
vertex on \(P\), such that \(\sigma\) is not \(P[x,y]\) itself. By Lemma
7.8, \(\sigma\) is shorter than \(P[x,y]\). If \(\sigma\) replaces
\(P[x,y]\) in \(P\), the result is again a path with the same ends.

\textbf{Lemma 7.9 (paths without a shortcut).} \emph{A path without a
shortcut is a shortest path.}

\emph{Proof.} Let \(P\) be a path without a shortcut. If \(P\) turned by
\(120^\circ\) at a vertex, the neighbors of this vertex on \(P\) would
be adjacent, and the edge between them would be a shortcut. A path does
not turn by \(180^\circ\). So \(P\) turns by \(60^\circ\) at most. If
its turns to the left and to the right alternate, \(P\) has at most two
different steps and is shortest by Lemma 7.8.

Suppose that they do not alternate. Then \(P\) makes two turns to the
same side with only straight steps between them. So a part of \(P\),
from a vertex \(w\) to a vertex \(w'\), has the steps
\(f_0,f_1,\ldots,f_1,f_2\) with \(k\ge1\) steps \(f_1\), where
\(f_0+f_2=f_1\). Hence \(w'=w+(k+1)f_1\), and there is a segment from
\(w\) to \(w'\). Walk along it from \(w\), and let \(x\) be the first
vertex of \(P\) that we meet. The segment from \(w\) to \(x\) is not a
part of \(P\): after \(w\) the path takes the step \(f_0\) and not
\(f_1\), and it did not arrive at \(w\) by the step \(-f_1\), because
this would be followed by a turn of \(120^\circ\) at \(w\). So this
segment is a shortcut, a contradiction. \(\blacksquare\)

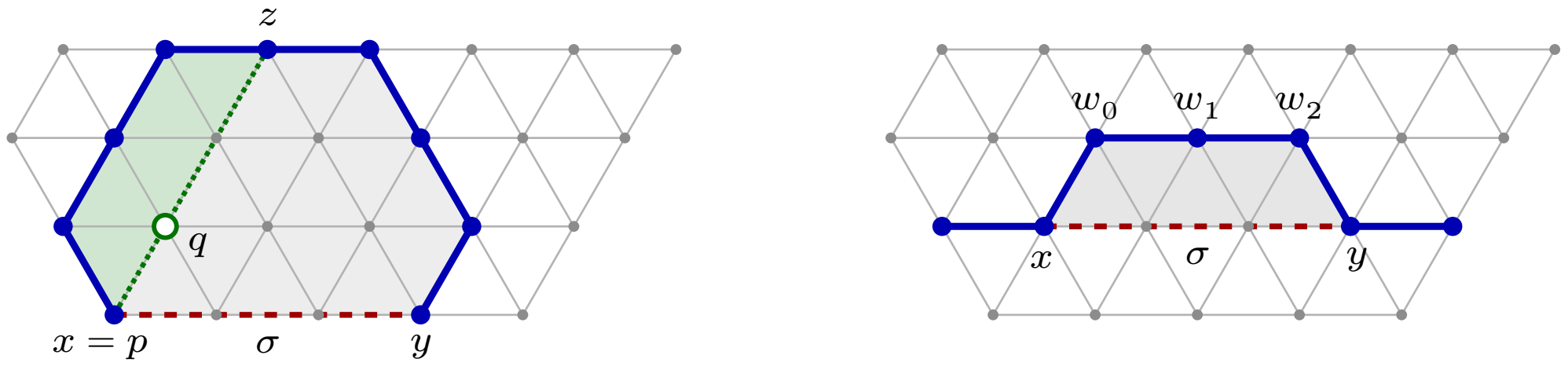
\begin{figure}[tbp]
\centering
% GENERATED by make_figs.py. Do not hand-edit. Paths are checked before emission.
\begin{tikzpicture}[
  graphedge/.style={black!30,line width=0.5pt},
  pathedge/.style={blue!70!black,line width=1.7pt},
  segedge/.style={red!62!black,line width=1.4pt,dashed},
  rayedge/.style={green!45!black,line width=1.2pt,densely dotted},
  vertex/.style={circle,draw=black!78,fill=white,minimum size=6.4mm,inner sep=0.6pt,font=\scriptsize},
  endvertex/.style={vertex,fill=black!14,line width=0.9pt},
  dot/.style={circle,fill=black!45,minimum size=2.6pt,inner sep=0pt},
  pdot/.style={circle,fill=blue!70!black,minimum size=4.6pt,inner sep=0pt},
  qdot/.style={circle,draw=green!45!black,fill=white,line width=1.1pt,minimum size=5.4pt,inner sep=0pt},
  lab/.style={font=\footnotesize},
]
\fill[black!7] (1.720,0.000) -- (1.290,0.745) -- (1.720,1.490) -- (2.150,2.235) -- (3.010,2.235) -- (3.870,2.235) -- (4.300,1.490) -- (4.730,0.745) -- (4.300,0.000) -- (3.440,0.000) -- (2.580,0.000) -- cycle;
\fill[green!45!black!18] (1.720,0.000) -- (1.290,0.745) -- (1.720,1.490) -- (2.150,2.235) -- (3.010,2.235) -- (2.580,1.490) -- (2.150,0.745) -- cycle;
\fill[black!10] (9.550,0.745) -- (9.980,1.490) -- (10.840,1.490) -- (11.700,1.490) -- (12.130,0.745) -- (11.270,0.745) -- (10.410,0.745) -- cycle;
\draw[graphedge] (2.580,0.000) -- (1.720,0.000);
\draw[graphedge] (3.440,0.000) -- (2.580,0.000);
\draw[graphedge] (4.300,0.000) -- (3.440,0.000);
\draw[graphedge] (5.160,0.000) -- (4.300,0.000);
\draw[graphedge] (1.290,0.745) -- (1.720,0.000);
\draw[graphedge] (2.150,0.745) -- (1.720,0.000);
\draw[graphedge] (2.150,0.745) -- (2.580,0.000);
\draw[graphedge] (2.150,0.745) -- (1.290,0.745);
\draw[graphedge] (3.010,0.745) -- (2.580,0.000);
\draw[graphedge] (3.010,0.745) -- (3.440,0.000);
\draw[graphedge] (3.010,0.745) -- (2.150,0.745);
\draw[graphedge] (3.870,0.745) -- (3.440,0.000);
\draw[graphedge] (3.870,0.745) -- (4.300,0.000);
\draw[graphedge] (3.870,0.745) -- (3.010,0.745);
\draw[graphedge] (4.730,0.745) -- (4.300,0.000);
\draw[graphedge] (4.730,0.745) -- (5.160,0.000);
\draw[graphedge] (4.730,0.745) -- (3.870,0.745);
\draw[graphedge] (5.590,0.745) -- (5.160,0.000);
\draw[graphedge] (5.590,0.745) -- (4.730,0.745);
\draw[graphedge] (0.860,1.490) -- (1.290,0.745);
\draw[graphedge] (1.720,1.490) -- (1.290,0.745);
\draw[graphedge] (1.720,1.490) -- (2.150,0.745);
\draw[graphedge] (1.720,1.490) -- (0.860,1.490);
\draw[graphedge] (2.580,1.490) -- (2.150,0.745);
\draw[graphedge] (2.580,1.490) -- (3.010,0.745);
\draw[graphedge] (2.580,1.490) -- (1.720,1.490);
\draw[graphedge] (3.440,1.490) -- (3.010,0.745);
\draw[graphedge] (3.440,1.490) -- (3.870,0.745);
\draw[graphedge] (3.440,1.490) -- (2.580,1.490);
\draw[graphedge] (4.300,1.490) -- (3.870,0.745);
\draw[graphedge] (4.300,1.490) -- (4.730,0.745);
\draw[graphedge] (4.300,1.490) -- (3.440,1.490);
\draw[graphedge] (5.160,1.490) -- (4.730,0.745);
\draw[graphedge] (5.160,1.490) -- (5.590,0.745);
\draw[graphedge] (5.160,1.490) -- (4.300,1.490);
\draw[graphedge] (6.020,1.490) -- (5.590,0.745);
\draw[graphedge] (6.020,1.490) -- (5.160,1.490);
\draw[graphedge] (1.290,2.235) -- (0.860,1.490);
\draw[graphedge] (1.290,2.235) -- (1.720,1.490);
\draw[graphedge] (2.150,2.235) -- (1.720,1.490);
\draw[graphedge] (2.150,2.235) -- (2.580,1.490);
\draw[graphedge] (2.150,2.235) -- (1.290,2.235);
\draw[graphedge] (3.010,2.235) -- (2.580,1.490);
\draw[graphedge] (3.010,2.235) -- (3.440,1.490);
\draw[graphedge] (3.010,2.235) -- (2.150,2.235);
\draw[graphedge] (3.870,2.235) -- (3.440,1.490);
\draw[graphedge] (3.870,2.235) -- (4.300,1.490);
\draw[graphedge] (3.870,2.235) -- (3.010,2.235);
\draw[graphedge] (4.730,2.235) -- (4.300,1.490);
\draw[graphedge] (4.730,2.235) -- (5.160,1.490);
\draw[graphedge] (4.730,2.235) -- (3.870,2.235);
\draw[graphedge] (5.590,2.235) -- (5.160,1.490);
\draw[graphedge] (5.590,2.235) -- (6.020,1.490);
\draw[graphedge] (5.590,2.235) -- (4.730,2.235);
\draw[graphedge] (6.450,2.235) -- (6.020,1.490);
\draw[graphedge] (6.450,2.235) -- (5.590,2.235);
\draw[graphedge] (9.980,0.000) -- (9.120,0.000);
\draw[graphedge] (10.840,0.000) -- (9.980,0.000);
\draw[graphedge] (11.700,0.000) -- (10.840,0.000);
\draw[graphedge] (12.560,0.000) -- (11.700,0.000);
\draw[graphedge] (8.690,0.745) -- (9.120,0.000);
\draw[graphedge] (9.550,0.745) -- (9.120,0.000);
\draw[graphedge] (9.550,0.745) -- (9.980,0.000);
\draw[graphedge] (9.550,0.745) -- (8.690,0.745);
\draw[graphedge] (10.410,0.745) -- (9.980,0.000);
\draw[graphedge] (10.410,0.745) -- (10.840,0.000);
\draw[graphedge] (10.410,0.745) -- (9.550,0.745);
\draw[graphedge] (11.270,0.745) -- (10.840,0.000);
\draw[graphedge] (11.270,0.745) -- (11.700,0.000);
\draw[graphedge] (11.270,0.745) -- (10.410,0.745);
\draw[graphedge] (12.130,0.745) -- (11.700,0.000);
\draw[graphedge] (12.130,0.745) -- (12.560,0.000);
\draw[graphedge] (12.130,0.745) -- (11.270,0.745);
\draw[graphedge] (12.990,0.745) -- (12.560,0.000);
\draw[graphedge] (12.990,0.745) -- (12.130,0.745);
\draw[graphedge] (8.260,1.490) -- (8.690,0.745);
\draw[graphedge] (9.120,1.490) -- (8.690,0.745);
\draw[graphedge] (9.120,1.490) -- (9.550,0.745);
\draw[graphedge] (9.120,1.490) -- (8.260,1.490);
\draw[graphedge] (9.980,1.490) -- (9.550,0.745);
\draw[graphedge] (9.980,1.490) -- (10.410,0.745);
\draw[graphedge] (9.980,1.490) -- (9.120,1.490);
\draw[graphedge] (10.840,1.490) -- (10.410,0.745);
\draw[graphedge] (10.840,1.490) -- (11.270,0.745);
\draw[graphedge] (10.840,1.490) -- (9.980,1.490);
\draw[graphedge] (11.700,1.490) -- (11.270,0.745);
\draw[graphedge] (11.700,1.490) -- (12.130,0.745);
\draw[graphedge] (11.700,1.490) -- (10.840,1.490);
\draw[graphedge] (12.560,1.490) -- (12.130,0.745);
\draw[graphedge] (12.560,1.490) -- (12.990,0.745);
\draw[graphedge] (12.560,1.490) -- (11.700,1.490);
\draw[graphedge] (13.420,1.490) -- (12.990,0.745);
\draw[graphedge] (13.420,1.490) -- (12.560,1.490);
\draw[graphedge] (8.690,2.235) -- (8.260,1.490);
\draw[graphedge] (8.690,2.235) -- (9.120,1.490);
\draw[graphedge] (9.550,2.235) -- (9.120,1.490);
\draw[graphedge] (9.550,2.235) -- (9.980,1.490);
\draw[graphedge] (9.550,2.235) -- (8.690,2.235);
\draw[graphedge] (10.410,2.235) -- (9.980,1.490);
\draw[graphedge] (10.410,2.235) -- (10.840,1.490);
\draw[graphedge] (10.410,2.235) -- (9.550,2.235);
\draw[graphedge] (11.270,2.235) -- (10.840,1.490);
\draw[graphedge] (11.270,2.235) -- (11.700,1.490);
\draw[graphedge] (11.270,2.235) -- (10.410,2.235);
\draw[graphedge] (12.130,2.235) -- (11.700,1.490);
\draw[graphedge] (12.130,2.235) -- (12.560,1.490);
\draw[graphedge] (12.130,2.235) -- (11.270,2.235);
\draw[graphedge] (12.990,2.235) -- (12.560,1.490);
\draw[graphedge] (12.990,2.235) -- (13.420,1.490);
\draw[graphedge] (12.990,2.235) -- (12.130,2.235);
\draw[graphedge] (13.850,2.235) -- (13.420,1.490);
\draw[graphedge] (13.850,2.235) -- (12.990,2.235);
\draw[pathedge] (1.720,0.000) -- (1.290,0.745) -- (1.720,1.490) -- (2.150,2.235) -- (3.010,2.235) -- (3.870,2.235) -- (4.300,1.490) -- (4.730,0.745) -- (4.300,0.000);
\draw[segedge] (1.720,0.000) -- (2.580,0.000) -- (3.440,0.000) -- (4.300,0.000);
\draw[rayedge] (1.720,0.000) -- (2.150,0.745) -- (2.580,1.490) -- (3.010,2.235);
\draw[pathedge] (8.690,0.745) -- (9.550,0.745) -- (9.980,1.490) -- (10.840,1.490) -- (11.700,1.490) -- (12.130,0.745) -- (12.990,0.745);
\draw[segedge] (9.550,0.745) -- (10.410,0.745) -- (11.270,0.745) -- (12.130,0.745);
\node[pdot] at (1.720,0.000) {};
\node[dot] at (2.580,0.000) {};
\node[dot] at (3.440,0.000) {};
\node[pdot] at (4.300,0.000) {};
\node[dot] at (5.160,0.000) {};
\node[pdot] at (1.290,0.745) {};
\node[qdot] at (2.150,0.745) {};
\node[dot] at (3.010,0.745) {};
\node[dot] at (3.870,0.745) {};
\node[pdot] at (4.730,0.745) {};
\node[dot] at (5.590,0.745) {};
\node[dot] at (0.860,1.490) {};
\node[pdot] at (1.720,1.490) {};
\node[dot] at (2.580,1.490) {};
\node[dot] at (3.440,1.490) {};
\node[pdot] at (4.300,1.490) {};
\node[dot] at (5.160,1.490) {};
\node[dot] at (6.020,1.490) {};
\node[dot] at (1.290,2.235) {};
\node[pdot] at (2.150,2.235) {};
\node[pdot] at (3.010,2.235) {};
\node[pdot] at (3.870,2.235) {};
\node[dot] at (4.730,2.235) {};
\node[dot] at (5.590,2.235) {};
\node[dot] at (6.450,2.235) {};
\node[dot] at (9.120,0.000) {};
\node[dot] at (9.980,0.000) {};
\node[dot] at (10.840,0.000) {};
\node[dot] at (11.700,0.000) {};
\node[dot] at (12.560,0.000) {};
\node[pdot] at (8.690,0.745) {};
\node[pdot] at (9.550,0.745) {};
\node[dot] at (10.410,0.745) {};
\node[dot] at (11.270,0.745) {};
\node[pdot] at (12.130,0.745) {};
\node[pdot] at (12.990,0.745) {};
\node[dot] at (8.260,1.490) {};
\node[dot] at (9.120,1.490) {};
\node[pdot] at (9.980,1.490) {};
\node[pdot] at (10.840,1.490) {};
\node[pdot] at (11.700,1.490) {};
\node[dot] at (12.560,1.490) {};
\node[dot] at (13.420,1.490) {};
\node[dot] at (8.690,2.235) {};
\node[dot] at (9.550,2.235) {};
\node[dot] at (10.410,2.235) {};
\node[dot] at (11.270,2.235) {};
\node[dot] at (12.130,2.235) {};
\node[dot] at (12.990,2.235) {};
\node[dot] at (13.850,2.235) {};
\node[lab] at (1.600,-0.270) {$x=p$};
\node[lab] at (4.300,-0.270) {$y$};
\node[lab] at (2.420,0.585) {$q$};
\node[lab] at (3.010,2.505) {$z$};
\node[lab] at (3.010,-0.250) {$\sigma$};
\node[lab] at (9.530,0.465) {$x$};
\node[lab] at (12.180,0.465) {$y$};
\node[lab] at (10.840,0.495) {$\sigma$};
\node[lab] at (9.980,1.760) {$w_0$};
\node[lab] at (10.840,1.760) {$w_1$};
\node[lab] at (11.700,1.760) {$w_2$};
\node[lab] at (3.440,-0.85) {(a)};
\node[lab] at (10.840,-0.85) {(b) $\sigma$ has length 3, the path from $x$ to $y$ length 4};
\end{tikzpicture}
\caption{The proof of Lemma 7.10. The path $P$ is drawn solid, and the shortcut $\sigma$ from $x$ to
$y$ dashed. (a) The edge $pq$ is not on $P$. The ray from $p$ through $q$ (dotted) meets $P$ again at
$z$, here a vertex of $P[x,y]$, and it cuts off a smaller region (darker); $q$ is ringed. (b) If no smaller region can be cut off, the region
is a band of height one, and $P[x,y]$, of length $4$ here, has one edge more than $\sigma$, of length $3$.}
\label{fig:shortcut}
\end{figure}

\textbf{Lemma 7.10 (shortcuts of height one).} \emph{A path with a
shortcut has a shortcut that is exactly one edge shorter than the part
of the path that it replaces.}

\emph{Proof.} Let \(P\) be the path. If \(P\) turns by \(120^\circ\) at
a vertex, the edge between the two neighbors of this vertex on \(P\)
replaces two edges. So suppose that \(P\) has no such turn.

The \emph{region} of a shortcut \(\sigma\) with ends \(x\) and \(y\) is
the closed region bounded by \(\sigma\) and \(P[x,y]\). Choose
\(\sigma\) so that its region \(D\) contains the fewest triangles. We
show that \(P[x,y]\) has one edge more than \(\sigma\). Draw \(\sigma\)
horizontally, with vertices \(x=g_0,g_1,\ldots,g_r=y\) and with \(D\)
above its first edge. Let \(w_m\) be the lattice point above the edge
\(g_mg_{m+1}\) that is adjacent to both of its ends, for \(0\le m<r\).
The inner vertices of \(\sigma\) are not on \(P\), so at these vertices
the boundary of \(D\) has no edges but those of \(\sigma\). Therefore
\(D\) contains the triangles \(g_mg_{m+1}w_m\) for \(0\le m<r\) and
\(g_{m+1}w_mw_{m+1}\) for \(0\le m<r-1\).

\emph{Claim. Let \(p\) be a vertex of \(P[x,y]\), and let \(pq\) be an
edge of a triangle in \(D\) that is not an edge of \(\sigma\). If the
ray from \(p\) through \(q\) contains no inner vertex of \(\sigma\),
then \(pq\) is an edge of \(P\).} Suppose that it is not. Then \(pq\) is
not on the boundary of \(D\), so the ray starts inside \(D\), and it has
to leave \(D\). It meets the boundary of \(D\) at vertices or along
edges. The only vertices of the boundary that are not on \(P\) are the
inner vertices of \(\sigma\), and the ray contains none of them. So it
meets \(P\) before it leaves \(D\). Let \(z\) be the first vertex of
\(P\) on the ray after \(p\) (Figure \ref{fig:shortcut}(a)). The segment
from \(p\) to \(z\) lies in \(D\), and it is a shortcut, since its first
edge is not on \(P\). The part \(P[p,z]\) of the path lies in \(D\) too.
This is clear if \(z\) is on \(P[x,y]\). Otherwise \(z\) is inside \(D\)
and lies on the part of \(P\) before \(x\) or after \(y\). The part of
\(P\) from \(z\) back to \(x\) or \(y\) stays in \(D\): edges of the
lattice meet only at vertices, so it could leave \(D\) only through a
vertex of the boundary, and the only such vertices on \(P\) are those of
\(P[x,y]\), which it meets only at \(x\) or \(y\).

Hence the closed region of the new shortcut lies in \(D\). The edge
\(pq\) is in the interior of \(D\) and on the boundary of the new
region, so both triangles at \(pq\) are in \(D\) and only one of them is
in the new region. The new region therefore has fewer triangles than
\(D\), which contradicts the choice of \(\sigma\).

\emph{The first edge of \(P[x,y]\) is \(xw_0\).} We follow \(P\) in the
direction from \(x\) to \(y\). No ray from \(x\) other than the one
along \(\sigma\) contains an inner vertex of \(\sigma\). So by the claim
\(xw_0\) is an edge of \(P\). Suppose that it is not in \(P[x,y]\). Then
\(P\) arrives at \(x\) from \(w_0\), and \(xw_0\) is not on the boundary
of \(D\). So the triangle \(xw_0w'\) on the other side of \(xw_0\) is in
\(D\) as well, and by the claim \(xw'\) is an edge of \(P\). The edges
\(xw_0\) and \(xw'\) make an angle of \(60^\circ\), so \(P\) turns by
\(120^\circ\) at \(x\), on its way from \(w_0\) to \(w'\), a
contradiction.

\emph{The path \(P[x,y]\) is \(x,w_0,w_1,\ldots,w_{r-1},y\).} Suppose
that it begins with \(x,w_0,\ldots,w_m\). If \(m<r-1\), the claim
applies to the edge \(w_mw_{m+1}\), whose ray is parallel to \(\sigma\).
If \(m=r-1\), it applies to the edge \(w_{r-1}y\), whose ray meets the
line of \(\sigma\) only at \(y\). In both cases this edge is the next
edge of \(P\). So \(P[x,y]\) has length \(r+1\) (Figure
\ref{fig:shortcut}(b)). \(\blacksquare\)

\emph{Proof of Theorem 1.5.} A graph with a sum that is not proper has
at most one vertex. A graph with at most two bins is a path, and it has
only one path between two given vertices. With four or more bins and a
proper sum use Theorem 1.2. So let there be three bins, and let \(P\) be
a path from \(u\) to \(v\). If \(P\) is not shortest, it has a shortcut
by Lemma 7.9, and by Lemma 7.10 it has one whose use shortens \(P\) by
exactly one edge. Repeat this until the path is shortest.
\(\blacksquare\)

A Hamilton path has length \(n-1\), so by Theorem 1.5 a
bounded-composition graph is panconnected exactly when it is
Hamilton-connected. Corollaries 7.1, 7.2 and 7.4 and Theorem 7.3
therefore characterize the panconnected three-bin graphs as well.

\textbf{Corollary 7.11 (cycles through an edge).} \emph{Let \(C\) be a
cycle of a bounded-composition graph. Every edge of \(C\) lies on cycles
of every length from \(3\) to the length of \(C\).}

\emph{Proof.} Without the edge \(xy\), the cycle is a path from \(x\) to
\(y\) with one edge less. By Theorem 1.5 there are paths from \(x\) to
\(y\) of every length from \(2\) to that length. They do not contain the
edge \(xy\), and together with it they are cycles. \(\blacksquare\)

\emph{Proof of Theorem 1.4.} By Theorem 1.1 there is a Hamilton cycle.
Every vertex is on one of its edges, and Corollary 7.11 applies to that
edge. \(\blacksquare\)

Corollaries 7.7 and 7.11 together say which edges of \(\Gamma(a,s)\),
with \(d\ge3\) and \(s\) proper, lie on cycles of every length from
\(3\) to the order \(n\) of the graph: all of them if \(d\ge4\), and all
except the edges that join a corridor pair if \(d=3\).

\textbf{Proposition 7.12 (longest paths between blocked pairs).}
\emph{Let \(\{u,v\}\) be a blocked pair in a proper three-bin graph of
order \(n\).}

\begin{enumerate}
\def\labelenumi{\arabic{enumi}.}
\tightlist
\item
  \emph{If \(\{u,v\}\) is a corridor pair, the internal row \(x_i=t\),
  then the longest paths from \(u\) to \(v\) have length
  \(\max(n_{\le},n_{\ge})-1\), where \(n_{\le}\) and \(n_{\ge}\) are the
  numbers of vertices with \(x_i\le t\) and with \(x_i\ge t\).}
\item
  \emph{If \(\{u,v\}\) is an exceptional pair, the longest paths from
  \(u\) to \(v\) have length \(n-2\).}
\end{enumerate}

\emph{Proof.} Let \(\{u,v\}\) be the internal row \(x_i=t\). Deleting
\(u\) and \(v\) separates the rows below from the rows above, as in the
proof of Proposition 5.1. So a path from \(u\) to \(v\) uses only
vertices with \(x_i\le t\) or only vertices with \(x_i\ge t\), and its
length is at most the number in the proposition. For the converse,
consider the subgraph induced by the vertices with \(x_i\le t\). On it
\(x_i\) takes the values \(t_0\) and \(t\), which differ because the row
is internal, and the other two coordinates take two values each already
on \(\{u,v\}\). So by Lemma 3.1 it is a proper three-bin graph whose
last row is \(\{u,v\}\), and by Lemma 3.2 \(u\) and \(v\) are the ends
of a Hamilton path of it. The vertices with \(x_i\ge t\) are treated in
the same way, with \(\{u,v\}\) as the first row.

By Proposition 5.2 an exceptional pair is not joined by a path of length
\(n-1\). As in the proof of that proposition, it suffices to find a path
of length \(n-2\) for one pair on each graph of Table 1:

\begin{longtable}[]{@{}
  >{\centering\arraybackslash}p{(\columnwidth - 4\tabcolsep) * \real{0.0909}}
  >{\raggedleft\arraybackslash}p{(\columnwidth - 4\tabcolsep) * \real{0.0727}}
  >{\raggedright\arraybackslash}p{(\columnwidth - 4\tabcolsep) * \real{0.8364}}@{}}
\toprule\noalign{}
\begin{minipage}[b]{\linewidth}\centering
graph
\end{minipage} & \begin{minipage}[b]{\linewidth}\raggedleft
order
\end{minipage} & \begin{minipage}[b]{\linewidth}\raggedright
path of length \(n-2\)
\end{minipage} \\
\midrule\noalign{}
\endhead
\bottomrule\noalign{}
\endlastfoot
\(\mathsf T_2\) & 6 & \(002,\,011,\,101,\,200,\,110\) \\
\(\mathsf Q_2\) & 9 &
\(013,\,004,\,103,\,112,\,202,\,211,\,220,\,121\) \\
\(\mathsf T_3^-\) & 9 &
\(102,\,003,\,012,\,021,\,111,\,201,\,210,\,120\) \\
\(\mathsf T_3\) & 10 &
\(102,\,003,\,012,\,021,\,111,\,201,\,300,\,210,\,120\) \\
\end{longtable}

\(\blacksquare\)

\textbf{Remark 7.13 (triangular grid graphs).} A \emph{triangular grid
graph} is a finite induced subgraph of the triangular lattice, and it is
\emph{linearly convex} when every line of the lattice meets it in a
path, a single vertex or nothing. A proper three-bin graph is such a
graph: a line of the lattice meets it in a row of some view. It is
2-connected by Lemma 2.3. Gordon, Orlovich and Werner proved that every
2-connected, linearly convex triangular grid graph, with one exception
on thirteen vertices with six vertices of degree two, is \emph{fully
cycle extendable}: every vertex lies on a triangle, and every cycle that
is not a Hamilton cycle extends to a cycle through its vertices and
exactly one more (Gordon, Orlovich, and Werner 2008, Cor. 2). A proper
three-bin graph has at most three vertices of degree two (Lemma 2.3), so
it is not the exception. With three bins this gives a second proof of
Theorem 1.4, and more: a cycle can be made longer one vertex at a time.

Drawn in the lattice, a proper three-bin graph occupies a region that is
bounded by grid lines and tiled by unit triangles, whose vertices and
edges all belong to the graph. So every face other than the outer one is
bounded by a triangle, as the lemma of Shi, Walsh and Yu quoted in
Section 1.1 requires.

\textbf{Remark 7.14 (squares of graphs).} Suppose that \(a_i=1\), and
let \(H\) be the spanning subgraph of \(\Gamma(a,s)\) formed by the
edges that change \(x_i\). Then \(\Gamma(a,s)\) is the square of \(H\).
Two edges of \(H\) in succession change \(x_i\) and change it back, so
together they move one ball between two other bins, or none. Conversely,
let a unit transfer move a ball from bin \(j\) to bin \(l\), with
\(j,l\ne i\). If bin \(i\) is empty, move a ball from \(j\) to \(i\) and
then one from \(i\) to \(l\). If it is full, move a ball from \(i\) to
\(l\) and then one from \(j\) to \(i\).

Now suppose that \(d\ge2\) and that a vertex \(x\) has \(0<x_i<a_i\) for
every \(i\). Such a vertex exists exactly when all capacities are at
least two and \(d\le s\le\sum_i a_i-d\). Then \(\Gamma(a,s)\) is not the
square of any graph \(H\). To see this, let \(y\) be any vertex. The
neighbors of \(y\) in \(H\) are neighbors of \(y\) in \(\Gamma(a,s)\),
so they have the form \(y-e_j+e_l\), and any two of them are adjacent in
\(\Gamma(a,s)\). But \(y-e_j+e_l\) and \(y-e_{j'}+e_{l'}\) are adjacent
only if \(j=j'\) or \(l=l'\). If two neighbors of \(y\) in \(H\) have
the same \(j\), their values of \(l\) differ, so a third can share its
\(l\) with at most one of them and must have the same \(j\) too. So all
neighbors of \(y\) in \(H\) have the same \(j\), or all have the same
\(l\), and there are at most \(d-1\) of them. Hence \(x\) has at most
\((d-1)+(d-1)(d-2)=(d-1)^2\) neighbors in the square of \(H\). In
\(\Gamma(a,s)\) it has \(d(d-1)\) neighbors, which is more.

\hypertarget{computation-and-formal-verification}{%
\section{8. Computation and formal
verification}\label{computation-and-formal-verification}}

None of the proofs printed here depends on a computer search. As a check
on the statements, programs confirmed Theorem 1.3 by exhaustive search
on every proper three-bin graph with at most sixteen vertices, carried
out the constructions of Sections 3 and 6 on all actively normalized
three-bin graphs with capacities at most twelve, and confirmed Theorem
1.5 by exhaustive search on small graphs with three, four and five bins.

All the theorems and most of the other results have also been formalized
in the Lean 4 proof assistant, using only the three standard axioms of
Lean's logic. The companion repository contains the programs, the Lean
development, and a document that compares each numbered result with its
formal counterpart and lists the results that are not formalized.

\hypertarget{further-questions}{%
\section{9. Further questions}\label{further-questions}}

\textbf{What does the listing cost?} The proofs here are effective.
Sections 3 and 6 describe each path explicitly, the induction of Section
4 chooses each crossing edge by a finite search, and the note in the
companion repository described in Section 4.4 writes down the cycles of
Theorem 1.1 level by level. Walsh's bounded-composition code lists a
Hamilton path loop-free, with a bounded amount of work between
consecutive compositions (Walsh 2000), and so does Takaoka's (Takaoka
2015), but in both the ends are fixed by the construction. In a paper in
preparation we show that with four or more bins any two distinct
vertices can be prescribed as the ends: after a setup of \(O(A)\) time
and space, a Hamilton path between them can be listed with a bounded
amount of work between consecutive compositions, and adjacent ends give
a Hamilton cycle. The running time of the three-bin constructions in
Sections 3 and 6 is not analyzed here.

\textbf{Where else does the list of exceptions stay finite?} With at
least three bins, allowing larger capacities can produce pairs that are
not the ends of a Hamilton path although deleting them does not
disconnect the graph. These occur in only four graphs, as the nine
exceptional pairs of Table 1, and only with three bins. Two tests of how
special that is are the generalized token graphs of Song and coauthors
over a host graph other than \(K_d\) (Song et al. 2026), and the
simplicial rook graphs, where a transfer may move more than one unit
(Ahadi, Mollahajiaghaei, and Dehghan 2022).

\textbf{Do paired path covers have a finite exception list too?} A
paired cover asks for disjoint paths between prescribed pairs of
terminals that together cover every vertex, and Park treats paired
two-path covers of Johnson graphs (Park 2026). For paired three-path
covers of bounded-composition graphs, we do not know the exceptions, or
the condition at a cut that would carry the induction.

\hypertarget{code-and-data-availability}{%
\section{Code and data availability}\label{code-and-data-availability}}

The companion repository at
\url{https://github.com/jbaggett/bounded-compositions-lean}, in the
version tagged \texttt{arxiv-v1}, contains the programs of Section 8,
the note with the explicit construction of the Hamilton cycles of
Theorem 1.1 (Section 4.4), and the Lean 4 development with a document
describing it.

\hypertarget{acknowledgments}{%
\section{Acknowledgments}\label{acknowledgments}}

\textbf{Use of AI.} Generative AI tools (Anthropic Claude and OpenAI GPT
models, with their coding agents) were used extensively throughout this
work: in exploring the problem, in developing and simplifying the
proofs, in writing the programs and the Lean formalization, and in
drafting and revising the text. The author directed the research and
takes full responsibility for the correctness and integrity of the
paper. Section 8 describes the formal verification.

\hypertarget{references}{%
\section*{References}\label{references}}
\addcontentsline{toc}{section}{References}

\hypertarget{refs}{}
\begin{CSLReferences}{1}{0}
\leavevmode\vadjust pre{\hypertarget{ref-ahadiMaximumNumberAttacking2022}{}}%
Ahadi, Arash, Mohsen Mollahajiaghaei, and Ali Dehghan. 2022. {``On the
Maximum Number of Non-Attacking Rooks on a High-Dimensional Simplicial
Chessboard.''} \emph{Graphs and Combinatorics} 38 (3).
\url{https://doi.org/10.1007/s00373-022-02456-4}.

\leavevmode\vadjust pre{\hypertarget{ref-akitayaFacetHamiltonicity2025}{}}%
Akitaya, Hugo, Jean Cardinal, Stefan Felsner, Linda Kleist, and Robert
Lauff. 2025. {``Facet-Hamiltonicity.''} In \emph{Proceedings of the 2025
Annual ACM-SIAM Symposium on Discrete Algorithms (SODA)}, 5051--64.
Society for Industrial; Applied Mathematics.
\url{https://doi.org/10.1137/1.9781611978322.171}.

\leavevmode\vadjust pre{\hypertarget{ref-alspachJohnsonGraphsAre2013}{}}%
Alspach, Brian. 2013. {``Johnson Graphs Are Hamilton-Connected.''}
\emph{Ars Mathematica Contemporanea} 6 (1): 21--23.
\url{https://doi.org/10.26493/1855-3974.291.574}.

\leavevmode\vadjust pre{\hypertarget{ref-ansteeNetworkFlowsApproach1983}{}}%
Anstee, R. P. 1983. {``The Network Flows Approach for Matrices with
Given Row and Column Sums.''} \emph{Discrete Mathematics} 44 (2):
125--38. \url{https://doi.org/10.1016/0012-365x(83)90053-5}.

\leavevmode\vadjust pre{\hypertarget{ref-baskoroSomeMetricProperties2025}{}}%
Baskoro, Edy T., Cristina Dalfó, Miquel Àngel Fiol, and Rinovia
Simanjuntak. 2025. {``On Some Metric Properties of Supertoken Graphs.''}
\emph{Utilitas Mathematica} 123: 19--33.
\url{https://doi.org/10.61091/um123-02}.

\leavevmode\vadjust pre{\hypertarget{ref-brualdiCombinatorialMatrixClasses2006}{}}%
Brualdi, Richard A. 2006. \emph{Combinatorial Matrix Classes}.
Encyclopedia of Mathematics and Its Applications. Cambridge, UK ; New
York: Cambridge University Press.
\url{https://doi.org/10.1017/CBO9780511721182}.

\leavevmode\vadjust pre{\hypertarget{ref-chenHamiltonianUniformSubset1987}{}}%
Chen, Bor-Liang, and Ko-Wei Lih. 1987. {``Hamiltonian Uniform Subset
Graphs.''} \emph{Journal of Combinatorial Theory, Series B} 42 (3):
257--63. \url{https://doi.org/10.1016/0095-8956(87)90044-x}.

\leavevmode\vadjust pre{\hypertarget{ref-diaconisAlgebraicAlgorithmsSampling1998}{}}%
Diaconis, Persi, and Bernd Sturmfels. 1998. {``Algebraic Algorithms for
Sampling from Conditional Distributions.''} \emph{The Annals of
Statistics} 26 (1): 363--97.
\url{https://doi.org/10.1214/aos/1030563990}.

\leavevmode\vadjust pre{\hypertarget{ref-efflerCATAlgorithmGenerating2003}{}}%
Effler, Scott, and Frank Ruskey. 2003. {``A {C}{A}{T} Algorithm for
Generating Permutations with a Fixed Number of Inversions.''}
\emph{Information Processing Letters} 86 (2): 107--12.
\url{https://doi.org/10.1016/s0020-0190(02)00481-7}.

\leavevmode\vadjust pre{\hypertarget{ref-fleischnerSquareGraphsHamiltonicity1976}{}}%
Fleischner, H. 1976. {``In the Square of Graphs, {H}amiltonicity and
Pancyclicity, {H}amiltonian Connectedness and Panconnectedness Are
Equivalent Concepts.''} \emph{Monatshefte Für Mathematik} 82 (2):
125--49. \url{https://doi.org/10.1007/bf01305995}.

\leavevmode\vadjust pre{\hypertarget{ref-gordonHamiltonianPropertiesTriangular2008}{}}%
Gordon, Valery S., Yury L. Orlovich, and Frank Werner. 2008.
{``Hamiltonian Properties of Triangular Grid Graphs.''} \emph{Discrete
Mathematics} 308 (24): 6166--88.
\url{https://doi.org/10.1016/j.disc.2007.11.040}.

\leavevmode\vadjust pre{\hypertarget{ref-hammackCycleBasesReduced2017}{}}%
Hammack, Richard H., and Gregory D. Smith. 2017. {``Cycle Bases of
Reduced Powers of Graphs.''} \emph{Ars Mathematica Contemporanea} 12
(1): 183--203. \url{https://doi.org/10.26493/1855-3974.856.4d2}.

\leavevmode\vadjust pre{\hypertarget{ref-heidariJohnsonGraphsPanconnected2019}{}}%
Heidari, Akram, and S. Morteza Mirafzal. 2019. {``Johnson Graphs Are
Panconnected.''} \emph{Proceedings - Mathematical Sciences} 129 (5).
\url{https://doi.org/10.1007/s12044-019-0527-3}.

\leavevmode\vadjust pre{\hypertarget{ref-itaiHamiltonPathsGrid1982}{}}%
Itai, Alon, Christos H. Papadimitriou, and Jayme Luiz Szwarcfiter. 1982.
{``Hamilton {P}aths in {G}rid {G}raphs.''} \emph{SIAM Journal on
Computing} 11 (4): 676--86. \url{https://doi.org/10.1137/0211056}.

\leavevmode\vadjust pre{\hypertarget{ref-jiangDeterminingHamiltonConnectedness1994}{}}%
Jiang, Ming, and Frank Ruskey. 1994. {``Determining the
Hamilton-Connectedness of Certain Vertex-Transitive Graphs.''}
\emph{Discrete Mathematics} 133 (1-3): 159--69.
\url{https://doi.org/10.1016/0012-365x(94)90023-x}.

\leavevmode\vadjust pre{\hypertarget{ref-klingsbergGrayCodeCompositions1982}{}}%
Klingsberg, Paul. 1982. {``A Gray Code for Compositions.''}
\emph{Journal of Algorithms} 3 (1): 41--44.
\url{https://doi.org/10.1016/0196-6774(82)90006-2}.

\leavevmode\vadjust pre{\hypertarget{ref-knorGrayCodesGraphs1994}{}}%
Knor, Martin. 1994. {``Gray Codes in Graphs.''} \emph{Mathematica
Slovaca} 44 (4): 395--412.

\leavevmode\vadjust pre{\hypertarget{ref-knuthArtComputerProgramming2011}{}}%
Knuth, Donald E. 2011. \emph{The {A}rt of {C}omputer {P}rogramming,
{V}olume 4{A}: {C}ombinatorial {A}lgorithms, {P}art 1}. Upper Saddle
River, NJ: Addison-Wesley.

\leavevmode\vadjust pre{\hypertarget{ref-merinoKneserGraphsHamiltonian2025}{}}%
Merino, Arturo, Torsten Mütze, and Namrata. 2025. {``Kneser Graphs Are
Hamiltonian.''} \emph{Advances in Mathematics} 468: 110189.
\url{https://doi.org/10.1016/j.aim.2025.110189}.

\leavevmode\vadjust pre{\hypertarget{ref-mutzeCombinatorialGrayCodes2023}{}}%
Mütze, Torsten. 2023. {``Combinatorial {G}ray {C}odes --- an {U}pdated
{S}urvey.''} \emph{The Electronic Journal of Combinatorics}, \#DS26.
\url{https://doi.org/10.37236/11023}.

\leavevmode\vadjust pre{\hypertarget{ref-NP1981}{}}%
Naddef, D, and W. R Pulleyblank. 1981. {``Hamiltonicity and
Combinatorial Polyhedra.''} \emph{Journal of Combinatorial Theory,
Series B} 31 (3): 297--312.
\url{https://doi.org/10.1016/0095-8956(81)90032-0}.

\leavevmode\vadjust pre{\hypertarget{ref-parkPairedDisjointPath2026}{}}%
Park, Jung-Heum. 2026. {``On Paired 2-Disjoint Path Coverability of
Johnson and Generalized Johnson Graphs.''} \emph{IEEE Access} 14:
42366--80. \url{https://doi.org/10.1109/ACCESS.2026.3674987}.

\leavevmode\vadjust pre{\hypertarget{ref-pruesseGrayCodesAntimatroids1993}{}}%
Pruesse, Gara, and Frank Ruskey. 1993. {``Gray Codes from
Antimatroids.''} \emph{Order} 10 (3): 239--52.
\url{https://doi.org/10.1007/BF01110545}.

\leavevmode\vadjust pre{\hypertarget{ref-reayHamiltonianCyclesTGraphs2000}{}}%
Reay, J. R., and T. Zamfirescu. 2000. {``Hamiltonian {C}ycles in
{T}-{G}raphs.''} \emph{Discrete \& Computational Geometry} 24 (2):
497--502. \url{https://doi.org/10.1007/s004540010051}.

\leavevmode\vadjust pre{\hypertarget{ref-reyesGeneralMethodFind2025}{}}%
Reyes, M. A., C. Dalfó, M. A. Fiol, and A. Messegué. 2025. {``A General
Method to Find the Spectrum and Eigenspaces of the k-Token Graph of a
Cycle, and 2-Token Through Continuous Fractions.''} \emph{Discrete
Applied Mathematics} 360: 353--65.
\url{https://doi.org/10.1016/j.dam.2024.09.031}.

\leavevmode\vadjust pre{\hypertarget{ref-reyesSupertokenGraphs2026}{}}%
Reyes, Mónica A., Cristina Dalfó, and Miquel Àngel Fiol. 2026. {``On
Supertoken Graphs.''} arXiv.
\url{https://doi.org/10.48550/arxiv.2604.06164}.

\leavevmode\vadjust pre{\hypertarget{ref-riveraHamiltonicityCompleteDouble2021}{}}%
Rivera, Luis, and Ana Laura Trujillo-Negrete. 2021. {``Hamiltonicity of
the Complete Double Vertex Graph of Some Join Graphs.''}
\emph{Matemática Contemporânea} 48 (15).
\url{https://doi.org/10.21711/231766362021/rmc4815}.

\leavevmode\vadjust pre{\hypertarget{ref-ruskeyGrayCodeCombinations1996}{}}%
Ruskey, Frank, and Carla D. Savage. 1996. {``A Gray Code for
Combinations of a Multiset.''} \emph{European Journal of Combinatorics}
17 (5): 493--500. \url{https://doi.org/10.1006/eujc.1996.0043}.

\leavevmode\vadjust pre{\hypertarget{ref-salmanTransportationPolytopesRelation2019}{}}%
Salman, Shatha A., and Amal A. Ibrahim. 2019. {``Transportation
Polytopes and Its Relation to Graph Theory.''} \emph{Journal of
Al-Qadisiyah for Computer Science and Mathematics} 11 (4): 102--10.
\url{https://doi.org/10.29304/jqcm.2019.11.4.655}.

\leavevmode\vadjust pre{\hypertarget{ref-shiPlanarTuranNumber2025}{}}%
Shi, Ruilin, Zach Walsh, and Xingxing Yu. 2025. {``Planar {T}urán Number
of the 7-Cycle.''} \emph{European Journal of Combinatorics} 126: 104134.
\url{https://doi.org/10.1016/j.ejc.2025.104134}.

\leavevmode\vadjust pre{\hypertarget{ref-songGeneralizedTokenGraphs2026}{}}%
Song, Xiaodi, Cristina Dalfó, Miquel Àngel Fiol, Mercè Mora, and
Shenggui Zhang. 2026. {``On Generalized Token Graphs.''} arXiv.
\url{https://doi.org/10.48550/arxiv.2604.04845}.

\leavevmode\vadjust pre{\hypertarget{ref-songAlgebraicConnectivityToken2025}{}}%
Song, Xiaodi, Cristina Dalfó, Miquel Àngel Fiol, and Shenggui Zhang.
2025. {``On the Algebraic Connectivity of Token Graphs and Graphs Under
Perturbations.''} \emph{Discrete Applied Mathematics} 377: 134--46.
\url{https://doi.org/10.1016/j.dam.2025.06.057}.

\leavevmode\vadjust pre{\hypertarget{ref-takaokaAdjacentMultiset2015}{}}%
Takaoka, Tadao. 2015. {``O(1) {T}ime {G}eneration of {A}djacent
{M}ultiset {C}ombinations.''}
\url{https://doi.org/10.48550/arxiv.1503.00067}.

\leavevmode\vadjust pre{\hypertarget{ref-vajnovszkiRestrictedCompositionsPermutations2011}{}}%
Vajnovszki, V., and R. Vernay. 2011. {``Restricted Compositions and
Permutations: From Old to New Gray Codes.''} \emph{Information
Processing Letters} 111 (13): 650--55.
\url{https://doi.org/10.1016/j.ipl.2011.03.022}.

\leavevmode\vadjust pre{\hypertarget{ref-walshLoopFreeSequencing2000}{}}%
Walsh, Timothy R. 2000. {``Loop-Free Sequencing of Bounded Integer
Compositions.''} \emph{Journal of Combinatorial Mathematics and
Combinatorial Computing} 33: 323--45.

\end{CSLReferences}

\end{document}